\documentclass[11pt]{article}

\usepackage[a4paper,hmargin=2cm,vmargin=2.5cm]{geometry}
\usepackage[T1]{fontenc}
\usepackage{lmodern}
\usepackage{microtype}

\usepackage{amsmath, amssymb, amsthm, mathtools}
\usepackage{thmtools, centernot, bbm}
\usepackage{graphicx}
\usepackage{booktabs}
\usepackage{tabularx}

\usepackage[dvipsnames,svgnames,x11names]{xcolor}
\usepackage{tikz}
\usetikzlibrary{decorations.markings,shapes.misc}
\usepackage{pgfplots}
\pgfplotsset{compat=1.17}
\usetikzlibrary{calc}

\usepackage[numbers,sort]{natbib}
\usepackage[colorlinks=true,linkcolor=blue!60!black,citecolor=blue!60!black,urlcolor=blue!60!black,bookmarksnumbered=true]{hyperref}
\usepackage[nameinlink,capitalise,noabbrev]{cleveref}

\makeatletter
\let\orig@enumerate\enumerate
\renewcommand{\enumerate}{\@ifnextchar[{\enum@widest}{\orig@enumerate}}
\def\enum@widest[#1]{\orig@enumerate}
\makeatother

\definecolor{slateblue}{rgb}{0.42, 0.35, 0.8}
\definecolor{indianred}{rgb}{0.8, 0.36, 0.36}
\definecolor{darkgreen}{rgb}{0.1, 0.5, 0.3}
\definecolor{steelgray}{rgb}{0.4, 0.45, 0.55}
\definecolor{cadmiumorange}{rgb}{0.93, 0.53, 0.18}

\theoremstyle{plain}
\newtheorem{theorem}{Theorem}
\newtheorem{lemma}{Lemma}
\newtheorem{proposition}{Proposition}
\newtheorem{corollary}{Corollary}

\newtheorem{remark}{Remark}

\newtheorem{assumption}{Assumption}

\newtheorem{namedassumption}{Assumption}
\crefname{namedassumption}{Assumption}{Assumptions}
\Crefname{namedassumption}{Assumption}{Assumptions}
\newenvironment{taggedassumption}[2]
    {\renewcommand{\thenamedassumption}{\textup{#1}}%
     \begin{namedassumption}[#2]}
    {\end{namedassumption}}

\crefname{assumption}{Assumption}{Assumptions}
\Crefname{assumption}{Assumption}{Assumptions}
\crefname{theorem}{Theorem}{Theorems}
\Crefname{theorem}{Theorem}{Theorems}
\crefname{definition}{Definition}{Definitions}
\Crefname{definition}{Definition}{Definitions}
\crefname{corollary}{Corollary}{Corollaries}
\Crefname{corollary}{Corollary}{Corollaries}
\crefname{proposition}{Proposition}{Propositions}
\Crefname{proposition}{Proposition}{Propositions}
\crefname{lemma}{Lemma}{Lemmas}
\Crefname{lemma}{Lemma}{Lemmas}

\newcommand{\real}[0]{\mathbb{R}}

\DeclareMathOperator*{\argmin}{argmin}
\DeclareMathOperator*{\epsargmin}{\ensuremath{\varepsilon}-argmin}

\DeclareMathOperator*{\epsnargmin}{\ensuremath{\varepsilon_n}-argmin}

\DeclareMathOperator*{\support}{Supp}
\DeclareMathOperator*{\distance}{d}

\newcommand{\lev}[1]{\operatorname*{lev}\nolimits_{#1}\,}

\newcommand{\sequence}[3]{\left\{ #1 \right\}_{#2}^{#3}}
\newcommand{\hessian}[1]{\nabla^{2}#1}
\newcommand{\ball}[2]{\mathbb{B}\hspace{-0.04cm}\left(#1,#2\right)}

\newcommand{\diam}[1]{\operatorname{diam}\left(#1\right)}
\newcommand{\interior}{\operatorname{int}}

\newcommand{\supp}[1]{\ensuremath{\support\left(#1\right)}}
\newcommand{\dist}[2]{\distance(#1,#2)}

\title{Finite-Sample Concentration of the Minimizers of Nonconvex Empirical Risks}

\author{Iyad Zekhnini\thanks{Corresponding author: \href{mailto:iyad.zekhnini@math.univ-toulouse.fr}{iyad.zekhnini@math.univ-toulouse.fr}}
  \qquad Paul Escande
  \qquad Franck Iutzeler\\[1ex]
  \normalsize Univ Toulouse, INSA Toulouse, CNRS,\\\normalsize Institut de Mathématiques de Toulouse, Toulouse, France}

\date{}

\hypersetup{pdftitle={Finite-Sample Concentration of the Minimizers of Nonconvex Empirical Risks},
  pdfauthor={Iyad Zekhnini, Paul Escande, Franck Iutzeler}}

\begin{document}

\maketitle

\begin{abstract}
Empirical risk minimization is a cornerstone of machine learning for selecting a parametrized model.
In practice, the empirical risk acts as a surrogate for the true risk, although the two lead to different optimization problems and minimizer sets.
We provide finite-sample bounds on the distance from the empirical minimizers to the set of true minimizers, and on their excess risk. These bounds hold for possibly nonconvex and nonsmooth losses with subgaussian increments and possibly unbounded minimizer sets, when the true risk grows quadratically around its minimizers. Under a fixed regularization, or a polynomially coercive one vanishing at a suitable rate, the squared distance and the excess risk decay at fast rates governed by the dimension of the parameter and the geometry of the minimizer set.

\end{abstract}

\section{Introduction}

Empirical Risk Minimization selects a parametrized model by minimizing the average loss over a sample of data. In learning terms, the empirical risk acts as a surrogate for the true expected loss over the (unknown) data distribution, i.e.\ the  true risk (or population risk). In terms of minimizers, the global minimizers of the empirical risk are the best fits to the available data, while those of the true risk are ideal but unavailable. However, approximations of the true data distribution may not imply closeness of the minimizers~\cite[Chap.~2]{vapnik1982estimation}. It is thus natural to ask how fast the minimizers of the empirical risk concentrate around those of the true risk. This question is intricately linked to the properties of the loss as a function and to its relation with the data distribution. It has a rich and mature theory (see e.g.~\cite{vapnik1971uniform} for a classical reference, \cite[Sec.~1]{schreuder2020nonasymptotic} and~\cite[Sec.~1.2]{escande2024} for recent reviews).

A classical approach to answer this question bounds the \emph{excess risk} of the empirical minimizers, that is, the gap between their true risk and the optimal one, using the deviations between empirical and true risks. This bound is then converted into a bound on the distance between the optimal models for the empirical and true risks, i.e.\ a \emph{parametric error}. This technique usually requires the risk to grow away from its minimizers globally, for instance with strong convexity or an error bound. Such a global structure allows both risks to have favorable landscapes, guaranteeing that they are coercive and have compact minimizer sets, which in turn leads to explicit rates. However, modern machine learning models often rely on nonconvex losses, which lead to more complex landscapes, with possibly several connected components of minimizers, unbounded minimizer sets, saddle points, and spurious minima. Sharp finite-sample rates are often obtained model by model, even for convex risks that are not strongly convex, as for logistic regression~\cite{chardon2026finitesample}. For nonconvex losses, existing analyses assume uniform structure on the gradient or Hessian~\cite{Mei2018ERMNonconvex}, constrain the gap between empirical and true risks~\cite{nguyen2026saa,banholzer_rates_2022}, or assume that the geometry of the empirical risk concentrates around that of the true one~\cite{escande2024}.

A different strategy comes from the \emph{epi-convergence} of functions in variational analysis. This notion, which relies on the set convergence of the functions' epigraphs, yields in particular the convergence of infima and minimizers~\cite[Chap.~7]{rockafellar_variational_1998}. This theory was further extended to \emph{epi-consistent} function sequences~\cite{KingWets1990}, which are almost surely epi-converging random function sequences. Interestingly, this approach mainly relies on lower semicontinuity and lower-boundedness and is thus well suited to nonconvex objectives.
In the nonconvex case, the almost sure convergence of the empirical risk minimizer set to the true risk minimizer set, for the \emph{one-sided excess distance}, can be shown under mild assumptions. Nevertheless, this result follows from an epi-version of the law of large numbers, which is qualitative~\cite{KorfWets2001}.
Rates have been obtained for related quantities, namely the excess risk of the empirical minimizers and the opposite inclusion~\cite{royset_approximations_2020}, and an emerging literature studies convergence rates derived from epi-convergence~\cite{dominguez2026}. To our knowledge, this approach has not provided rates for the one-sided distance itself.

To address the limitations of both approaches, we combine excess risk control with the localization principle behind epi-consistency to derive concentration rates for empirical risk minimizers.
We assume that the loss has subgaussian centered increments and that the true risk grows quadratically around its minimizers. Our technique first localizes the empirical risk minimizers in a deterministic compact set, and then bounds the deviation between the empirical and true risks on this set by chaining.

This paper is structured as follows. In~\cref{sec:model}, we define our setting, summarize our contributions, and state our assumptions. Then, in~\cref{sec:regularized} we develop step by step the general approach that we follow throughout the paper on the simple regularized case, derive a first result, and discuss the approach and relevant literature. In~\cref{sec:peeling_new}, we confine the empirical minimizers under vanishing regularization and provide a general peeling result adapted to the concentration of neighborhoods of general minimizer sets. Finally, in~\cref{sec:applications} we rely on these results to provide improved rates for a variety of situations.

\section{Setting, contributions, and assumptions}\label{sec:model}

\subsection{Loss, regularization, risk, and notations}\label{sec:loss_risk}

Let us consider $\{X_j\}_{j\geq 1}$, a sequence of i.i.d.\ random vectors with distribution $\mu$, and let $\mathbb{X} \coloneqq \supp{\mu}$ be their support.
We consider a \emph{loss} $\ell(x,\phi)$, defined for $x\in\mathbb{X}$ and $\phi$ in a closed set $\mathcal{M}\subseteq\real^p$, and a \emph{regularization} $R(\phi)$, defined for $\phi\in\mathcal{M}$.
For any $\lambda \geq 0$, we define the \emph{true risk} $ \mathcal{J}^{\lambda}$ and the \emph{empirical risk} $\mathcal{J}_n^{\lambda}$ (both with regularization parameter $\lambda$) as
\begin{align}\label{eq:def_risks}
    \mathcal{J}^{\lambda}(\phi) \coloneqq \mathbb{E} \left[ \ell(X_1, \phi) \right] + \lambda R(\phi),
    \qquad \text{and} \qquad
    \mathcal{J}_n^{\lambda}(\phi) \coloneqq \frac{1}{n} \sum_{j=1}^n \ell(X_j, \phi) + \lambda R(\phi), \qquad \phi \in \mathcal{M} \,.
\end{align}
We write $\mathcal{J}^{\lambda, \star} \coloneqq \inf_{\phi \in \mathcal{M}} \mathcal{J}^{\lambda}(\phi)$, $\mathcal{J}_n^{\lambda, \star} \coloneqq \inf_{\phi \in \mathcal{M}} \mathcal{J}_n^{\lambda}(\phi)$ their optimal values,
\begin{align}
    \mathcal{S}^{\lambda} &\coloneqq \argmin_{\phi \in \mathcal{M}} \mathcal{J}^{\lambda}(\phi), \qquad    \text{and} \qquad \mathcal{S}_n^{\lambda} \coloneqq \argmin_{\phi \in \mathcal{M}} \mathcal{J}_n^{\lambda}(\phi)\label{eq:ERM}
\end{align}
for the sets of their global minimizers. The \emph{excess risk} of $\phi\in\mathcal{M}$ is $\mathcal{E}^\lambda(\phi)\coloneqq\mathcal{J}^\lambda(\phi)-\mathcal{J}^{\lambda,\star}\geq0$, and we write $\mathcal{E}\coloneqq\mathcal{E}^0$ when the target is unregularized. For a function $f$ on $\mathcal{M}$ and $\varepsilon\geq0$, $\epsargmin f\coloneqq\{\phi\in\mathcal{M}: f(\phi)\leq\inf_{\mathcal{M}}f+\varepsilon\}$ denotes its set of $\varepsilon$-minimizers. When a sequence $(\lambda_n)_{n}$ of regularization parameters is used instead of a fixed $\lambda$, $\mathcal{J}_n^{\lambda_n}$, $\mathcal{J}_n^{\lambda_n, \star}$ and $\mathcal{S}_n^{\lambda_n}$ denote the same quantities with $\lambda$ replaced by $\lambda_n$.

Throughout, for two nonempty sets $A, B \subseteq \mathcal{M}$, we use the notation $\dist{A}{B} \coloneqq \sup_{a \in A} \dist{a}{B}$ for the \emph{one-sided excess distance} (with $\dist{a}{B}\coloneqq\inf_{b\in B}\|a-b\|$) as our goal is to control $\dist{\mathcal{S}_{n}^{\lambda_{n}}}{\mathcal{S}^{\lambda}}$, i.e.\ how far points from $\mathcal{S}_{n}^{\lambda_{n}}$ can be from $\mathcal{S}^{\lambda}$. See~\cite{royset_approximations_2020} for a discussion about this notion. We denote by $\mathbb{B}$ the \emph{closed} Euclidean unit ball of $\real^p$ and $\ball{\phi}{\rho} \coloneqq \phi + \rho\mathbb{B}$ the closed ball of center $\phi$ and radius $\rho$.

In order to control the difference between empirical and true risks, we rely on subgaussian and subexponential concentration, for which we refer to~\cite[Chap.~2]{Vershynin2026}. For $\alpha\in\{1,2\}$, the Orlicz norm $\Psi_\alpha$ of a random variable $X$ is
\begin{align}\label{eq:orlicz}
    \| X \|_{\Psi_\alpha}\coloneqq\inf \left\{c>0:\mathbb{E}\left[\exp\left(\frac{|X|^{\alpha}}{c^{\alpha}}\right)\right]\leq 2\right\} .
\end{align}
We say that $X$ is \emph{subgaussian} if $\|X\|_{\Psi_2}<\infty$, and \emph{subexponential} if $\|X\|_{\Psi_1}<\infty$. Each property is equivalent to a tail bound $\mathbb{P}[|X|\geq t]\leq2\exp(-t^\alpha/K^\alpha)$ for all $t\geq0$ and some $K<\infty$, and to moment bounds, the smallest such $K$ being within absolute constant factors of $\|X\|_{\Psi_\alpha}$~\cite[Props.~2.6.1, 2.6.6 and~2.8.1]{Vershynin2026}. Sums of independent centered variables then satisfy the subgaussian Hoeffding inequality when $\alpha=2$ (see~\cite[Thm.~2.7.3]{Vershynin2026} and \cref{lem:hoeffding}) and Bernstein's inequality when $\alpha=1$~\cite[Sec.~2.9]{Vershynin2026}. Subgaussian variables are subexponential: there is an absolute constant $c_\Psi$ such that $\|X\|_{\Psi_1}\leq c_\Psi\|X\|_{\Psi_2}$. Throughout the paper, we mostly rely on \emph{centered} norms, that is, $\| X - \mathbb{E} X \|_{\Psi_\alpha}$, which is at most an absolute constant times $\| X \|_{\Psi_\alpha}$ (\cite[Lemma~2.7.8]{Vershynin2026} for $\alpha=2$ and~\cite[Eq.~(2.26)]{Vershynin2026} for $\alpha=1$).
Finally, for $\sigma>0$, we will say that $X$ is \emph{$\sigma$-subgaussian} if $\| X - \mathbb{E} X \|_{\Psi_2} \leq \sigma$.

\subsection{Contributions}

We focus on concentration rates for the global minimizer set of the empirical risk around global minimizers of the true risk for possibly nonconvex losses:
\begin{itemize}
    \item \emph{General rate for the excess risk and distance.} For a fixed regularization, we combine two classical steps: localizing the empirical minimizers in a deterministic compact set, and then chaining over this set. In \cref{thm:set_convergence}, it yields $\dist{\mathcal{S}_{n}^{\lambda}}{\mathcal{S}^{\lambda}}^2\lesssim\sqrt{p/n}$ with high probability, in expectation when $\mathcal{M}$ is bounded, and $\lesssim\sqrt{\log(n)/n}$ almost surely, up to a factor proportional to the radius of the localizing set.
    \item \emph{Empirical risk minimizers are confined.} With a vanishing regularization $\lambda_n\geq a\sqrt{p/n}$ and a regularizer growing at least like $\|\phi\|^q$ with $q>1/2$, \cref{prop:confinement_half} provides a ball of radius $D$, independent of $n$, that contains the empirical risk minimizer set with high probability. This holds even when $\mathcal{S}^0$ is unbounded. \Cref{thm:confinement_half} then gives distance bounds.
    \item \emph{Sharpening rates using peeling.} \cref{thm:peeling_general} bounds the distance of any localized and near-optimal estimator to the true minimizer set, and its excess risk, by peeling the tube around the latter into shells. Combined with confinement, \cref{thm:sharp_rates} improves the rate $\sqrt{p/n}$ of \cref{thm:set_convergence} to $(p+d\log n)/n$ for a fixed regularization and for a vanishing one $\lambda_n=a\sqrt{p/n}$ alike, where $d$ measures the small-scale entropy of the minimizer set on bounded balls.
    \item \emph{Explicit rates for three geometries.} \cref{cor:applications_rates} makes these rates explicit for finite, Morse--Bott, and general minimizer sets (\cref{tab:applications_rates}): $(p+\log m)/n$, $(p+d_{\max}\log n)/n$ and $p\log n/n$ respectively.
\end{itemize}

\subsection{Assumptions}

We now state our standing assumptions on the loss and the regularization.

\subsubsection{Continuity and level-boundedness}

We first enforce the minimal regularity needed for the two optimization problems of Eq.~\eqref{eq:ERM} to be well posed. The following assumption makes $\mathcal{J}_n^\lambda$ and $\mathcal{J}^\lambda$ lower semicontinuous (see \cref{rem:lsc} below) and the regularization ensures sufficient structure for our results.

\begin{assumption}\label{hyp:fun}
    The loss $\ell:\mathbb{X} \times \mathcal{M} \to \real$ is continuous and lower-bounded: $\ell\geq C$ for some constant $C\in\real$.
    The regularization $R:\mathcal{M}\to\real^{+}$ is lower semicontinuous and level-bounded: for any $\alpha \in \real$, the sublevel set $\lev{\leq \alpha} R \coloneqq \left\{ \phi \in \mathcal{M} \mid R(\phi) \leq \alpha \right\}$ is bounded.
\end{assumption}

Under \cref{hyp:fun}, $(\omega,\phi)\mapsto\mathcal{J}_n^\lambda(\omega,\phi)$ is a random lower semicontinuous function (a normal integrand)~\cite[Exs.~14.29 and 14.30, Prop.~14.44(c)]{rockafellar_variational_1998}, and therefore $\omega\mapsto\mathcal{S}_n^\lambda(\omega)$ is a measurable closed-valued mapping~\cite[Thm.~14.37]{rockafellar_variational_1998}. Note that no coercivity is required of the loss itself: at a fixed $\lambda>0$ the level-boundedness of both risks comes from that of $R$ alone. Indeed, we require $R$ to be \emph{level-bounded} in the sense of~\cite[Def.~1.8]{rockafellar_variational_1998} and \cref{lem:levelset_bound} transfers this to the risks. Combined with lower semicontinuity, the infimum is finite and attained on a compact set~\cite[Thm.~1.9]{rockafellar_variational_1998}. Furthermore, level-boundedness of $R$ is introduced here as epi-convergence of $\mathcal{J}^{\lambda}_{n}$ to $\mathcal{J}^{\lambda}$ does not suffice to guarantee that $\mathcal{J}_{n}^{\lambda,\star} \rightarrow \mathcal{J}^{\lambda, \star}$ and $\dist{\mathcal{S}^{\lambda}_{n}}{\mathcal{S}^{\lambda}}\rightarrow0$ (see~\cite[Chap.~7, Sec.~E]{rockafellar_variational_1998}).

\begin{remark}[Lower semicontinuity of $\mathcal{J}^\lambda$]\label{rem:lsc}
    Under \cref{hyp:fun}, $\mathcal{J}^\lambda$ is lower semicontinuous on $\mathcal{M}$. Indeed $\ell\geq C$, so for $\phi_k\to\phi$ Fatou's lemma applied to $(\ell(X_1,\phi_k)-C)_k$ gives
    \begin{align}
        \liminf_k \mathbb{E}\left[\ell(X_1,\phi_k)\right] \geq \mathbb{E}\left[\liminf_k \ell(X_1,\phi_k)\right] = \mathbb{E}\left[\ell(X_1,\phi)\right] \,,
    \end{align}
    using continuity of $\ell(x,\cdot)$. Adding the lower semicontinuous term $\lambda R$ preserves lower semicontinuity. In particular, $\lev{\leq\alpha}\mathcal{J}^\lambda$ is closed for every $\alpha$. If moreover $\ell(\cdot,\phi_0)\in L^1(\mu)$ for some $\phi_0\in\mathcal{M}$ (which \cref{hyp:lipschitz}\ref{hyp:subg} will enforce), then $\mathcal{J}^\lambda$ is proper, and for $\lambda>0$ it is level-bounded (see \cref{lem:levelset_bound}) thus $\mathcal{J}^{\lambda,\star}$ is finite and attained on the compact set $\mathcal{S}^\lambda\neq\emptyset$.
\end{remark}

\subsubsection{Subgaussian centered increments}

\cref{hyp:lipschitz} controls the fluctuations of loss differences directly. The increment condition drives the empirical-process bounds. The reference-point condition is used to confine empirical minimizers through concentration of a loss value.

\begin{assumption}[Subgaussian centered increments]\label{hyp:lipschitz}
    We assume that:
    \begin{enumerate}
        \item\label{hyp:subg} For every $\phi\in\mathcal{M}$, $\ell(X_1,\phi)$ is integrable, and for some $\phi_0\in\mathcal{M}$,
        \begin{align}
            \nu_{\phi_0}\coloneqq\left\|\ell(X_1,\phi_0)-\mathbb{E}[\ell(X_1,\phi_0)]\right\|_{\Psi_1}<\infty .
        \end{align}
        \item\label{hyp:increments} There exists $L\in(0,\infty)$ such that, for all $\phi,\psi\in\mathcal{M}$,
        \begin{align}\label{eq:def_L}
            \left\|\ell(X_1,\phi)-\ell(X_1,\psi)-\mathbb{E}\left[\ell(X_1,\phi)-\ell(X_1,\psi)\right]\right\|_{\Psi_2}
            \leq L\|\phi-\psi\| .
        \end{align}
    \end{enumerate}
\end{assumption}

We write $\nu_\phi\coloneqq\|\ell(X_1,\phi)-\mathbb{E}[\ell(X_1,\phi)]\|_{\Psi_1}$ and $\sigma_\phi\coloneqq\|\ell(X_1,\phi)-\mathbb{E}[\ell(X_1,\phi)]\|_{\Psi_2}$. By \cref{lem:uniform_subgaussian}, $\nu_\phi$ is finite everywhere and bounded on bounded sets. The same holds for $\sigma_\phi$ if it is finite at one point. This stronger condition is only imposed where needed.
Note that \cref{hyp:lipschitz}\ref{hyp:increments} is assumption (M6) in~\cite[Sec.~5.3.2]{shapiro2009lectures} up to constants.

\begin{remark}[Sufficient conditions and squared loss]\label{rem:increment_examples}
    Suppose $\ell(x,\cdot)$ is $M_x$-Lipschitz for a nonnegative measurable $M_x$ with $\|M_{X_1}\|_{\Psi_2}<\infty$, and $\ell(X_1,\phi_0)$ is subexponential at one point. Then all loss values are integrable, and monotonicity of the Orlicz norm and the centering inequality~\cite[Lemma~2.7.8]{Vershynin2026} give~\eqref{eq:def_L} with $L=c_\sigma\|M_{X_1}\|_{\Psi_2}$ for an absolute constant $c_\sigma$. In particular, Lipschitz losses with a subgaussian Lipschitz constant and a subgaussian loss value at one point satisfy \cref{hyp:lipschitz}. When using this sufficient condition, we write
    \begin{align}\label{eq:lipschitz_notation}
        M\coloneqq\mathbb{E}[M_{X_1}],\qquad M_n\coloneqq\frac1n\sum_{j=1}^nM_{X_j},\qquad
        \sigma\coloneqq\|M_{X_1}-M\|_{\Psi_2}.
    \end{align}
    In this case $\mathcal{J}^0$ and $\mathcal{J}_n^0$ are respectively $M$- and $M_n$-Lipschitz, and $\mathcal{J}_n^\lambda-\mathcal{J}^\lambda$ is $(M+M_n)$-Lipschitz.

    The increment condition also covers losses that are not globally Lipschitz. Let $\mathcal{M}=\real^p$ and $\ell(x,\phi)=\|x-\phi\|^2$, and assume $X_1$ is a subgaussian vector of $\real^p$, in the sense that
    \begin{align*}
        K_X\coloneqq\sup_{\|u\|=1}\|\langle u,X_1-\mathbb{E}X_1\rangle\|_{\Psi_2}<\infty .
    \end{align*}
    Expanding the squares gives
    \begin{align}
        \ell(X_1,\phi)-\ell(X_1,\psi)-\mathbb{E}[\ell(X_1,\phi)-\ell(X_1,\psi)]
        =-2\langle X_1-\mathbb{E}X_1,\phi-\psi\rangle .
    \end{align}
    Thus~\eqref{eq:def_L} holds on the whole space with $L=2K_X$, although $\phi\mapsto\|x-\phi\|^2$ is not globally Lipschitz. Each loss value is subexponential, since it is a finite sum of squares of subgaussian coordinates~\cite[Sec.~2.8]{Vershynin2026}, so the reference-point condition holds as well. For Gaussian data these loss values are generally not subgaussian. This is why \cref{hyp:lipschitz}\ref{hyp:subg} only requires a subexponential reference value.

    Finally, without any Lipschitz assumption, \cref{hyp:fun,hyp:lipschitz} make $\mathcal{J}^0$ continuous, so that $\mathcal{J}_n^\lambda-\mathcal{J}^\lambda$ has continuous paths, as needed for chaining (see the discussion after \cref{lem:dudley}).
\end{remark}

\subsubsection{Nondegenerate minimizers}

Finally, we state our assumption on the sets of (global) minimizers.\footnote{We will only use this assumption when $\mathcal{S}^\lambda\neq\emptyset$ (see \cref{rem:lsc}).} Informally, we rely on local quadratic growth of the true risk around its global minimizers, in the set-relative form of~\cite[Cor.~7.65(b)]{rockafellar_variational_1998} (see also~\cite[Thm.~13.24(c)]{rockafellar_variational_1998} for its point-relative, second-subderivative characterization).

Statistically, it is the curvature condition under which excess risk controls parametric error, see~\cite[Thm.~5.52]{vandervaart1998asymptotic} and~\cite{schreuder2020nonasymptotic}.
This is very close to~\cite[Assumption~2]{escande2024}, where the growth is assumed to hold on a sublevel set of $\mathcal{J}^\lambda$ rather than on a neighborhood of $\mathcal{S}^\lambda$, and to that of Sch\"otz~\cite{schotz2019convergence} on the whole parameter space.

\begin{assumption}[Local quadratic growth]\label{hyp:hessian}
    There exist a radius $r > 0$ and a constant $\tau > 0$ such that for any $\psi \in \mathcal{U}_r^{\lambda} \coloneqq \left( \mathcal{S}^{\lambda} + r \mathbb{B} \right) \cap \mathcal{M}$,
    \begin{align}\label{eq:quadratic_growth}
        \mathcal{J}^{\lambda}(\psi) - \mathcal{J}^{\lambda, \star} \geq \frac{\tau}{2} {\dist{\psi}{\mathcal{S}^{\lambda}}}^{2},
    \end{align}
    where $\mathcal{S}^{\lambda} + r \mathbb{B}$ stands for the Minkowski sum of $\mathcal{S}^{\lambda}$ with a ball of radius $r$.
\end{assumption}

\section{Our approach and a first result}\label{sec:regularized}

In this section, we first present an overview of the techniques used in this work and how we combine them. Then, we put them into action and show that, for regularized objectives (i.e.\ when $\lambda_n\equiv \lambda > 0$),\footnote{Given random variables $(Z_n)_{n\geq1}$ and positive reals $(a_n)_{n\geq1}$, we write $ Z_n = \mathcal{O}_{\mathbb{P}}(a_n)$ whenever $\lim_{K\to\infty}\ \limsup_{n\to\infty}\ \mathbb{P}\left[ |Z_n| > K a_n \right] = 0  $, that is, $Z_n/a_n$ is bounded in probability, see~\cite[Sec.~2.2]{vandervaart1998asymptotic}. In such statements, $p$ and the constants of the problem are fixed.
}
\begin{align}\label{eq:goal_rate}
    \dist{\mathcal{S}_{n}^{\lambda}}{\mathcal{S}^{\lambda}}^{2} \;=\; \mathcal{O}_{\mathbb{P}}\left( \sqrt{\frac{p}{n}} \right) \,.
\end{align}
Even though this rate will be improved in the following sections, this first version gives a good grasp of the techniques and results of the paper.

\subsection{General overview}

Our approach borrows from the theory of \emph{epi-convergence}, that is, the notion designed so that convergence of functions entails convergence of their minimizers. In particular, we mimic its localization principle, based on lower semicontinuity and level-boundedness. We use its measure of convergence of minimizer sets, the one-sided excess distance. However, the qualitative convergence step is replaced by quantitative concentration.
We refer to~\cite[Chap.~7]{rockafellar_variational_1998} for a detailed treatment and the history of epi-, infimal, $\Gamma$- and Mosco convergence. We also mention the relationship between epi-convergence of convex functions and graphical convergence of their subgradient mappings~\cite{Attouch1977}.

A sequence $(f_n)_{n\geq1}$ of functions on $\mathcal{M}$ \emph{epi-converges} to $f$ when, at every $\phi\in\mathcal{M}$,
\begin{align}\label{eq:epiconvergence}
    \liminf_{n} f_n(\phi_n) \geq f(\phi) \quad\text{for every } \phi_n\to\phi, \quad \text{and}\quad
    \limsup_{n} f_n(\phi_n) \leq f(\phi) \quad\text{for some } \phi_n\to\phi \,.
\end{align}
In turn, this implies convergence of the minimizers: if $f_n$ epi-converges to $f$ and the $f_n$ are suitably level-bounded, then $\inf f_n\to\inf f$ and every cluster point of a sequence of $\varepsilon_n$-minimizers of $f_n$, with $\varepsilon_n\to0$, minimizes $f$~\cite[Thm.~7.33]{rockafellar_variational_1998}.

For random lower semicontinuous functions, this notion can be made to hold almost surely. This is developed in the epi-consistency theory of King and Wets~\cite{KingWets1990} for convex functions and in the law of large numbers for random lower semicontinuous functions of Artstein and Wets~\cite{artstein1995consistency} and Korf and Wets~\cite{KorfWets2001}. More recently, this was used in~\cite{royset2020variational} for constrained $M$-estimators and in~\cite{royset_approximations_2020} in a similar setting. It yields under mild assumptions that $\dist{\mathcal{S}_n^{\lambda_n}}{\mathcal{S}^\lambda}\to0$ almost surely, for the one-sided excess distance of \cref{sec:loss_risk}.
However, little is known about the \emph{rate} of this convergence. Although Royset~\cite[Sec.~5]{royset_approximations_2020} bounds other quantities, in a setting of upper semicontinuous functions, we rely on the same general principle of localizing, concentrating the functions, and then transferring the rate to the excess distance.

More precisely, our approach as detailed in this section is:
\begin{itemize}
    \item \emph{Step 1: rate of the excess risk of the empirical minimizers (\cref{sec:step1}).} We provide a rate on
    \begin{align}
        \sup_{\phi_n^{\lambda,\star}\in\mathcal{S}_n^\lambda} \mathcal{J}^\lambda(\phi_n^{\lambda,\star}) - \mathcal{J}^{\lambda,\star}
    \end{align}
    (the excess \emph{true} risk at the \emph{empirical} minimizers) with high probability. To do so, we bound this excess risk by the increments of the centered process $\mathcal{J}_n^\lambda-\mathcal{J}^\lambda$ over a deterministic compact set (allowed by \cref{prop:determinist_ERM_geometry}) and control these increments by chaining (\cref{lemma:basin_convergence}).\footnote{The chaining itself is standard (see e.g.~\cite[Chap.~8]{Vershynin2026}) but its application needs a \emph{localization} step we borrow from the variational-analysis literature (see~\cite[Ex.~7.32]{rockafellar_variational_1998},~\cite[Thm.~5.3]{shapiro2009lectures},~\cite{Romisch2003}). Indeed, level-boundedness confines $\mathcal{S}^\lambda$, and with high probability $\mathcal{S}_n^\lambda$, to a compact set $\mathcal{K}$ that does not depend on the sample. The supremum of the process is then taken over a fixed index set, whose metric entropy is that of a bounded subset of $\real^p$.}

    \item \emph{Step 2: from excess risk to distance (\cref{sec:step2}).} We provide a threshold $\varepsilon_r>0$ below which the sublevel set $\lev{\leq\mathcal{J}^{\lambda,\star}+\varepsilon_r}\mathcal{J}^\lambda$ is contained in the region $\mathcal{U}_r^\lambda$ where the growth condition~\eqref{eq:quadratic_growth} of \cref{hyp:hessian} is available. This allows us to pass from the excess risk to $\dist{\mathcal{S}_{n}^{\lambda}}{\mathcal{S}^{\lambda}}^{2}$ directly using the local geometry of the function (\cref{lem:quadratic_growth_sublevelset}).

    \item \emph{Step 3: rate of the excess distance (\cref{ssec:proof_set_convergence}).} Finally, we distinguish two cases. Either the excess risk is small, and then so is the distance by Step 2. Or the excess risk is large, which has low probability as long as the empirical minimizers stay in a compact set. This last event has high probability. Putting together all these events and balancing probabilities, we obtain the rate claimed in Eq.~\eqref{eq:goal_rate} (\cref{thm:set_convergence}).
\end{itemize}

The remainder of the section is devoted to the development of these arguments and the formal statements of the results (\cref{sec:step1,sec:step2,ssec:proof_set_convergence}) followed by a discussion (\cref{sec:discuss1}). Intermediate results are deferred to \cref{app:tech_lemmas,app:proofs_regularized}.

\subsection{Localization and basin convergence}\label{sec:step1}

The purpose of this part is to provide a rate for basin convergence (\cref{lemma:basin_convergence} below).
This is enabled by our assumptions and in particular subgaussian concentration.

\begin{restatable}[Empirical risk geometry]{proposition}{ermgeo}\label{prop:determinist_ERM_geometry}
    Let \cref{hyp:lipschitz,hyp:fun} hold and $\lambda>0$. Then, for any $n\geq1$ and $\delta \in \left( e^{-2n}, 1 \right)$, there is an event $\mathcal{C}=\mathcal{C}(\delta)$, with $\mathbb{P}[\mathcal{C}]\geq1-\delta$, on which all the following hold:
    \begin{enumerate}
        \item $  \mathcal{J}_{n}^{\lambda,\star} \leq \mathcal{J}^{\lambda, \star} + C_{\mathcal{J}} \sqrt{\frac{\log(4/\delta)}{n}} \leq  \mathcal{J}^{\lambda, \star} +2 C_{\mathcal{J}}$;
        \item $\mathcal{S}_{n}^{\lambda} \subset \lev{\leq \alpha} \mathcal{J}_{n}^{\lambda} \subset \mathcal{K}$ and $\mathcal{S}^{\lambda} \subset \lev{\leq \alpha} \mathcal{J}^{\lambda} \subset \mathcal{K}$;\label{prop:determinist_ERM_geometry:min}
        \item for any $\varepsilon >0$, $\epsargmin \mathcal{J}^{\lambda} \subset \mathcal{K}^{(\varepsilon)}$ and $\epsargmin \mathcal{J}_{n}^{\lambda}  \subset \mathcal{K}^{(\varepsilon)}$;\label{prop:determinist_ERM_geometry:eps}
    \end{enumerate}
    where $C_{\mathcal{J}}\geq0$ and $\alpha\in\real$ are deterministic and depend only on the problem data, not on $n$ or $\delta$.
    Moreover, $\mathcal{K}$ is a deterministic compact nonempty set and $(\mathcal{K}^{(\varepsilon)})_\varepsilon$ is a family of deterministic compact nonempty sets such that $\mathcal{K}\subseteq\mathcal{K}^{(\varepsilon)}$ for every $\varepsilon>0$. Neither $\mathcal{K}$ nor $\mathcal{K}^{(\varepsilon)}$ depends on $n$ or $\delta$.
\end{restatable}

Note that if the additional Lipschitz condition of \cref{rem:increment_examples} holds, the same event can also be chosen so that $M_n\leq M+C_1\sqrt{\log(4/\delta)/n}\leq M+2C_1$, where $C_1=\sigma/\sqrt c$ and $c$ is the constant of \cref{lem:hoeffding}.

\begin{figure}[htbp]
    \centering
    \definecolor{s100}{HTML}{CDE2FB}
\definecolor{s250}{HTML}{86B6EF}
\definecolor{s400}{HTML}{3987E5}
\definecolor{s550}{HTML}{1C5CAB}
\definecolor{s700}{HTML}{0D366B}
\definecolor{ink}{HTML}{1F1F1E}
\definecolor{inkmuted}{HTML}{6B6A66}
\definecolor{accent}{HTML}{C2410C}
\tikzset{empmin/.style={cross out, draw=accent, line width=0.8pt, line cap=round, inner sep=0pt, minimum size=1.7mm}}

\def\snscale{0.72}
\begin{tikzpicture}[font=\normalsize, line join=round, scale=\snscale]
  \def\r{0.6}

  \path[fill=inkmuted!6, draw=inkmuted, thick]
    plot[smooth cycle, tension=0.8] coordinates
      {(-5.6,0.2) (-4.7,3.1) (-1.2,4.2) (2.6,4.1) (5.6,2.6) (6.1,-0.6) (4.6,-3.6) (0.4,-4.2) (-3.8,-3.6)};
  \node[text=inkmuted] at (4.9,-2.3) {$\mathcal{M}$};

  \def\Kpath{plot[smooth cycle, tension=0.85] coordinates
      {(-3.7,0.1) (-2.9,2.1) (-0.4,2.35) (2.1,2.0) (3.5,0.6) (3.1,-1.6) (0.6,-2.25) (-2.4,-1.8)}}
  \path[fill=s100!55] \Kpath;
  \node[text=s700] at (-2.4,-1.25) {$\mathcal{K}$};

  \def\Dl{3.845}
  \fill (0,0) circle (1.2pt) node[anchor=north, inner sep=2pt] {$0$};
  \fill[ink] (-3.653,1.198) circle (1.6pt);
  \draw[ink, ->, >=stealth] (0,0) -- (178:\Dl) node[pos=0.55, anchor=north, inner sep=2pt] {$D_\lambda$};
  \node[text=ink] at (0.2,3.35) {$\mathbb{B}(0,D_\lambda)$};

  \def\curve{(-1.9,0.9) .. controls (-0.9,1.9) and (0.6,1.7) .. (1.1,0.8)}
  \def\pt{(0.9,-1.25)}
  \def\ptb{(3.3,-0.6)}
  \draw[s400, line width=2*\r*\snscale cm+1.2pt, line cap=round] \curve;
  \fill[s400] \pt circle (\r+0.021);
  \fill[s400] \ptb circle (\r+0.021);
  \draw[s250!70, line width=2*\r*\snscale cm, line cap=round] \curve;
  \fill[s250!70] \pt circle (\r);
  \fill[s250!70] \ptb circle (\r);
  \draw[s550, thick] \Kpath;
  \draw[s700, very thick] \curve;
  \fill[s700] \pt circle (1.8pt);
  \fill[s700] \ptb circle (1.8pt);
  \draw[ink, thick, dashed] (0,0) circle (\Dl);

  \draw[ink, <->, >=stealth] \pt -- ++(-30:\r) node[pos=0.5, anchor=60, inner sep=1.5pt, font=\normalsize] {$r$};

  \def\snlw{0.8pt}
  \draw[accent, line width=\snlw, line cap=round] plot[smooth] coordinates {(-1.179,1.206) (-0.86,1.326) (-0.539,1.387)};
  \foreach \p in {(0.55,1.42), (0.7,-1.05), (3.15,-0.9), (-1.2,-0.6)}
    {\node[empmin] at \p {};}

  \node[text=s700, inner sep=0.5pt] (S) at (1.75,0.05) {$\mathcal{S}^\lambda$};
  \draw[s700, thin, shorten <=4.7pt] (S.center) -- (1.0177,0.9297);
  \draw[s700, thin, shorten <=7pt] (S.center) -- \pt;
  \draw[s700, thin, shorten <=6.95pt] (S.center) -- \ptb;

  \node[text=s550, anchor=west] at (4.1,0.9) {$\mathcal{U}_r^\lambda$};
  \draw[s550, thin] (4.15,0.85) -- (3.32,-0.24);

  \begin{scope}[shift={(-0.95,6.6)}]
    \node[empmin] at (-4.6,-2.45) {};
    \node[text=accent, anchor=base west, inner sep=0pt] at (-4.43,-2.62) {,};
    \draw[accent, line width=\snlw, line cap=round] (-4.2,-2.58) .. controls (-4.05,-2.42) and (-3.95,-2.36) .. (-3.78,-2.34);
    \node[text=accent, anchor=west, inner sep=1pt] at (-3.7,-2.45) { : $\mathcal{S}_n^\lambda$};
  \end{scope}

\end{tikzpicture}
    \caption{Nesting of the sets for $\lambda>0$.
    The set $\mathcal{S}^\lambda$ of true minimizers is contained in the deterministic compact set $\mathcal{K}\subseteq\mathcal{M}$ of \cref{prop:determinist_ERM_geometry}, and so is the set $\mathcal{S}_n^\lambda$ of empirical minimizers (in orange) on the event $\mathcal{C}(\delta)$.
    The set $\mathcal{K}$ is contained in the ball $\ball{0}{D_\lambda}$ (dashed) of radius $D_\lambda=\sup_{\phi\in\mathcal{K}}\|\phi\|$, see~\eqref{eq:fixed_radius}, which touches $\mathcal{K}$ at its farthest point from the origin ($\bullet$).
    The growth region $\mathcal{U}_r^\lambda$ of \cref{hyp:hessian} is the $r$-neighborhood of $\mathcal{S}^\lambda$ within $\mathcal{M}$. It need not be contained in $\mathcal{K}$.}\label{fig:set_nesting}
\end{figure}
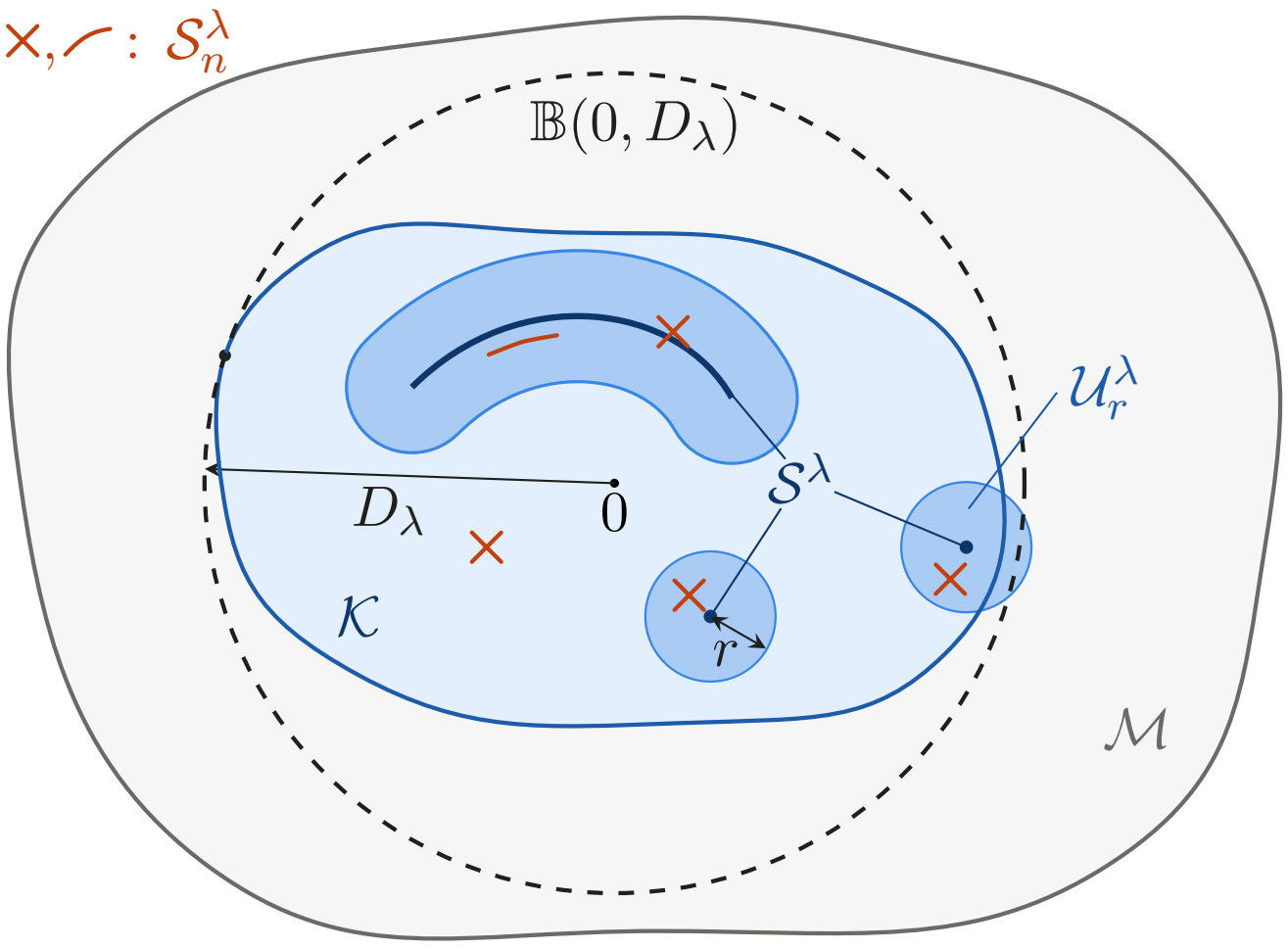

We now use \cref{prop:determinist_ERM_geometry} to localize and obtain a basin convergence rate. Since $\mathcal{K}$ is compact,
\begin{align}\label{eq:fixed_radius}
    D_\lambda\coloneqq\sup_{\phi\in\mathcal{K}}\|\phi\|<\infty
\end{align}
is deterministic and independent of $n$, and $\mathcal{K}\subseteq\ball{0}{D_\lambda}$. We localize on a ball $\ball{0}{D}$ with $D\geq D_\lambda$ rather than on $\mathcal{K}$ itself. The nesting of the sets at play is illustrated in \cref{fig:set_nesting}.

\begin{lemma}[Convergence to basin]\label{lemma:basin_convergence}
    Suppose \cref{hyp:lipschitz,hyp:fun} hold, let $\lambda>0$, $n\geq1$ and $D\geq D_\lambda$, and let $\mathcal{C}\coloneqq\mathcal{C}(2e^{-2n})$ be the event of \cref{prop:determinist_ERM_geometry}, with $\mathbb{P}[\mathcal{C}^c]\leq2e^{-2n}$.
    \begin{enumerate}[(i)]
        \item\label{it:basin-conf} On $\mathcal{C}$, $\mathcal{S}_n^\lambda\subseteq\ball{0}{D}$ and $\mathcal{S}^\lambda\subseteq\ball{0}{D}$. In particular, the first inclusion holds with probability at least $1-2e^{-2n}$.
        \item\label{it:basin-excess} For every $t\geq0$, with probability at least $1-2e^{-2n}-2e^{-t}$, the event $\mathcal{C}$ holds and
        \begin{equation}\label{eq:basin_convergence}
            \sup_{\phi_{n}^{\lambda, \star} \in \mathcal{S}^{\lambda}_{n}} \mathcal{J}^{\lambda}(\phi_{n}^{\lambda, \star}) - \mathcal{J}^{\lambda, \star} \leq \frac{C_0LD}{\sqrt n}\left(\sqrt p+\sqrt t\right),
        \end{equation}
    \end{enumerate}
    where $C_0\coloneqq2C_Z$, with $C_Z$ the absolute constant of \cref{lem:chaining_diameter}, $L$ is as in~\eqref{eq:def_L} and $D_\lambda$ as in~\eqref{eq:fixed_radius}.
\end{lemma}

The supremum in~\eqref{eq:basin_convergence} is a random variable, since $\mathcal{S}_n^\lambda$ is a measurable closed-valued mapping (see after \cref{hyp:fun}) and $\mathcal{J}^\lambda$ is lower semicontinuous~\cite[Thm.~14.37]{rockafellar_variational_1998}.

\begin{proof}
    The proof has three steps. We first localize the minimizers of both risks in the deterministic ball $\ball{0}{D}$. We then reduce the excess risk to an increment of the centered empirical process over this ball. Finally, we bound these increments by chaining.

    \noindent\underline{Step 1: localization.}
    Apply \cref{prop:determinist_ERM_geometry} at level $\delta\coloneqq2e^{-2n}\in(e^{-2n},1)$: the event $\mathcal{C}=\mathcal{C}(2e^{-2n})$ has probability at least $1-2e^{-2n}$ and, on $\mathcal{C}$,
    \begin{align}\label{eq:basin_localization}
        \mathcal{S}_{n}^{\lambda} \subset \mathcal{K}\subseteq\ball{0}{D} \qquad \text{and} \qquad \mathcal{S}^{\lambda} \subset \mathcal{K}\subseteq\ball{0}{D} ,
    \end{align}
    where $\mathcal{S}^\lambda$ is nonempty (see \cref{rem:lsc}). The set $\mathcal{S}_n^\lambda$ is also nonempty, since $\mathcal{J}_n^\lambda$ is lower semicontinuous with bounded sublevel sets (see \cref{lem:levelset_bound}).

    \noindent\underline{Step 2: basic inequality.}
    Let us define the centered empirical process
    \begin{align}\label{eq:def_Delta_n}
        \Delta_n \coloneqq \mathcal{J}_n^\lambda-\mathcal{J}^\lambda = \frac1n\sum_{j=1}^n\left(\ell(X_j,\cdot)-\mathbb{E}\left[\ell(X_1,\cdot)\right]\right) \,,
    \end{align}
    in which the regularization cancels. Work on $\mathcal{C}$, fix $\phi^{\lambda,\star}\in\mathcal{S}^\lambda$ and let $\phi_n^{\lambda,\star}\in\mathcal{S}_n^\lambda$. Writing $\mathcal{J}^\lambda=\mathcal{J}_n^\lambda-\Delta_n$ at both points and using the optimality of $\phi_n^{\lambda,\star}$ for $\mathcal{J}_n^\lambda$, i.e.\ $\mathcal{J}_n^\lambda(\phi_n^{\lambda,\star})\leq\mathcal{J}_n^\lambda(\phi^{\lambda,\star})$, we get
    \begin{align}
        \mathcal{J}^{\lambda}(\phi_{n}^{\lambda,\star}) - \mathcal{J}^{\lambda,\star}
        &= \left[\mathcal{J}_n^{\lambda}(\phi_{n}^{\lambda,\star}) - \mathcal{J}_n^{\lambda}(\phi^{\lambda,\star})\right] + \Delta_n(\phi^{\lambda,\star}) - \Delta_n(\phi_n^{\lambda,\star}) \\
        &\leq \sup_{\phi,\psi\in T_D} \left|\Delta_n(\phi)-\Delta_n(\psi)\right| \eqqcolon \mathsf{W}_n \,,
    \end{align}
    where $T_D\coloneqq\mathcal{M}\cap\ball{0}{D}$ and the last step uses~\eqref{eq:basin_localization}. The right-hand side does not depend on $\phi_n^{\lambda,\star}$ so
    \begin{align}\label{eq:basin_basic}
        \sup_{\phi_{n}^{\lambda, \star} \in \mathcal{S}^{\lambda}_{n}} \mathcal{J}^{\lambda}(\phi_{n}^{\lambda, \star}) - \mathcal{J}^{\lambda, \star} \leq \mathsf{W}_n \qquad\text{on } \mathcal{C} \,.
    \end{align}

    \noindent\underline{Step 3: chaining over $T_D$.}
    The set $T_D$ is deterministic, contains $\mathcal{S}^\lambda$ by~\eqref{eq:basin_localization}, and has diameter at most $2D$. Since $\Delta_n=\mathcal{J}_n^0-\mathcal{J}^0$, \cref{lem:chaining_diameter} with $T=T_D$, $D'=2D$ and $u=t$ shows that $\mathsf{W}_n$ is a random variable and, for every $t\geq0$,
    \begin{align}\label{eq:basin_chaining}
        \mathbb{P}\left[\mathsf{W}_n > \frac{C_0LD}{\sqrt n}\left(\sqrt p+\sqrt t\right)\right] \leq 2e^{-t} .
    \end{align}

    \noindent\underline{Conclusion.}
    Item~\ref{it:basin-conf} is~\eqref{eq:basin_localization}, and $\mathbb{P}[\mathcal{C}^c]\leq2e^{-2n}$ by Step~1. For~\ref{it:basin-excess},~\eqref{eq:basin_basic} shows that~\eqref{eq:basin_convergence} holds on $\mathcal{C}\cap\{\mathsf{W}_n\leq C_0LD(\sqrt p+\sqrt t)/\sqrt n\}$, and a union bound with~\eqref{eq:basin_chaining} shows that this event has probability at least $1-2e^{-2n}-2e^{-t}$.
\end{proof}

\begin{remark}[Concentration on a net of $\mathcal{K}$]\label{rem:basin_chaining}
    Under the additional Lipschitz condition of \cref{rem:increment_examples} and $\sigma_{\phi}<\infty$ at some point $\phi\in\mathcal{M}$, a result similar to \cref{lemma:basin_convergence} can be obtained more directly by covering $\mathcal{K}$ by a single $\gamma$-net. This is done in the proofs of Royset~\cite{royset_approximations_2020} or~\cite[Thm.~5.18, Cor.~5.19 and Thm.~7.65]{shapiro2009lectures}. As $\mathcal{K}$ and thus the covering are deterministic, we can apply Hoeffding's inequality at each of its $(2\diam{\mathcal{K}}\sqrt p/\gamma)^p$ points. We then go from the net to $\mathcal{K}$ through the Lipschitz constants $M$ and $M_n$. This requires $M_n$ to concentrate around $M$, which imposes a lower bound on $n$. Balancing $\gamma$ and the union bound costs a factor $\sqrt{\log n}$ which propagates in the final rate. We report this result as \cref{lemma:basin_convergence_net} in \cref{apx:no_chaining} for completeness, and refer to the textbook~\cite[Sec.~5.3]{shapiro2009lectures} for further discussions and extensions to different growth conditions. Chaining avoids these issues by using nets at different scales.
\end{remark}

\subsection{From excess risk to distance}\label{sec:step2}

\begin{figure}[htbp]
    \centering
    \definecolor{s100}{HTML}{CDE2FB}
\definecolor{s250}{HTML}{86B6EF}
\definecolor{s400}{HTML}{3987E5}
\definecolor{s550}{HTML}{1C5CAB}
\definecolor{s700}{HTML}{0D366B}
\definecolor{ink}{HTML}{1F1F1E}
\definecolor{inkmuted}{HTML}{6B6A66}
\definecolor{accent}{HTML}{C2410C}
\begin{tikzpicture}[font=\normalsize,
  declare function={
    qgJ(\x) = 0.035*\x*\x + 1 - exp(-(\x+1.6)^2/0.35) - 0.9699*exp(-(\x-1.3)^2/0.35)
              - 0.78*exp(-(\x-3.35)^2/0.22) - 0.81*exp(-(\x+3.55)^2/0.22) - 0.08851;
    qgphi(\x) = (\x<=-0.19134) ? \x : ((\x<0.93378) ? -0.19134+(\x+0.19134)*1.31108
              : ((\x<=1.63378) ? 1.28378 : 1.28378+(\x-1.63378)*1.14192));
    qgd(\x) = max(0.93378-\x, max(0, \x-1.63378));
  }]
  \def\sa{-1.581}\def\sb{1.284}
  \def\ia{0.934}\def\ib{1.634}
  \def\rr{0.8}
  \def\tauv{2.3}
  \def\eps{0.26}
  \def\um{0.475}
  \begin{axis}[
      width=0.9\linewidth, height=5cm,
      xmin=-4.4, xmax=4.4, ymin=-0.2, ymax=1.45,
      axis lines=none, clip=false,
    ]
    \fill[s100!70] (axis cs:\sa-\rr,-0.2) rectangle (axis cs:\sa+\rr,1.45);
    \fill[s100!70] (axis cs:\ia-\rr,-0.2) rectangle (axis cs:\ib+\rr,1.45);
    \draw[ink] (axis cs:-4.4,0) -- (axis cs:4.4,0);
    \draw[accent, dashed] (axis cs:-4.4,\eps) -- (axis cs:4.4,\eps);
    \draw[ink, densely dotted] (axis cs:-4.4,2*\eps) -- (axis cs:4.4,2*\eps);
    \node[ink, anchor=east] at (axis cs:-4.4,0) {$\mathcal{J}^{\lambda,\star}$};
    \node[accent, anchor=east] at (axis cs:-4.4,\eps) {$\mathcal{J}^{\lambda,\star}+\varepsilon_r$};
    \node[ink, anchor=east] at (axis cs:-4.4,2*\eps) {$\mathcal{J}^{\lambda,\star}+2\varepsilon_r$};
    \addplot[s550, thick, dashed, domain=\sa-\rr:\sa+\rr, samples=40] {\tauv/2*(x-\sa)^2};
    \addplot[s550, thick, dashed, domain=\ia-\rr:\ib+\rr, samples=80] {\tauv/2*qgd(x)^2};
    \addplot[s700, very thick, domain=-4.1:4.1, samples=500] {qgJ(qgphi(x))};
    \fill[s700] (axis cs:\sa,0) circle (2.2pt);
    \draw[s700, line width=3pt] (axis cs:\ia,0) -- (axis cs:\ib,0);
    \draw[s700, fill=white, thick] (axis cs:3.414,0.520) circle (2.2pt);
    \draw[s700, fill=white, thick] (axis cs:-3.516,0.538) circle (2.2pt);
    \draw[ink, <->, >=stealth] (axis cs:3.414,0.02) -- (axis cs:3.414,0.50);
    \node[ink, anchor=north] at (axis cs:3.414,-0.03) {gap $=2\varepsilon_r$};
    \draw[accent, line width=2.4pt] (axis cs:-1.897,-0.1) -- (axis cs:-1.251,-0.1);
    \draw[accent, line width=2.4pt] (axis cs:0.679,-0.1) -- (axis cs:1.916,-0.1);
    \draw[ink, |<->|, >=stealth] (axis cs:\ib,-0.17) -- (axis cs:\ib+\um,-0.17) node[pos=0.5, anchor=north, inner sep=1.5pt, yshift=-2pt] {$\sqrt{2\varepsilon_r/\tau}$};
    \draw[ink, <->, >=stealth] (axis cs:\sa,1.3) -- (axis cs:\sa-\rr,1.3) node[pos=0.5, anchor=south, inner sep=1.5pt] {$r$};
    \node[s550, anchor=south] at (axis cs:\sa,1.45) {$\mathcal{U}_r^\lambda$};
    \node[s550, anchor=south] at (axis cs:\sb,1.45) {$\mathcal{U}_r^\lambda$};
    \node[s700, anchor=north] (sl) at (axis cs:-0.3,0.02) {$\mathcal{S}^\lambda$};
    \draw[s700, thin] (sl.west) -- (axis cs:\sa,0);
    \draw[s700, thin] (sl.east) -- (axis cs:1.5,0);
    \node[s550, anchor=south, fill=white, fill opacity=0.85, text opacity=1, inner sep=1.5pt] (qb) at (axis cs:-0.3,1.03) {$\mathcal{J}^{\lambda,\star}+\frac\tau2\,\mathrm{d}(\phi,\mathcal{S}^\lambda)^2$};
    \draw[s550, thin] (qb.south west) -- (axis cs:\sa+0.64,0.47);
    \draw[s550, thin] (qb.south east) -- (axis cs:\ia-0.64,0.47);
    \node[s700, anchor=south] at (axis cs:3.7,1.2) {$\mathcal{J}^\lambda$};
    \node[accent, anchor=east] (lv) at (axis cs:-2.0,-0.1) {$\lev{\leq\mathcal{J}^{\lambda,\star}+\varepsilon_r}\mathcal{J}^\lambda$};
    \node[s700, anchor=east, align=right, inner sep=1.5pt] (sp) at (axis cs:-4.45,1.0) {spurious\\minimum};
    \draw[s700, thin] (sp.east) -- (axis cs:-3.57,0.58);
  \end{axis}
\end{tikzpicture}
    \caption{Local quadratic growth and value gap, along a line through $\mathcal{M}$.
    The minimizer set $\mathcal{S}^\lambda$ consists here of an isolated point ($\bullet$) and an interval (thick segment).
    On the growth region $\mathcal{U}_r^\lambda$ (shaded in blue), $\mathcal{J}^\lambda$ is above $\mathcal{J}^{\lambda,\star}+\frac\tau2\dist{\phi}{\mathcal{S}^\lambda}^2$ (dashed), as required by \cref{hyp:hessian}.
    Outside $\mathcal{U}_r^\lambda$, $\mathcal{J}^\lambda$ is bounded away from $\mathcal{J}^{\lambda,\star}$, here by the level of the spurious local minima ($\circ$), and $\varepsilon_r$ is half this gap (capped at $1/2$, \cref{lem:quadratic_growth_sublevelset}).
    Consequently, the sublevel set $\lev{\leq\mathcal{J}^{\lambda,\star}+\varepsilon_r}\mathcal{J}^\lambda$ (thick segments in orange) is contained in $\mathcal{U}_r^\lambda$, within distance $\sqrt{2\varepsilon_r/\tau}$ of $\mathcal{S}^\lambda$ by~\eqref{eq:quadratic_growth_sublevelset}.}\label{fig:quadratic_growth}
\end{figure}
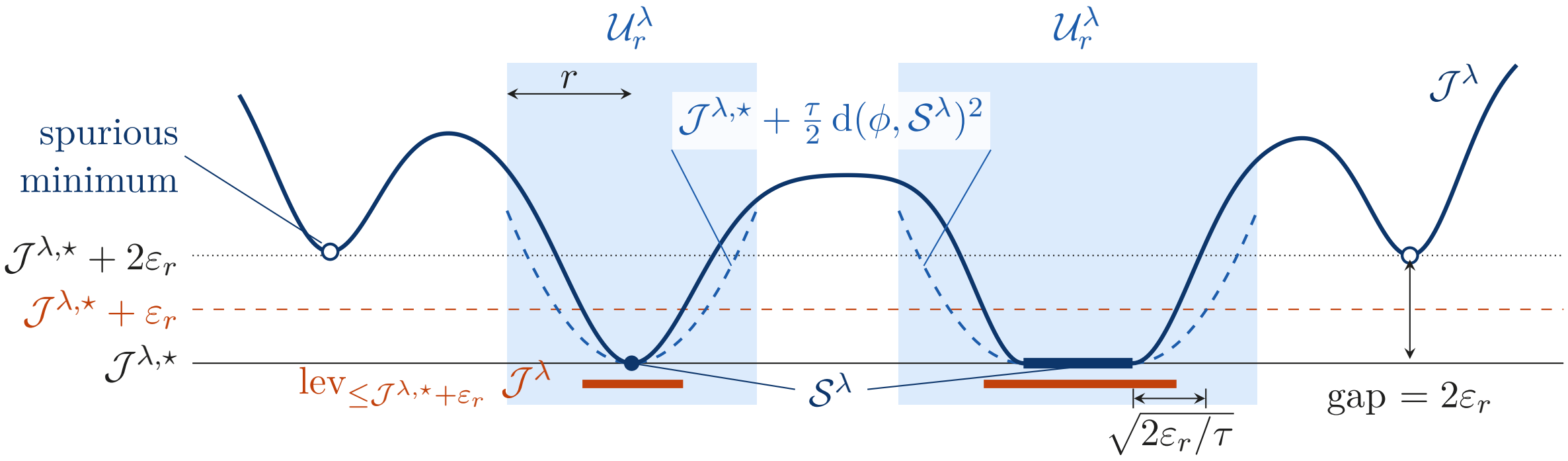

We first show, in the following lemma, that $\mathcal{J}^\lambda$ is bounded away from its infimum outside the growth region $\mathcal{U}_r^\lambda$. Both the local quadratic growth of \cref{hyp:hessian} and this value gap are illustrated in \cref{fig:quadratic_growth}. It follows that every sufficiently good approximate minimizer of $\mathcal{J}^\lambda$ belongs to $\mathcal{U}_r^\lambda$, where~\eqref{eq:quadratic_growth} converts its excess risk into a bound on its distance to $\mathcal{S}^\lambda$.

    \begin{lemma}\label{lem:quadratic_growth_sublevelset}
    Under \cref{hyp:fun,hyp:lipschitz,hyp:hessian} and for $\lambda>0$,
    \begin{align}\label{eq:value_gap_outside_basin}
        \inf_{\psi \in \mathcal{M} \setminus \mathcal{U}_r^{\lambda}} \mathcal{J}^{\lambda}(\psi) - \mathcal{J}^{\lambda, \star} > 0 \,.
    \end{align}

    Furthermore, $\varepsilon_r \coloneqq \frac{1}{2} \min\left\{1,\;\left( \inf_{\psi \in \mathcal{M} \setminus \mathcal{U}_r^{\lambda}} \mathcal{J}^{\lambda}(\psi) - \mathcal{J}^{\lambda, \star} \right)\right\}$, with the convention $\inf_\emptyset = +\infty$, is positive and satisfies
    \begin{align}\label{eq:sublevelset_in_quadratic_growth_set}
        \lev{\leq \mathcal{J}^{\lambda, \star} + \varepsilon_r} \mathcal{J}^{\lambda} \subset \mathcal{U}_r^{\lambda}
    \end{align}
    and the following inequality holds for any $\phi \in \lev{\leq \mathcal{J}^{\lambda, \star} + \varepsilon_r} \mathcal{J}^{\lambda}$, i.e.\ any $\varepsilon_r$-minimizer of $\mathcal{J}^\lambda$,
    \begin{align}\label{eq:quadratic_growth_sublevelset}
        \mathcal{J}^{\lambda} (\phi) - \mathcal{J}^{\lambda, \star} \geq \frac{\tau}{2} {\dist{\phi}{\mathcal{S}^{\lambda}}}^{2} \,.
    \end{align}
\end{lemma}

The value gap~\eqref{eq:value_gap_outside_basin} is the positivity of the growth function of~\cite[Thm.~7.64]{rockafellar_variational_1998}. \Cref{hyp:hessian} is the growth condition of~\cite[Cor.~7.65(b)]{rockafellar_variational_1998}, and combining the two leads to the result above. Nevertheless, for ease of reading, we provide a simple proof below, adapted to our setting.

\begin{proof}
    Suppose, for contradiction, that the infimum in~\eqref{eq:value_gap_outside_basin} is $0$. Then there exists a sequence $(\psi_k)_{k \geq 1} \subset \mathcal{M} \setminus \mathcal{U}_r^{\lambda}$ such that $\mathcal{J}^{\lambda}(\psi_k) \to \mathcal{J}^{\lambda, \star}$. For $k$ large enough, $\mathcal{J}^{\lambda}(\psi_k) \leq \mathcal{J}^{\lambda, \star} + 1$, so $\psi_k$ eventually belongs to the sublevel set $\lev{\leq \mathcal{J}^{\lambda, \star} + 1} \mathcal{J}^{\lambda}$, which is bounded by \cref{lem:levelset_bound} and closed (because $\mathcal{J}^{\lambda}$ is lower semicontinuous, see \cref{rem:lsc}), hence compact. Consequently, up to extracting a subsequence, $\psi_k \to \psi_0$ for some $\psi_0 \in \mathcal{M}$, and by lower semicontinuity of $\mathcal{J}^{\lambda}$, $\mathcal{J}^{\lambda}(\psi_0) \leq \liminf_k \mathcal{J}^\lambda(\psi_k) = \mathcal{J}^{\lambda, \star}$, hence $\mathcal{J}^\lambda(\psi_0)=\mathcal{J}^{\lambda,\star}$ since $\mathcal{J}^\lambda\geq\mathcal{J}^{\lambda,\star}$ everywhere, i.e.\ $\psi_0 \in \mathcal{S}^{\lambda}$. In particular $\dist{\psi_0}{\mathcal{S}^{\lambda}} = 0 < r$, so by continuity of $\psi \mapsto \dist{\psi}{\mathcal{S}^{\lambda}}$, $\dist{\psi_k}{\mathcal{S}^{\lambda}} < r$ for $k$ large enough along the subsequence, i.e.\ $\psi_k \in \mathcal{U}_r^{\lambda}$ eventually, contradicting $\psi_k \in \mathcal{M} \setminus \mathcal{U}_r^{\lambda}$ for every $k$.

        Then, $\varepsilon_r$ is finite and positive by~\eqref{eq:value_gap_outside_basin}. Hence, for any $\phi \in \mathcal{M} \setminus \mathcal{U}_r^{\lambda}$, we have $\mathcal{J}^{\lambda} (\phi)  > \mathcal{J}^{\lambda, \star} + \varepsilon_r$.
    Thus, $  \lev{\leq \mathcal{J}^{\lambda, \star} + \varepsilon_r} \mathcal{J}^{\lambda} \cap \left( \mathcal{M} \setminus \mathcal{U}_r^{\lambda} \right) = \emptyset$, that is,
    \begin{align}
        \lev{\leq \mathcal{J}^{\lambda, \star} + \varepsilon_r} \mathcal{J}^{\lambda} \subset \mathcal{U}_r^{\lambda} .
    \end{align}
    Then \cref{hyp:hessian} yields the final part of the result.
\end{proof}

\subsection{A first result}\label{ssec:proof_set_convergence}

Finally, we combine the results above into our first result.
For $D\geq0$ and $t\geq0$, let
\begin{equation}\label{eq:def_bn}
    b_n(D,t)\coloneqq\frac{C_0LD}{\sqrt n}\left(\sqrt p+\sqrt t\right)
\end{equation}
be the chaining bound of \cref{lemma:basin_convergence}\ref{it:basin-excess}, where $L$ is the increment constant of~\eqref{eq:def_L}.

\begin{theorem}[Excess risk and distance under fixed regularization]\label{thm:set_convergence}
    Let \cref{hyp:fun,hyp:lipschitz,hyp:hessian} hold, let $\lambda>0$, let $D_\lambda$ be the radius~\eqref{eq:fixed_radius}, and let $\varepsilon_r>0$ be the threshold of \cref{lem:quadratic_growth_sublevelset}.
    \begin{enumerate}[(i)]
        \item\label{it:fixed-excess} For every $n\geq1$ and $t\geq0$, with probability at least $1-2e^{-2n}-2e^{-t}$, simultaneously
        \begin{equation}\label{eq:fixed-excess}
            \mathcal{S}_n^{\lambda}\subseteq\ball{0}{D_\lambda}
            \quad\text{and}\quad
            \sup_{\phi\in\mathcal{S}_n^{\lambda}}\mathcal{E}^\lambda(\phi)\leq b_n(D_\lambda,t).
        \end{equation}
        \item\label{it:fixed-distance} On the event in~\ref{it:fixed-excess},
        \begin{equation}\label{eq:first_rate}
            \dist{\mathcal{S}_n^{\lambda}}{\mathcal{S}^{\lambda}}^2\leq
            \begin{cases}
                \dfrac{2}{\tau}\,b_n(D_\lambda,t), & \text{ when } b_n(D_\lambda,t)\leq\varepsilon_r,\\[1ex]
                4D_\lambda^2, & \text{otherwise}.
            \end{cases}
        \end{equation}
        \item\label{it:fixed-consequences} Consequently, $\dist{\mathcal{S}_n^\lambda}{\mathcal{S}^\lambda}^2 = \mathcal{O}_{\mathbb{P}}\left(\sqrt{p/n}\right)$, and, almost surely, for all $n$ large enough,
        \begin{equation}\label{eq:first_rate_as}
            \dist{\mathcal{S}_n^\lambda}{\mathcal{S}^\lambda}^2\leq\frac{2}{\tau}\,b_n(D_\lambda,2\log n)=\mathcal{O}\left(\sqrt{\frac{\log n}{n}}\right).
        \end{equation}
        If, in addition, $\mathcal{M}$ is bounded, then, for every $n\geq1$,\footnote{In \eqref{eq:first_rate_expectation}, $\pi$ is the mathematical constant.}
        \begin{equation}\label{eq:first_rate_expectation}
            \mathbb{E}\left[\dist{\mathcal{S}_{n}^{\lambda}}{\mathcal{S}^{\lambda}}^{2}\right]
            \leq \max\left\{\frac2\tau,\frac{4D_\lambda^2}{\varepsilon_r}\right\}b_n(D_\lambda,\pi) + 2\diam{\mathcal{M}}^2e^{-2n} = \mathcal{O}\left(\sqrt{\frac{p}{n}}\right).
        \end{equation}
    \end{enumerate}
\end{theorem}

\begin{proof}
    Throughout, $n\geq1$. Write $\mathsf{d}_\lambda(\phi)\coloneqq\dist{\phi}{\mathcal{S}^\lambda}$ and let
    \begin{equation*}
        \mathsf{d}_n \coloneqq \dist{\mathcal{S}_n^{\lambda}}{\mathcal{S}^{\lambda}} = \sup_{\phi \in \mathcal{S}_n^{\lambda}} \mathsf{d}_\lambda(\phi) ,
    \end{equation*}
    which, like $\sup_{\phi\in\mathcal{S}_n^\lambda}\mathcal{E}^\lambda(\phi)$, is measurable since $\mathcal{J}_n^\lambda$ is a normal integrand with $\mathcal{J}^\lambda$ lower semicontinuous and $\dist{\cdot}{\mathcal{S}^\lambda}$ continuous~\cite[Thm.~14.37]{rockafellar_variational_1998}.

    \noindent\underline{Step 1: localization and excess risk.}
    Recall that $\mathcal{E}^\lambda(\phi)\coloneqq\mathcal{J}^\lambda(\phi)-\mathcal{J}^{\lambda,\star} \geq 0$  is the excess risk at $\phi$.
    By \cref{lemma:basin_convergence}\ref{it:basin-excess} with $D=D_\lambda$, with probability at least $1-2e^{-2n}-2e^{-t}$, the event $\mathcal{C}$ holds and $\sup_{\phi\in\mathcal{S}_n^\lambda}\mathcal{E}^\lambda(\phi)\leq b_n(D_\lambda,t)$. On $\mathcal{C}$, $\mathcal{S}_n^\lambda\subseteq\ball{0}{D_\lambda}$ and $\mathcal{S}^\lambda\subseteq\ball{0}{D_\lambda}$ by \cref{lemma:basin_convergence}\ref{it:basin-conf}. This proves~\ref{it:fixed-excess}.

    \noindent\underline{Step 2: from excess risk to distance.}
    On the event in~\ref{it:fixed-excess}, let $\phi\in\mathcal{S}_n^{\lambda}$. If $b_n(D_\lambda,t)\leq\varepsilon_r$, then $\mathcal{E}^\lambda(\phi)\leq\varepsilon_r$ by Step 1, i.e.\ $\phi \in \lev{\leq \mathcal{J}^{\lambda,\star}+\varepsilon_r} \mathcal{J}^{\lambda}$, so that \cref{lem:quadratic_growth_sublevelset} gives $\mathsf{d}_\lambda(\phi)^2 \leq \frac{2}{\tau}\,\mathcal{E}^\lambda(\phi)\leq\frac{2}{\tau}\,b_n(D_\lambda,t)$. Otherwise, since both minimizer sets are contained in $\ball{0}{D_\lambda}$ by Step~1, $\phi$ is at distance at most $2D_\lambda$ from $\mathcal{S}^\lambda$. Taking the supremum over $\phi\in\mathcal{S}_n^{\lambda}$ proves~\ref{it:fixed-distance}.

    \noindent\underline{Step 3: rate in probability.}
    Fix $x\geq0$. Since $b_n(D_\lambda,x^2)=C_0LD_\lambda(1+x/\sqrt p)\sqrt{p/n}$ tends to zero, $b_n(D_\lambda,x^2)\leq\varepsilon_r$ for all $n$ large enough. For those $n$, the first case of~\eqref{eq:first_rate} with $t=x^2$ gives $\mathbb{P}\left[\mathsf{d}_n^2>\frac{2}{\tau}\,b_n(D_\lambda,x^2)\right] \leq 2e^{-x^2}+2e^{-2n}$, so that
    \begin{equation*}
        \limsup_{n\to\infty}\ \mathbb{P}\left[\mathsf{d}_n^2>\frac{2}{\tau}\,C_0LD_\lambda\left(1+\frac{x}{\sqrt p}\right)\sqrt{\frac pn}\right] \leq 2e^{-x^2} \xrightarrow[x\to\infty]{} 0 \,,
    \end{equation*}
    that is, $\mathsf{d}_n^2=\mathcal{O}_{\mathbb{P}}(\sqrt{p/n})$.

    \noindent\underline{Step 4: almost-sure bound.}
    Since $b_n(D_\lambda,2\log n)\to0$, the condition $b_n(D_\lambda,2\log n)\leq\varepsilon_r$ holds for all $n$ large enough, and for those $n$, the first case of~\eqref{eq:first_rate} with $t=2\log n$ gives
    \begin{equation*}
        \mathbb{P}\left[\mathsf{d}_n^2>\frac{2}{\tau}\,b_n(D_\lambda,2\log n)\right] \leq \frac{2}{n^2}+2e^{-2n} \,.
    \end{equation*}
    The right-hand side is summable in $n$, so the Borel--Cantelli lemma gives the inequality in~\eqref{eq:first_rate_as}, and $\frac{2}{\tau}\,b_n(D_\lambda,2\log n)=\frac{2}{\tau}\,C_0LD_\lambda\left(\sqrt p+\sqrt{2\log n}\right)/\sqrt n=\mathcal{O}(\sqrt{\log(n)/n})$.

    \noindent\underline{Step 5: expectation bound for $\mathcal{M}$ bounded.}
    Let $\kappa\coloneqq\max\left\{\frac{2}{\tau},\frac{4D_\lambda^2}{\varepsilon_r}\right\}$. We first show that, for every $x\geq0$, with probability at least $1-2e^{-x^2}-2e^{-2n}$,
    \begin{equation}\label{eq:first_rate_all}
        \mathsf{d}_n^2 \leq \kappa\,b_n(D_\lambda,x^2) \, .
    \end{equation}
    Work on the event in~\ref{it:fixed-excess} with $t=x^2$. If $b_n(D_\lambda,x^2)\leq\varepsilon_r$, then~\eqref{eq:first_rate} gives $\mathsf{d}_n^2\leq\frac{2}{\tau}\,b_n(D_\lambda,x^2)\leq \kappa\,b_n(D_\lambda,x^2)$. Otherwise~\eqref{eq:first_rate} gives $\mathsf{d}_n^2\leq4D_\lambda^2<\frac{4D_\lambda^2}{\varepsilon_r}\,b_n(D_\lambda,x^2)\leq \kappa\,b_n(D_\lambda,x^2)$.
    Suppose now that $\mathcal{M}$ is bounded, so that $\mathsf{d}_n^2\leq\diam{\mathcal{M}}^2$ always, and $\mathbb{E}[\mathsf{d}_n^2]=\int_0^{\diam{\mathcal{M}}^2}\mathbb{P}[\mathsf{d}_n^2>u]\,\mathrm{d}u$. We bound the integrand by $1$ for $u\leq \kappa\,b_n(D_\lambda,0)$, and use~\eqref{eq:first_rate_all} with the change of variables $u=\kappa\,b_n(D_\lambda,x^2)=\kappa C_0LD_\lambda(\sqrt p+x)/\sqrt n$ for larger $u$:
    \begin{equation*}
        \mathbb{E}[\mathsf{d}_n^2] \leq \kappa\,b_n(D_\lambda,0) + \frac{\kappa C_0LD_\lambda}{\sqrt n}\int_0^\infty2e^{-x^2}\,\mathrm{d}x + 2\diam{\mathcal{M}}^2e^{-2n} = \kappa\,b_n(D_\lambda,\pi) + 2\diam{\mathcal{M}}^2e^{-2n} \,,
    \end{equation*}
    which is~\eqref{eq:first_rate_expectation}.
\end{proof}

\subsection{Discussion}\label{sec:discuss1}

Oliveira and Thompson~\cite[Thm.~2]{oliveira2023sample} also use generic chaining for nonconvex sample average approximation, on a bounded feasible set and under a pathwise random Hölder modulus that may be heavy-tailed, while we allow unbounded sets and need no pathwise modulus. A similar rate is also obtained by Nguyen et al.~\cite{nguyen2026saa} along a different path, using VC-type complexity classes (and the law of the iterated logarithm for almost-sure rates), under different assumptions, in particular global error bounds.

The results of this section extend to approximate minimizers, i.e.\ to $\epsnargmin\mathcal{J}_n^\lambda$ in place of $\mathcal{S}_n^\lambda$, provided that $\varepsilon_n$ decays suitably. We also expect the almost-sure rate to improve to $\sqrt{\log \log n/n}$ through the law of the iterated logarithm as in~\cite{banholzer_rates_2022} for instance.

\Cref{thm:set_convergence} only uses the quadratic growth of \cref{hyp:hessian} at the end of the argument, to turn the excess-risk bound into a distance bound through \cref{lem:quadratic_growth_sublevelset}.
Faster rates can be obtained by exploiting the growth directly in the probabilistic argument.
This strategy is followed in~\cite[Thm.~9 and Cor.~10]{escande2024}, in general metric spaces.
It obtains the order $n^{-1/2}$ for the same one-sided distance, but assumes that a bound of the form~\eqref{eq:fixed-excess} holds, which \cref{thm:set_convergence} derives here. It also assumes that the empirical risk satisfies a growth condition of the form~\eqref{eq:quadratic_growth} around its own minimizers. Both conditions are required with probabilities tending to one.
Sch\"otz~\cite{schotz2019convergence} also exploits the growth directly, through peeling and generic chaining, to obtain $n^{-1/2}$ rates. There, \cref{hyp:hessian} is assumed on the whole space and the minimizer is unique.
\Cref{thm:peeling_general,thm:sharp_rates} below build on these works to obtain fast rates with a local growth condition, a set of minimizers, and no assumption on the empirical risk.

\section{Sharper rates, unbounded population minimizers, and vanishing regularization}\label{sec:peeling_new}

In this section, we follow the methodology developed in \cref{sec:regularized}: first confine the empirical minimizers, with high probability, to a deterministic bounded set, and then control the empirical process on that set.
Formulating the result in terms of confinement and near-optimality allows us to treat fixed or vanishing regularization and possibly unbounded population minimizer sets within a common framework.
We further sharpen the concentration rates by a peeling argument over dyadic shells indexed by distance to the population minimizer set.

\subsection{Confinement scheme for vanishing regularization}

For a fixed regularization $\lambda_n=\lambda>0$, confinement follows from level-boundedness alone by \cref{lemma:basin_convergence}. This argument cannot be leveraged for a vanishing regularization $\lambda_n\to0$: the compact set $\mathcal{K}$ of \cref{prop:determinist_ERM_geometry} depends on $\lambda$ and, since $\mathcal{J}^0$ may not be level-bounded, this set may grow arbitrarily as $\lambda_n\to0$. Confining the empirical minimizers then requires further assumptions on the regularizer.

\begin{taggedassumption}{PCR}{Polynomially coercive regularizer}\label{hyp:poly_reg}
    We assume that:
    \begin{enumerate}
        \item\label{hyp:poly_reg:growth} there exist $q>1/2$, $c_R>0$ and $\rho_0\geq0$ such that
        \begin{align}\label{eq:poly_reg_growth}
            R(\phi) \geq c_R \|\phi\|^{q} \qquad \text{for every } \phi\in\mathcal{M} \text{ with } \|\phi\|\geq\rho_0;
        \end{align}
        \item\label{hyp:poly_reg:nonempty} $\mathcal{S}^0 = \argmin_{\phi\in\mathcal{M}}\mathcal{J}^0(\phi)$ is nonempty.
    \end{enumerate}
\end{taggedassumption}

    For the unregularized target, let
    \begin{equation}
        R^\star \coloneqq \min_{\phi \in \mathcal{S}^0} R(\phi), \quad \text{and }  \quad \phi_R \in \argmin_{\phi \in \mathcal{S}^0} R(\phi),
    \end{equation}
    which exist under \Cref{hyp:fun} and \Cref{hyp:poly_reg}, since $R$ is lower semicontinuous with bounded sublevel sets and $\mathcal{S}^0$ is closed and nonempty.

    Note that the centered process $\Delta_n=\mathcal{J}_n^\lambda-\mathcal{J}^\lambda$ of~\eqref{eq:def_Delta_n} does not depend on the regularization: $\Delta_n=\mathcal{J}_n^0-\mathcal{J}^0$ for every $\lambda\geq0$. Let $\lambda_n>0$. For every $\phi\in\mathcal{S}_n^{\lambda_n}$, we have by optimality of $\phi$ that
    \begin{equation}\label{eq:master-comparison}
        \lambda_n \left(R(\phi)-R^\star\right) \leq \Delta_n(\phi_R)-\Delta_n(\phi) - \mathcal{E}(\phi),
    \end{equation}
    where $\mathcal{E}=\mathcal{J}^0-\mathcal{J}^{0,\star}$ is the excess risk of \cref{sec:loss_risk}.

    Inequality~\eqref{eq:master-comparison} is the starting point of the confinement argument.
    By \Cref{hyp:poly_reg}, a point far from the origin has a large regularization cost $\lambda_n(R(\phi)-R^\star)$, of order $\lambda_n\|\phi\|^q$.
    Such a point can be an empirical minimizer only if the right-hand side of~\eqref{eq:master-comparison} is at least as large.
    This right-hand side splits into two terms of different nature.
    The first, $\Delta_n(\phi_R)$, is the deviation at a single deterministic point and is controlled once and for all.
    The second, $-\Delta_n(\phi)-\mathcal{E}(\phi)=\mathcal{J}^{0,\star}-\mathcal{J}_n^0(\phi)$, requires only one-sided control.
    It is large only if the empirical risk at $\phi$ falls well below the optimal value of the population risk.
    Since the loss is bounded from below (\cref{hyp:fun}), the probability of this event is controlled by a lower-tail inequality.

    Lower bounds on the loss are classical in consistency arguments: Wald's theorem only requires a one-sided integrability condition~\cite[Thm.~5.14]{vandervaart1998asymptotic}, and epi-consistency a locally integrable lower bound~\cite[Thm.~2.3]{artstein1995consistency}.
    These results are asymptotic and give no confinement radius.
    One-sided control also drives quantitative analyses of empirical minimization, through lower bounds on the quadratic component of the excess loss in the small-ball method~\cite{mendelson2015learning,lecue2017regularization}, concentration of localized empirical processes~\cite{vandegeer2016concentration}, and relative deviation bounds for unbounded nonnegative losses~\cite{cortes2019relative}.

    Our argument uses Maurer's lower-tail inequality for averages of independent nonnegative random variables with finite second moments~\cite[Thm.~2.1]{maurer2003bound}.
    This inequality gives a subgaussian lower-tail bound governed by the second moments, making it well suited to controlling the one-sided deviation above.
    Related lower-tail estimates for random quadratic forms are developed in~\cite{oliveira2016lower}.
    Maurer's inequality, combined with coverings of dyadic shells by cells of bounded diameter, yields the confinement radius of \cref{prop:confinement_half}, which does not depend on $n$, for regularizers with growth exponent $q>1/2$.

    Define the base radius from which the growth of $R$ is available as
    \begin{equation}\label{eq:D0}
     D_0\coloneqq\max\left\{1,\rho_0,\|\phi_R\|, \left(\frac{2R^\star}{c_R}\right)^{1/q}\right\}
    \end{equation}
    and set $m_\star\coloneqq\mathcal{J}^{0,\star}-C\geq0$, where $C$ is the lower bound of \cref{hyp:fun}.

    We will now take a regularization strength that decreases slowly enough to guarantee confinement:
    \begin{equation}\label{eq:def_lambdan}
        \lambda_n \geq a \sqrt{\frac{p}{n}}  \text{ for some } a>0.
    \end{equation}

    \begin{proposition}[Confinement]\label{prop:confinement_half}
        Let \cref{hyp:fun,hyp:lipschitz} and \cref{hyp:poly_reg} hold and let $\lambda_n$ satisfy~\eqref{eq:def_lambdan}. There is a constant $C_a\geq D_0$, depending only on $a$ and the problem constants, and neither on $n$ nor on $\delta$, such that, for every $\delta\in(0,1)$, with
        \begin{equation}\label{eq:Dbar}
            \bar D(a,\delta)\coloneqq C_a\left(t_\delta\log t_\delta\right)^{1/\alpha_q},
            \qquad
            t_\delta\coloneqq\log\left(\frac{20}{\delta}\right),
            \qquad
            \alpha_q\coloneqq\min\left\{q,2q-1\right\},
        \end{equation}
        for every $D\geq\bar D(a,\delta)$ and every $n\geq1$,
        \begin{equation}\label{eq:confinement_half}
            \mathbb{P}\left[\mathcal{S}_n^{\lambda_n}\not\subseteq\ball{0}{D}\right]\leq3\delta.
        \end{equation}
    \end{proposition}

    \begin{proof}
        \noindent\underline{Penalty level.}
        Set, for $s>0$,
        \begin{equation}\label{eq:penalty_level}
            h(s)\coloneqq\frac12ac_Rs^q.
        \end{equation}
        The function $h$ is the penalty level at radius $s$: for every $\phi\in\mathcal{M}$ with $\|\phi\|\geq s\geq D_0$, \cref{hyp:poly_reg}, $R^\star\leq c_RD_0^q/2\leq c_Rs^q/2$ by~\eqref{eq:D0}, and~\eqref{eq:def_lambdan} give
        \begin{equation}\label{eq:penalty_bound}
            \lambda_n\left(R(\phi)-R^\star\right)\geq\frac12c_R\lambda_ns^q\geq\sqrt{\frac pn}\,h(s).
        \end{equation}
        \noindent\underline{Case $m_\star=0$.}
        Then $\ell(X_1,\phi_R)-C\geq0$ has mean zero, so that, almost surely, $\ell(X_j,\phi_R)=C$ for every $j$ and $\mathcal{J}_n^0(\phi_R)=C\leq\mathcal{J}_n^0(\phi)$ for every $\phi\in\mathcal{M}$. Empirical optimality then gives $R(\phi)\leq R^\star$ for every $\phi\in\mathcal{S}_n^{\lambda_n}$. If $\|\phi\|>D_0\geq\rho_0$, then $R(\phi)\geq c_R\|\phi\|^q>c_RD_0^q\geq2R^\star\geq R^\star$. Hence $\mathcal{S}_n^{\lambda_n}\subseteq\ball{0}{D_0}$ almost surely, which proves the proposition in this case with $C_a=D_0$.

        \noindent\underline{Case $m_\star>0$: admissible radii.}
        Assume from now on that $m_\star>0$.
        By~\eqref{eq:master-comparison}, an empirical minimizer far from the origin can exist only if $\Delta_n(\phi_R)$ or the one-sided term $\mathcal{J}^{0,\star}-\mathcal{J}_n^0(\phi)$ exceeds a fixed fraction of this penalty level. We show that this fails with high probability beyond an admissible radius, which we now define.
        We use the base radius $D_0$ of~\eqref{eq:D0}, the increment bound $L$ in~\eqref{eq:def_L}, $C_0\coloneqq2C_Z$ with $C_Z$ the chaining constant of \cref{lem:chaining_diameter}, the constants $c_\Psi$ of \cref{lem:uniform_subgaussian} and $B$ of \cref{lem:bernstein_loss}, and the second-moment proxy $\Upsilon$ of~\eqref{eq:vproxy}. For $s\geq D_0$, set
        \begin{equation}\label{eq:one_sided_variance}
            \bar\nu(s)\coloneqq\nu_{\phi_R}+3c_\Psi Ls,
        \end{equation}
        and, with $h$ as in~\eqref{eq:penalty_level},
        \begin{equation}\label{eq:one_sided_exponents}
            \zeta_0(s)\coloneqq\min\left\{\left(\frac{h(s)}{8B\nu_{\phi_R}}\right)^2,\frac{h(s)}{8B\nu_{\phi_R}}\right\},
            \qquad
            \zeta_1(s)\coloneqq\left(\frac{h(s)}{8C_0L}\right)^2,
            \qquad
            \zeta_2(s)\coloneqq\frac{h(s)^2}{8\,\Upsilon\left(m_\star,\bar\nu(s)\right)},
        \end{equation}
        with $\zeta_0\coloneqq+\infty$ when $\nu_{\phi_R}=0$.
        We call a radius $D\geq D_0$ \emph{admissible} if either $m_\star=0$, or $m_\star>0$ and, with $s_k\coloneqq2^kD$,
        \begin{equation}\label{eq:admissible_radius}
        \left\{
            \begin{aligned}
            \zeta_0(D) &\geq\log\frac{2}{\delta} \\
            \min\left\{\zeta_1(s_k),\zeta_2(s_k)\right\} &\geq \log(1+4s_k)+\frac{1}{p} \left( \log\frac{2}{\delta}+(k+1)\log2 \right), \quad \forall k \geq 0.
            \end{aligned}
            \right.
        \end{equation}

        Admissibility does not involve $n$. By \cref{lem:Dbar}, with $C_a$ chosen there, every $D\geq\bar D(a,\delta)$ is admissible. Fix such a radius.

        \noindent\underline{Shells and goal.}
        We cover the region outside $\ball{0}{D}$ by the dyadic shells
        \begin{equation}\label{eq:dyadic_shell}
            A_k \coloneqq \left\{ \phi \in \mathcal{M} \,\middle|\, s_k \leq \| \phi \| \leq 2 s_k \right\}, \qquad s_k \coloneqq 2^k D, \qquad h_k\coloneqq\sqrt{\frac pn}\,h(s_k), \qquad k\geq0,
        \end{equation}
        where $h_k$ is the penalty level on $A_k$.
        The shells cover $\mathcal{M}\setminus\ball{0}{D}$.
        Moreover, since $s_k\geq D\geq D_0$,~\eqref{eq:penalty_bound} gives
        \begin{equation}\label{eq:shell_penalty}
            \lambda_n\left(R(\phi)-R^\star\right)\geq h_k\geq h_0
            \qquad\text{for every }\phi\in A_k .
        \end{equation}
        The goal is to construct an event $\mathcal{G}_0$ and, for every $k\geq0$, events $\mathcal{O}_k$ and $\mathcal{L}_k$ such that
        \begin{equation}\label{eq:confinement_goal}
            \mathcal{S}_n^{\lambda_n}\cap A_k=\emptyset\ \text{ on }\mathcal{G}_0\cap\mathcal{O}_k\cap\mathcal{L}_k,
            \qquad
            \mathbb{P}[\mathcal{G}_0^c]\leq\delta,
            \qquad
            \mathbb{P}[\mathcal{O}_k^c]\leq\delta2^{-(k+1)},
            \qquad
            \mathbb{P}[\mathcal{L}_k^c]\leq\delta2^{-(k+1)}.
        \end{equation}
        The event in~\eqref{eq:confinement_half} is $\{\mathcal{S}_n^{\lambda_n}\cap(\real^p\setminus\ball{0}{D})\neq\emptyset\}$. It is measurable, since $\real^p\setminus\ball{0}{D}$ is open and $\mathcal{S}_n^{\lambda_n}$ is a measurable closed-valued mapping~\cite[Def.~14.1 and Thm.~14.37]{rockafellar_variational_1998}. Since the shells cover $\mathcal{M}\setminus\ball{0}{D}$ and $\mathcal{G}_0$ does not depend on $k$,~\eqref{eq:confinement_goal} gives
        \begin{align*}
            \left\{\mathcal{S}_n^{\lambda_n}\not\subseteq\ball{0}{D}\right\}
            \subseteq\bigcup_{k\geq0}\left\{\mathcal{S}_n^{\lambda_n}\cap A_k\neq\emptyset\right\}
            \subseteq\bigcup_{k\geq0}\left(\mathcal{G}_0\cap\mathcal{O}_k\cap\mathcal{L}_k\right)^c.
        \end{align*}
        A union bound therefore leads to
        \begin{equation*}
            \mathbb{P}\left[\mathcal{S}_n^{\lambda_n}\not\subseteq\ball{0}{D}\right]
            \leq\mathbb{P}[\mathcal{G}_0^c]+\sum_{k\geq0}\left(\mathbb{P}[\mathcal{O}_k^c]+\mathbb{P}[\mathcal{L}_k^c]\right)
            \leq\delta+2\delta\sum_{k\geq0}2^{-(k+1)}=3\delta.
        \end{equation*}
        \noindent\underline{Cells and events.}
        Fix $k\geq0$. Let $\{z_1,\dots,z_{N_k}\}$ be a maximal $1$-separated subset of $A_k$. Since $A_k\subseteq\ball{0}{2s_k}$,~\eqref{eq:volumetric} gives $N_k\leq(1+4s_k)^p$. Since $\mathcal{M}$ is closed, $A_k$ is compact, so the cells $F_{k,j}\coloneqq A_k\cap\ball{z_j}{1}$ are deterministic, compact and nonempty, have diameter at most $2$, and cover $A_k$ by maximality. Since $\mathcal{J}^0$ is lower semicontinuous (\cref{rem:lsc}) and finite on $\mathcal{M}$, we may choose deterministic representatives
        \begin{equation*}
            \psi_{k,j}\in\argmin_{\psi\in F_{k,j}}\mathcal{J}^0(\psi),
        \end{equation*}
        that is, $\psi_{k,j}$ minimizes the excess risk $\mathcal{E}$ over $F_{k,j}$. We consider the events
        \begin{equation}\label{eq:confinement_events}
            \begin{aligned}
                \mathcal{G}_0&\coloneqq\left\{\Delta_n(\phi_R)\leq\tfrac14h_0\right\},\\
                \mathcal{O}_k&\coloneqq\bigcap_{j\leq N_k}\left\{\sup_{\phi,\psi\in F_{k,j}}|\Delta_n(\phi)-\Delta_n(\psi)|\leq\tfrac14h_k\right\},\\
                \mathcal{L}_k&\coloneqq\bigcap_{j\leq N_k}\left\{-\Delta_n(\psi_{k,j})<\mathcal{E}(\psi_{k,j})+\tfrac12h_k\right\}.
            \end{aligned}
        \end{equation}
        The event $\mathcal{G}_0$ controls the deviation at the reference point, $\mathcal{O}_k$ the oscillation of $\Delta_n$ on each cell of $A_k$, and $\mathcal{L}_k$ the lower tail of the empirical risk at the representatives.

        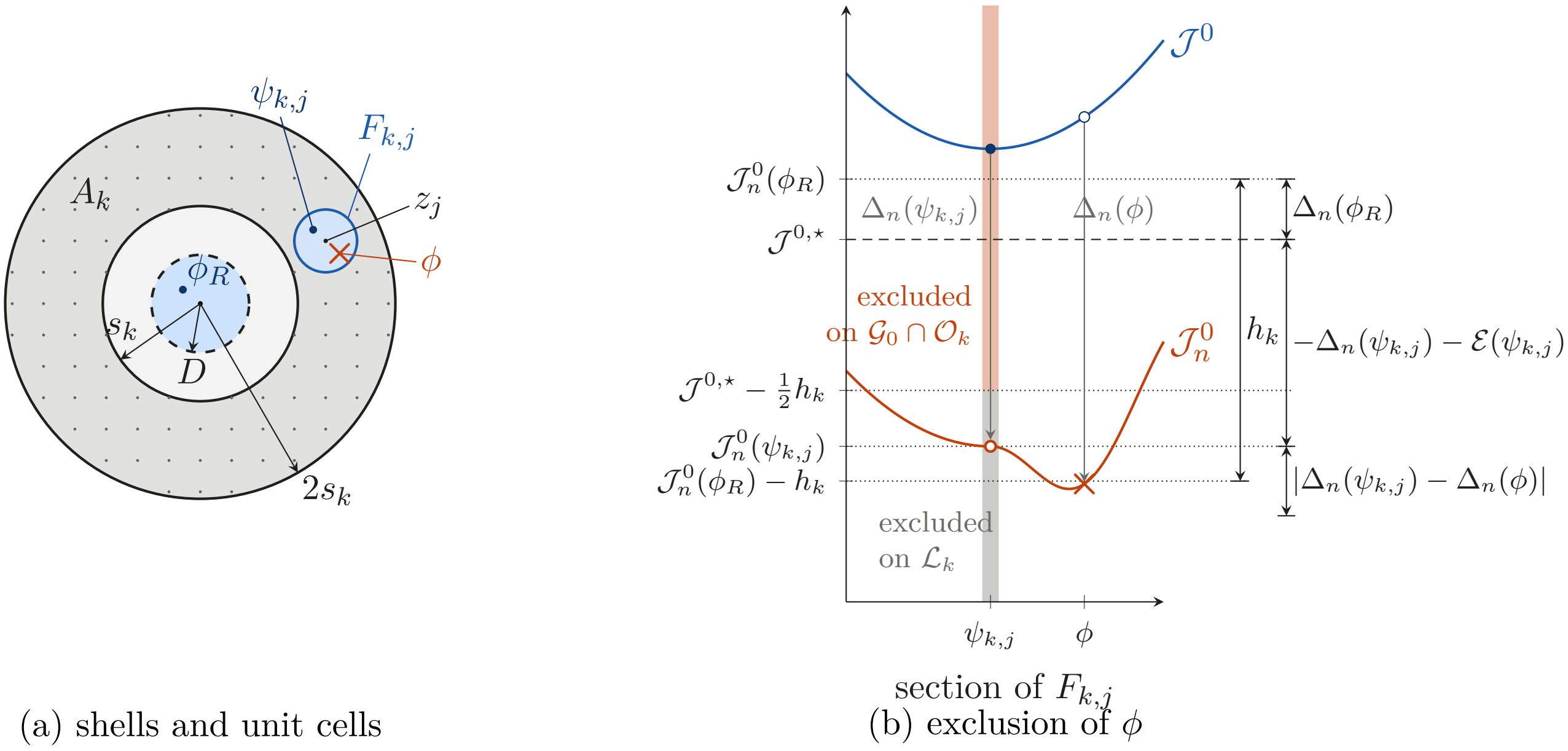
\begin{figure}[htbp]
            \centering
            \definecolor{s100}{HTML}{CDE2FB}
\definecolor{s250}{HTML}{86B6EF}
\definecolor{s400}{HTML}{3987E5}
\definecolor{s550}{HTML}{1C5CAB}
\definecolor{s700}{HTML}{0D366B}
\definecolor{ink}{HTML}{1F1F1E}
\definecolor{inkmuted}{HTML}{6B6A66}
\definecolor{accent}{HTML}{C2410C}
\tikzset{empmin/.style={cross out, draw=accent, line width=0.8pt, line cap=round, inner sep=0pt, minimum size=1.7mm}}
\tikzset{ch/lbl/.style={fill=white, fill opacity=0.85, text opacity=1, inner sep=1pt, rounded corners=1pt}}
\begin{tikzpicture}[scale=0.75, font=\normalsize, line join=round, baseline={(0,0)}]
  \def\cu{0.45}
  \def\D{0.7}
  \def\s{1.4}
  \def\S{2.8}
  \fill[inkmuted!8, even odd rule] (0,0) circle (\s) (0,0) circle (\D);
  \fill[inkmuted!20, even odd rule] (0,0) circle (\S) (0,0) circle (\s);
  \fill[s100] (0,0) circle (\D);
  \draw[ink, thick, dashed] (0,0) circle (\D);
  \draw[ink, thick] (0,0) circle (\s);
  \draw[ink, thick] (0,0) circle (\S);
  \foreach \i in {-6,...,6}
    \foreach \j in {-6,...,6} {
      \pgfmathsetmacro{\rr}{veclen(\i*\cu,\j*\cu)}
      \pgfmathparse{(\rr>=\s-0.001 && \rr<=\S+0.01) ? 1 : 0}
      \ifnum\pgfmathresult=1 \fill[ink!70] (\i*\cu,\j*\cu) circle (0.6pt); \fi
    }
  \fill[s250!35] (4*\cu,2*\cu) circle (\cu);
  \draw[s550, thick] (4*\cu,2*\cu) circle (\cu);
  \fill[ink] (4*\cu,2*\cu) circle (0.9pt);
  \fill[s700] (1.62,1.06) circle (1.6pt);
  \node[empmin] (phi) at (2.0,0.72) {};
  \fill[s700] (-0.25,0.2) circle (1.6pt);
  \node[s700, anchor=south west, inner sep=1pt] at (-0.25,0.2) {$\phi_R$};
  \fill (0,0) circle (1pt);
  \draw[ink, ->, >=stealth] (0,0) -- (-100:\D) node[pos=1, anchor=north, inner sep=1pt, yshift=-1pt] {$D$};
  \draw[ink, ->, >=stealth] (0,0) -- (-145:\s) node[pos=0.72, anchor=south east, inner sep=1pt] {$s_k$};
  \draw[ink, ->, >=stealth] (0,0) -- (-60:\S) node[pos=1, anchor=north west, inner sep=1pt] {$2s_k$};
  \node[ink] at (-3.5*\cu,3.5*\cu) {$A_k$};
  \node[s550, ch/lbl, anchor=south west] (fl) at (2.2,2.15) {$F_{k,j}$};
  \draw[s550, thin] ($(fl.south west)!0.24!(fl.south east)$) -- ($(4*\cu,2*\cu)+(45:\cu)$);
  \node[s700, anchor=south, inner sep=1pt] (pl) at (1.15,2.68) {$\psi_{k,j}$};
  \draw[s700, thin] (pl.south) -- (1.62,1.06);
  \node[accent, anchor=west, inner sep=1pt] (xl) at (3.1,0.6) {$\phi$};
  \draw[accent, thin] (xl.west) -- (phi.center);
  \node[ink, anchor=west, inner sep=1pt] (tl) at (3,1.4) {$z_j$};
  \draw[ink, thin] (tl.west) -- (4*\cu,2*\cu);
  \node[anchor=north] (cap) at (0,-\S-2.84) {(a) shells and unit cells};
\end{tikzpicture}\hfill
\begin{tikzpicture}[font=\normalsize, baseline=(bmid)]
  \begin{axis}[
      name=ax, width=5cm, height=8cm,
      xmin=-1.2, xmax=1, ymin=-0.4, ymax=3.55,
      xtick={-0.2,0.45}, xticklabels={$\psi_{k,j}$,$\phi$},
      ytick={0.4,0.63,1,2,2.4},
      yticklabels={$\mathcal{J}_n^0(\phi_R)-h_k$,$\mathcal{J}_n^0(\psi_{k,j})$,$\mathcal{J}^{0,\star}-\frac12h_k$,$\mathcal{J}^{0,\star}$,$\mathcal{J}_n^0(\phi_R)$},
      xlabel={section of $F_{k,j}$},
      axis lines=left, axis line style={ink}, tick style={ink},
      tick label style={font=\footnotesize, text=ink}, label style={font=\normalsize, text=ink},
      clip=false, axis on top,
    ]
    \draw[inkmuted!35, line width=5pt] (axis cs:-0.2,-0.4) -- (axis cs:-0.2,1);
    \draw[accent!35, line width=5pt] (axis cs:-0.2,1) -- (axis cs:-0.2,3.55);
    \node[accent, font=\footnotesize, anchor=east, inner sep=1pt, align=right] at (axis cs:-0.3,1.5) {excluded\\ on $\mathcal{G}_0\cap\mathcal{O}_k$};
    \node[inkmuted, font=\footnotesize, anchor=south west, inner sep=1pt, align=left] at (axis cs:-1,-0.22) {excluded\\ on $\mathcal{L}_k$};
    \draw[ink, densely dashed] (axis cs:-1.2,2) -- (axis cs:1.89,2);
    \draw[ink, densely dotted] (axis cs:-1.2,1) -- (axis cs:1.89,1);
    \draw[ink, densely dotted] (axis cs:-1.2,2.4) -- (axis cs:1.89,2.4);
    \draw[ink, densely dotted] (axis cs:-1.2,0.63) -- (axis cs:1.89,0.63);
    \draw[ink, densely dotted] (axis cs:-1.2,0.4) -- (axis cs:1.57,0.4);
    \addplot[s550, thick, domain=-1.2:1, samples=60] {2.6+0.5*(x+0.2)^2};
    \addplot[accent, thick, domain=-1.2:1, samples=80] {2.6+0.5*(x+0.2)^2-2.2+0.23*cos(deg(4.833*max(x+0.2,0)))};
    \draw[inkmuted, ->, >=stealth, shorten <=1.8pt, shorten >=1pt] (axis cs:0.45,2.81125) -- (axis cs:0.45,0.37);
    \draw[inkmuted, ->, >=stealth, shorten <=1.6pt, shorten >=2pt] (axis cs:-0.2,2.6) -- (axis cs:-0.2,0.63);
    \node[inkmuted, font=\footnotesize, anchor=south east, inner sep=1pt] at (axis cs:0.97,2.07) {$\Delta_n(\phi)$};
    \node[inkmuted, font=\footnotesize, anchor=south east, inner sep=1pt] at (axis cs:-0.25,2.07) {$\Delta_n(\psi_{k,j})$};
    \fill[s700] (axis cs:-0.2,2.6) circle (1.6pt);
    \draw[s700, fill=white] (axis cs:0.45,2.811) circle (1.6pt);
    \draw[accent, fill=white, thick] (axis cs:-0.2,0.63) circle (1.6pt);
    \node[empmin] at (axis cs:0.45,0.381) {};
    \draw[ink, <->, >=stealth] (axis cs:1.53,2.4) -- (axis cs:1.53,0.4)
      node[pos=0.5, anchor=west, inner sep=1.5pt, font=\small] {$h_k$};
    \draw[ink, <->, >=stealth] (axis cs:1.85,2.4) -- (axis cs:1.85,2)
      node[pos=0.5, anchor=west, inner sep=1.5pt, font=\footnotesize] {$\Delta_n(\phi_R)$};
    \draw[ink, <->, >=stealth] (axis cs:1.85,2) -- (axis cs:1.85,0.63)
      node[pos=0.5, anchor=west, inner sep=1.5pt, font=\footnotesize] {$-\Delta_n(\psi_{k,j})-\mathcal{E}(\psi_{k,j})$};
    \draw[ink, <->, >=stealth] (axis cs:1.85,0.63) -- (axis cs:1.85,0.17)
      node[pos=0.5, anchor=west, inner sep=1.5pt, font=\footnotesize] {$|\Delta_n(\psi_{k,j})-\Delta_n(\phi)|$};
    \draw[ink] ([xshift=-2.7pt]axis cs:1.53,2.4)  -- ([xshift=2.7pt]axis cs:1.53,2.4);
    \draw[ink] ([xshift=-2.7pt]axis cs:1.53,0.4)  -- ([xshift=2.7pt]axis cs:1.53,0.4);
    \draw[ink] ([xshift=-2.7pt]axis cs:1.85,2.4)  -- ([xshift=2.7pt]axis cs:1.85,2.4);
    \draw[ink] ([xshift=-2.7pt]axis cs:1.85,2)    -- ([xshift=2.7pt]axis cs:1.85,2);
    \draw[ink] ([xshift=-2.7pt]axis cs:1.85,0.63) -- ([xshift=2.7pt]axis cs:1.85,0.63);
    \draw[ink] ([xshift=-2.7pt]axis cs:1.85,0.17) -- ([xshift=2.7pt]axis cs:1.85,0.17);
    \coordinate (bmid) at (rel axis cs:0,0.5);
    \node[s550, anchor=west, inner sep=1.5pt] at (axis cs:1.0,3.32) {$\mathcal{J}^0$};
    \node[accent, anchor=west, inner sep=1.5pt] at (axis cs:1.0,1.32) {$\mathcal{J}_n^0$};
  \end{axis}
  \node[anchor=north] (cap) at ($(ax.south)+(0,-1.0)$) {(b) exclusion of $\phi$};
\end{tikzpicture}
            \caption{Proof of \cref{prop:confinement_half} in $\real^2$, with $m_\star>0$. (a)~The shell $A_k$ (dark), outside the ball $\ball{0}{D}$ (dashed), is covered by the cells $F_{k,j}$ centered at the net points $z_j$ (dots). Each cell has a representative $\psi_{k,j}$. (b)~Exclusion of an empirical minimizer $\phi\in A_k$ ($\times$), along a section of $F_{k,j}$. Since $\phi_R\in\mathcal{S}^0$, $\mathcal{J}_n^0(\phi_R)=\mathcal{J}^{0,\star}+\Delta_n(\phi_R)$, and empirical optimality with the penalty gives $\mathcal{J}_n^0(\phi)\leq\mathcal{J}_n^0(\phi_R)-h_k$ (right). Since $\mathcal{E}(\psi_{k,j})\leq\mathcal{E}(\phi)$, $h_k$ is therefore at most the sum of $\Delta_n(\phi_R)$, $-\Delta_n(\psi_{k,j})-\mathcal{E}(\psi_{k,j})=\mathcal{J}^{0,\star}-\mathcal{J}_n^0(\psi_{k,j})$ and $|\Delta_n(\psi_{k,j})-\Delta_n(\phi)|$. On $\mathcal{G}_0\cap\mathcal{O}_k$, the first and the last are at most $\frac14h_0$ and $\frac14h_k$, so that the middle one is at least $\frac12h_k$, that is, $\mathcal{J}_n^0(\psi_{k,j})\leq\mathcal{J}^{0,\star}-\frac12h_k$, and the larger values are excluded (orange). On $\mathcal{L}_k$, the middle term is less than $\frac12h_k$, that is, $\mathcal{J}_n^0(\psi_{k,j})>\mathcal{J}^{0,\star}-\frac12h_k$, and the smaller values are excluded (gray).}\label{fig:confinement_half}
        \end{figure}

        \noindent\underline{Exclusion of the shells.}
        We show the first part of~\eqref{eq:confinement_goal}, as illustrated in \cref{fig:confinement_half}. Suppose that $\phi\in\mathcal{S}_n^{\lambda_n}\cap A_k$ on $\mathcal{G}_0\cap\mathcal{O}_k\cap\mathcal{L}_k$, and choose $j$ such that $\phi\in F_{k,j}$. By~\eqref{eq:master-comparison}, \eqref{eq:shell_penalty} and $\mathcal{E}(\psi_{k,j})\leq\mathcal{E}(\phi)$,
        \begin{align*}
            h_k
            &\leq\Delta_n(\phi_R)-\Delta_n(\phi)-\mathcal{E}(\phi)\\
            &\leq\Delta_n(\phi_R)+|\Delta_n(\psi_{k,j})-\Delta_n(\phi)|
            -\Delta_n(\psi_{k,j})-\mathcal{E}(\psi_{k,j})\\
            &<\frac{h_0}{4}+\frac{h_k}{4}+\frac{h_k}{2} \\
            &\leq h_k,
        \end{align*}
        a contradiction. The strict inequality uses the three events in~\eqref{eq:confinement_events}, and the last inequality uses $h_0\leq h_k$.

        For the shell probability bounds, use the common deviation level
        \begin{equation}\label{eq:one_sided_exponents_n}
            v_k\coloneqq p\min\{\zeta_1(s_k),\zeta_2(s_k)\}.
        \end{equation}
        Since $s_k\geq D_0\geq1$, admissibility gives $v_k\geq p\log(1+4s_k)\geq p\log5>p$ and
        \begin{equation}\label{eq:confinement_cell_budget}
            2N_ke^{-v_k}\leq2\exp\left(p\log(1+4s_k)-v_k\right)
            \leq\delta2^{-(k+1)}.
        \end{equation}

        \noindent\underline{Probability of $\mathcal{G}_0$.}
        If $\nu_{\phi_R}=0$, then $\Delta_n(\phi_R)=0$ almost surely. Otherwise, set $t\coloneqq\log(2/\delta)$ and $x\coloneqq h(D)/(8B\nu_{\phi_R})$. Admissibility gives $t\leq\min\{x^2,x\}$, which, together with $n,p\geq1$, implies $\max\{\sqrt{t/n},t/n\}\leq x\sqrt{p/n}$. Hence
        \begin{equation*}
            B\nu_{\phi_R}\left(\sqrt{\frac tn}+\frac tn\right)
            \leq\frac14\sqrt{\frac pn}\,h(D)=\frac{h_0}{4}.
        \end{equation*}
        Applying \cref{lem:bernstein_loss} at level $t$ therefore gives $\mathbb{P}[\mathcal{G}_0^c]\leq2e^{-t}=\delta$.

        \noindent\underline{Probability of $\mathcal{O}_k$.}
        Apply \cref{lem:chaining_diameter} to each cell with $D'=2$ and deviation level $v_k$. Since $2C_Z=C_0$, $v_k\geq p$ and $v_k\leq p\zeta_1(s_k)=nh_k^2/(64C_0^2L^2)$, its oscillation threshold satisfies
        \begin{equation*}
            \frac{C_0L}{\sqrt n}(\sqrt p+\sqrt{v_k})
            \leq2C_0L\sqrt{\frac{v_k}{n}}\leq\frac{h_k}{4}.
        \end{equation*}
        A union bound over the cells and~\eqref{eq:confinement_cell_budget} give
        \begin{equation*}
            \mathbb{P}[\mathcal{O}_k^c]\leq2N_ke^{-v_k}\leq\delta2^{-(k+1)}.
        \end{equation*}

        \noindent\underline{Probability of $\mathcal{L}_k$.}
        Since $\|\psi_{k,j}-\phi_R\|\leq2s_k+D_0\leq3s_k$, \cref{lem:uniform_subgaussian} gives $\nu_{\psi_{k,j}}\leq\bar\nu(s_k)$. Applying \cref{lem:downward_relative} with $K=\bar\nu(s_k)$ and $h=h_k$, each representative satisfies
        \begin{equation*}
            \mathbb{P}\left[-\Delta_n(\psi_{k,j})\geq\mathcal{E}(\psi_{k,j})+\frac{h_k}{2}\right]
            \leq\exp\left(-\frac{nh_k^2}{8\Upsilon(m_\star,\bar\nu(s_k))}\right)
            =e^{-p\zeta_2(s_k)}\leq e^{-v_k}.
        \end{equation*}
        A union bound over the representatives and~\eqref{eq:confinement_cell_budget} therefore give
        \begin{equation*}
            \mathbb{P}[\mathcal{L}_k^c]\leq N_ke^{-v_k}\leq\delta2^{-(k+1)}.
        \end{equation*}
        This proves~\eqref{eq:confinement_goal} and hence~\eqref{eq:confinement_half} by the union bound above.
    \end{proof}

    \Cref{prop:confinement_half} confines the empirical minimizers to a ball whose radius does not depend on $n$.
    The radius is obtained by balancing the regularization level in~\eqref{eq:master-comparison} against the deviations of the empirical risk.
    We propose an admissible radius with a simple closed form, which may be much larger than the smallest one defined implicitly by~\eqref{eq:admissible_radius}.
    The constant $C_a$ is chosen through conditions that do not involve $p$ explicitly, so it depends on the dimension only through the problem constants. Its definition and dependence on these constants are given in \cref{lem:Dbar}.
    The exponent $\alpha_q$ comes from comparing the growth of the regularization (like $s^q$ at radius $s$) with the two terms $\Delta_n(\phi_R)$ and $-\Delta_n(\phi)-\mathcal{E}(\phi)$ of the right-hand side of~\eqref{eq:master-comparison}.
    The deviation $\Delta_n(\phi_R)$ at the reference point does not grow with $s$, and the comparison gives the exponent $q$.
    The one-sided term only involves the lower tail of the empirical risk $\mathcal{J}_n^0(\phi)$, so that its fluctuations grow like $\sqrt{s\log s}$, and the comparison gives the exponent $2q-1$.
    The smaller exponent drives the radius. For $q>1$, $\alpha_q=q$ and the reference point dominates. For $\frac12<q\leq1$, $\alpha_q=2q-1$ and the one-sided term dominates, so that the exponent $1/\alpha_q$ blows up as $q\to\frac12$. This one-sided argument breaks down for $q\leq\frac12$, since the penalty then no longer dominates the fluctuations of the one-sided term, as detailed in \cref{rem:confinement_sharp}.

    \subsection{A suboptimal rate for vanishing regularization}

        Once the empirical minimizers are confined, it is possible to directly derive the analogue of \cref{thm:set_convergence} in the case of vanishing regularization. This is the purpose of \cref{thm:confinement_half}.

        To treat the case $\lambda=0$ together with $\lambda>0$, we first need some notation.
    For a target parameter $\lambda\geq0$ with $\mathcal{S}^\lambda\neq\emptyset$ and $D\geq0$, let the compact-set gap be
    \begin{equation}\label{eq:gap}
     g_D^\lambda(r)\coloneqq\inf\left\{\mathcal{J}^{\lambda}(\phi)-\mathcal{J}^{\lambda,\star} \,\middle|\, \phi\in\mathcal{M}\cap\ball{0}{D},\ \dist{\phi}{\mathcal{S}^\lambda}\ge r\right\},
    \end{equation}
    for $r>0$ with $\inf\varnothing=+\infty$. We write $g_D\coloneqq g_D^0$ for the unregularized target. For $\lambda>0$, the set $\mathcal{S}^\lambda$ is nonempty and compact under \cref{hyp:fun,hyp:lipschitz}, without requiring $\mathcal{S}^0\neq\emptyset$.
    The gap is strictly positive. Indeed, for $r>0$, the set $\{\phi\in\mathcal{M}\cap\ball{0}{D}:\dist{\phi}{\mathcal{S}^\lambda}\geq r\}$ is compact, since $\mathcal{M}$ is closed, and it is disjoint from $\mathcal{S}^\lambda$. If it is empty, then $g_D^\lambda(r)=+\infty$. Otherwise, the lower semicontinuous $\mathcal{J}^\lambda$ (\cref{rem:lsc}) attains its infimum on it at a point outside $\mathcal{S}^\lambda$, so $g_D^\lambda(r)>0$.

    \begin{theorem}[Excess risk and distance under vanishing regularization]\label{thm:confinement_half}
        Let \cref{hyp:fun,hyp:lipschitz} and \cref{hyp:poly_reg} hold, let $\delta\in(0,1)$, let $\lambda_n$ satisfy~\eqref{eq:def_lambdan}, and let $D\geq\bar D(a,\delta)$ of~\eqref{eq:Dbar}.
        \begin{enumerate}[(i)]
            \item\label{it:half-excess} For every $n\geq1$ and $t\geq0$, with probability at least $1-3\delta-2e^{-t}$, simultaneously
            \begin{equation}\label{eq:half-excess}
                \mathcal{S}_n^{\lambda_n}\subseteq\ball{0}{D}
                \quad\text{and}\quad
                \sup_{\phi\in\mathcal{S}_n^{\lambda_n}}\mathcal{E}(\phi)\leq\lambda_nR^\star+b_n(D,t).
            \end{equation}
            \item\label{it:half-distance} If \cref{hyp:hessian} holds with $\lambda=0$, then on the event in~\ref{it:half-excess},
            \begin{equation}\label{eq:half-distance}
                \dist{\mathcal{S}_n^{\lambda_n}}{\mathcal{S}^0}^2\leq
                \begin{cases}
                    \dfrac{2}{\tau}\left(\lambda_nR^\star+b_n(D,t)\right), & \lambda_nR^\star+b_n(D,t)<g_D(r),\\[1ex]
                    4D^2, & \text{otherwise}.
                \end{cases}
            \end{equation}
            \item\label{it:half-consequences} Under the additional assumption of~\ref{it:half-distance}, if $\lambda_n=a\sqrt{p/n}$, then $\dist{\mathcal{S}_n^{\lambda_n}}{\mathcal{S}^0}^2=\mathcal{O}_{\mathbb{P}}\left(\sqrt{p/n}\right)$.
        \end{enumerate}
    \end{theorem}

    The proof is deferred to \cref{apx:proofconfinment_half}, along with a graphical illustration of the result (\cref{fig:confinement_distance}).

    Since $\bar D(a,\delta)$ does not depend on $n$, the radius $D$ can be fixed once and for all, for instance $D=\bar D(a,\delta)$. With $\lambda_n=a\sqrt{p/n}$,
    \begin{equation*}
        \lambda_nR^\star+b_n(D,t)=\left(aR^\star+C_0LD\left(1+\sqrt{t/p}\right)\right)\sqrt{\frac pn},
    \end{equation*}
    so that, with probability at least $1-3\delta-2e^{-t}$, the excess risk of every empirical minimizer is of order $\sqrt{p/n}$. On the same event, under the quadratic growth condition of~\ref{it:half-distance} and once $\lambda_nR^\star+b_n(D,t)<g_D(r)$, the distance of every empirical minimizer to $\mathcal{S}^0$ is of order $(p/n)^{1/4}$.
    This result adds confinement to the argument of \cref{thm:set_convergence} but keeps its rate. We now sharpen it by peeling.

\subsection{A general peeling theorem}\label{ssec:peeling_general}

Let us write
\begin{align}\label{eq:peeling_Delta}
    T(\rho;D) \coloneqq \left\{\phi\in\mathcal{M}\cap\ball{0}{D} \;:\; \dist{\phi}{\mathcal{S}^\lambda}\leq\rho\right\}
\end{align}
for the truncated tube of radius $\rho$ around $\mathcal{S}^\lambda$.
We introduce the localized modulus of continuity, around the truncated tube $T(\rho;D)$, of the centered empirical process $\Delta_n=\mathcal{J}^\lambda_n-\mathcal{J}^\lambda$ of~\eqref{eq:def_Delta_n},
    \begin{align}\label{eq:osc_def}
        \Omega_n(\rho;D) \coloneqq \sup\left\{ \left|\Delta_n(\phi)-\Delta_n(\psi)\right| \;:\; \phi\in T(\rho;D),\ \psi\in\mathcal{M},\ \|\phi-\psi\|\leq\rho \right\},
    \end{align}
which we will seek to control using an entropy assumption (similar to the approach of~\cite[Sec.~14.1.1]{wainwright2019high}).
Bounds on such local empirical-process increments are a standard ingredient in peeling arguments for convergence rates, see~\cite[Appendix~A.1]{schotz2019convergence}.

\begin{assumption}[Local entropy of the minimizer set]\label{hyp:tube_entropy}
    There are $d\in[0,p]$ and $\rho_\star>0$ such that, for every $D>0$, there is a finite constant $C_\Sigma(D)\geq1$ for which, for every $\gamma\in(0,\rho_\star]$,
    \begin{align}\label{eq:tube_entropy}
        N\left(\mathcal{S}^\lambda\cap\ball{0}{D},\gamma\right)
        \leq C_\Sigma(D)\left(1+\frac{D}{\gamma}\right)^d.
    \end{align}
    Here $N(A,\gamma)$ denotes the smallest number of closed $\gamma$-balls with centers in $A$ that cover $A$, with $N(\emptyset,\gamma)=0$.
\end{assumption}

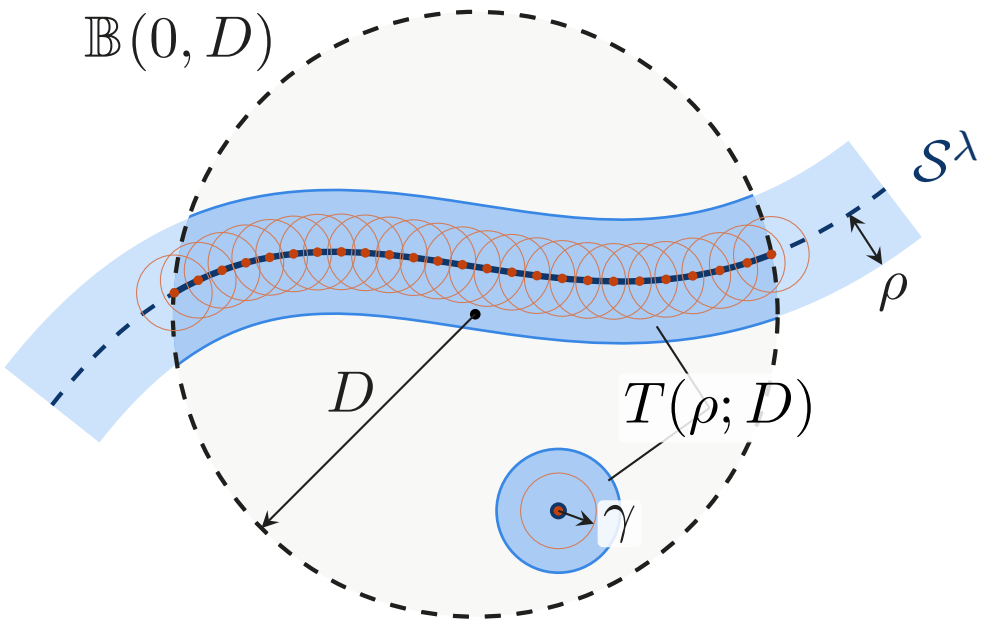
\begin{figure}[htbp]
    \centering
    \definecolor{s100}{HTML}{CDE2FB}
\definecolor{s250}{HTML}{86B6EF}
\definecolor{s400}{HTML}{3987E5}
\definecolor{s550}{HTML}{1C5CAB}
\definecolor{s700}{HTML}{0D366B}
\definecolor{ink}{HTML}{1F1F1E}
\definecolor{inkmuted}{HTML}{6B6A66}
\definecolor{accent}{HTML}{C2410C}
\tikzset{
  te/ball/.style={draw=ink, dashed, fill=inkmuted!5},
  te/set/.style={draw=s700, very thick},
  te/eps/.style={draw=accent!70, very thin},
  te/ctr/.style={fill=accent},
  te/lbl/.style={fill=white, fill opacity=0.85, text opacity=1, inner sep=1pt, rounded corners=1pt},
}
\def\R{2}\def\rh{0.4}\def\ep{0.25}\def\sc{1}%
\def\curve{(-2.8,-0.6) .. controls (-1.0,1.7) and (0.6,-0.9) .. (2.8,0.9)}
\def\curvecut{(-2.8,-0.6) .. controls (-1.0244,1.6688) and (0.5565,-0.8303) .. (2.7107,0.8291)}%
\def\iso{(0.55,-1.3)}
\def\teBackground{%
  \path[te/ball] (0,0) circle (\R);
  \begin{scope}[even odd rule]
    \clip (-3.15,-2.2) rectangle (3,2.2) (0,0) circle (\R);
    \draw[s100, line width=2*\sc*\rh cm] \curvecut;
  \end{scope}
  \begin{scope}
    \clip (0,0) circle (\R);
    \draw[s400, line width=2*\sc*\rh cm+1pt] \curve;  \fill[s400] \iso circle (\rh+0.018);
    \draw[s250!70, line width=2*\sc*\rh cm] \curve;   \fill[s250!70] \iso circle (\rh);
  \end{scope}
  \draw[ink, thick, dashed] (0,0) circle (\R);
  \begin{scope}
    \clip (0,0) circle (\R);
    \draw[te/set] \curve;
  \end{scope}
  \begin{scope}[even odd rule]
    \clip (-3,-2.2) rectangle (3,2.2) (0,0) circle (\R);
    \draw[s700, thick, dashed] \curvecut;
  \end{scope}
}
\begin{tikzpicture}[scale=\sc, font=\normalsize, line join=round]
  \teBackground
  \fill[s700] \iso circle (1.6pt);
  \foreach \x/\y in {-1.990253/0.141831, -1.832252/0.224943, -1.674544/0.290735, -1.517000/0.340713, -1.359491/0.376385, -1.201888/0.399257, -1.044059/0.410835, -0.885876/0.412626, -0.727209/0.406137, -0.567929/0.392874, -0.407906/0.374343, -0.247010/0.352053, -0.085112/0.327508, 0.077918/0.302216, 0.242209/0.277683, 0.407891/0.255416, 0.575094/0.236922, 0.743948/0.223706, 0.914581/0.217276, 1.087123/0.219139, 1.261705/0.230800, 1.438455/0.253767, 1.617503/0.289545, 1.798980/0.339643, 1.958323/0.395807, 0.550000/-1.300000} {
    \draw[te/eps] (\x,\y) circle (\ep);
    \fill[te/ctr] (\x,\y) circle (0.9pt);
  }
  \draw[ink, ->, >=stealth] (0.55,-1.3) -- ++(-20:\ep) node[pos=1, right=0.5pt, te/lbl] {$\gamma$};
  \draw[ink, <->, >=stealth] (2.474,0.662) -- ++(-57:\rh) node[pos=1, below=-0.5pt, inner sep=2pt, xshift=2pt] {$\rho$};
  \fill (0,0) circle (1pt);
  \draw[ink, ->, >=stealth] (0,0) -- (-135:\R) node[pos=0.46, above left=-1pt, inner sep=1pt] {$D$};
  \draw[ink, thin] (1.2,-0.08) -- (1.55,-0.62);
  \draw[ink, thin] (0.88,-1.1) -- (1.55,-0.62);
  \node[te/lbl] at (1.62,-0.62) {$T(\rho;D)$};
  \node[text=s700, inner sep=1pt] at (3.12,1.05) {$\mathcal{S}^\lambda$};
  \node[text=ink, te/lbl] at (-1.95,1.8) {$\ball{0}{D}$};
\end{tikzpicture}
    \caption{The truncated tube~\eqref{eq:peeling_Delta} and the minimizer-set covering of \cref{hyp:tube_entropy} in $\real^2$, with $\mathcal{M}=\real^2$, for a minimizer set $\mathcal{S}^\lambda$ made of an unbounded curve and an isolated point. The truncated tube $T(\rho;D)$ (shaded) gathers the points of $\ball{0}{D}$ (dashed) at distance at most $\rho$ from $\mathcal{S}^\lambda$. The part of the $\rho$-tube outside $\ball{0}{D}$ (faint) is discarded. The orange $\gamma$-balls cover $\mathcal{S}^\lambda\cap\ball{0}{D}$, with centers on the minimizer set. To control the process on the tube, the proof of \cref{lem:oscillation} uses a covering of the minimizers in the larger ball $\ball{0}{D+\rho_\star}$ at scale $\rho$.}
    \label{fig:tube_entropy}
\end{figure}

The exponent $d$ plays the role of a tangential dimension and will enable us to encompass both isolated minimizers and manifolds of them. The truncated tube and a covering of the minimizer set are illustrated in \cref{fig:tube_entropy}. Using this entropy assumption, we show the following result in \cref{app:proofs_peeling}.

\begin{restatable}{lemma}{tubeosc}
\label{lem:oscillation}
    Let \cref{hyp:fun,hyp:lipschitz,hyp:tube_entropy} hold and let $L$ be as in~\eqref{eq:def_L}. There is an absolute constant $C_T>0$ such that, for every $n\geq1$, $0<\rho\leq\rho_\star$, $D>0$ and $u\geq0$, with probability at least $1-2e^{-u^2}$,
    \begin{equation}\label{eq:oscillation}
        \Omega_n(\rho;D)\leq C_T\frac{L\rho}{\sqrt n}\left(\sqrt{E(\rho;D)}+u\right),\quad E(\rho;D)\coloneqq p+d\log\left(1+\frac{D+\rho_\star}{\rho}\right)+\log C_\Sigma(D+\rho_\star).
    \end{equation}
\end{restatable}

We are now ready to state our general result, noting that $\mathcal{S}_n$ is not required to minimize $\mathcal{J}^\lambda_n$, only to satisfy~\ref{hyp:peel:conf}--\ref{hyp:peel:bias} below (which is what will enable vanishing regularization).

\begin{theorem}[General peeling bound]\label{thm:peeling_general}
    Let \cref{hyp:fun,hyp:lipschitz,hyp:hessian,hyp:tube_entropy} hold, assume $\mathcal{S}^\lambda\neq\emptyset$, let $\mathcal{S}_n$ be a random nonempty closed subset of $\mathcal{M}$ and $D>0$ be deterministic, and set
    \begin{equation*}
        \rho_{\max}\coloneqq\min\{\rho_\star,r\}, \quad c_{\mathrm{P}}\coloneqq\frac{\tau^2}{L^2}\min\left\{1,\frac{1}{256\,C_T^2}\right\}.
    \end{equation*}
    Suppose that, for some deterministic $\beta_n,\beta_n'\geq0$ and $\eta_n\in[0,1]$, the following properties hold simultaneously with probability at least $1-\eta_n$:
    \begin{enumerate}
        \item\label{hyp:peel:conf} \emph{(localization)} $\mathcal{S}_n\subseteq T(\rho_{\max};D)$;
        \item\label{hyp:peel:bias} \emph{(near-optimality)} for every $\phi\in\mathcal{S}_n$, there is a nearest point $\psi\in\mathcal{S}^\lambda$ with
        \begin{align}\label{eq:peel_bias}
            \mathcal{J}^\lambda_n(\phi)-\mathcal{J}^\lambda_n(\psi) \;\leq\; \beta_n\|\phi-\psi\| + \beta_n' .
        \end{align}
    \end{enumerate}
    Then, for every deterministic $\rho$ satisfying
    \begin{align}\label{eq:peel_range}
        \max\left\{\frac{16\beta_n}{\tau},\ \sqrt{\frac{8\beta_n'}{\tau}},\ \sqrt{\frac{2E(2\rho;D)}{ c_{\mathrm{P}} n}}\right\} \;\leq\; \rho \;\leq\; \frac{\rho_{\max}}{2} ,
    \end{align}
    with probability at least $1-\eta_n-4e^{-c_{\mathrm{P}}n\rho^2}$, simultaneously
    \begin{align}\label{eq:peel_tail}
        \dist{\mathcal{S}_n}{\mathcal{S}^\lambda} \;\leq\; \rho
        \qquad\text{and}\qquad
        \sup_{\phi\in\mathcal{S}_n}\mathcal{E}^\lambda(\phi) \;\leq\; \frac{\tau}{2}\rho^2 .
    \end{align}
\end{theorem}

\begin{figure}[htbp]
    \centering
    \definecolor{s100}{HTML}{CDE2FB}
\definecolor{s250}{HTML}{86B6EF}
\definecolor{s400}{HTML}{3987E5}
\definecolor{s550}{HTML}{1C5CAB}
\definecolor{s700}{HTML}{0D366B}
\definecolor{ink}{HTML}{1F1F1E}
\definecolor{inkmuted}{HTML}{6B6A66}
\definecolor{accent}{HTML}{C2410C}
\tikzset{empmin/.style={cross out, draw=accent, line width=0.8pt, line cap=round, inner sep=0pt, minimum size=1.7mm}}
\tikzset{pl/lbl/.style={fill=white, fill opacity=0.85, text opacity=1, inner sep=1pt, rounded corners=1pt}}
\begin{tikzpicture}[font=\normalsize, line join=round, baseline=(cap.base)]
  \def\D{3.0}
  \def\SA{(-3.45,-1.95) .. controls (-1.9,-1.85) and (-0.66,0.18) .. (0.18,0.144)}
  \def\SB{(0.18,0.144) .. controls (1.02,0.108) and (2.1,1.5) .. (2.85,2.6)}
  \def\SBc{.. controls (1.02,0.108) and (2.1,1.5) .. (2.85,2.6)}
  \begin{scope}
    \clip (0,0) circle (\D);
    \draw[s550, line width=1.92cm+0.45pt] \SA \SBc;
    \draw[s100, line width=1.92cm-0.45pt] \SA \SBc;
    \draw[s550, line width=0.96cm+0.45pt] \SA \SBc;
    \draw[s250!60, line width=0.96cm-0.45pt] \SA \SBc;
    \draw[s550, line width=0.48cm+0.45pt] \SA \SBc;
    \draw[s400!75, line width=0.48cm-0.45pt] \SA \SBc;
  \end{scope}
  \draw[ink, thick, dashed] (0,0) circle (\D);
  \draw[s700, very thick] \SA \SB;
  \path \SA node[pos=0.55, sloped, minimum width=2mm, inner sep=0pt] (rr) {};
  \path \SB node[pos=0.03, empmin, yshift=0.08cm] (x1) {}
            node[pos=0.25, empmin, yshift=-0.08cm] (x2) {}
            node[pos=0.45, sloped, minimum width=2mm, inner sep=0pt] (pp) {}
            node[pos=0.58, sloped, minimum width=2mm, inner sep=0pt] (qq) {};
  \coordinate (phi) at ($(pp.center)!0.72cm!-90:(pp.east)$);
  \fill[s700] (pp.center) circle (1.4pt);
  \node[empmin] at (phi) {};
  \draw[ink, thin, dash pattern=on 2.727pt off 2.727pt, shorten <=1.4pt] (pp.center) -- (phi);
  \fill (0,0) circle (1pt);
  \coordinate (rmaxend) at ($(rr.center)!0.96cm!90:(rr.east)$);
  \draw[s550, <->, >=stealth, thin] (rr.center) -- (rmaxend);
  \node[s550, inner sep=0.5pt] at ($(rr.center)!1.34cm!90:(rr.east)$) {$\rho_{\max}$};
  \coordinate (rhoend) at ($(qq.center)!0.24cm!90:(qq.east)$);
  \node[ink, pl/lbl] (rl) at ($(qq.center)!1.25cm!90:(qq.east)$) {$\rho$};
  \draw[ink, thin] (rl) -- (rhoend);
  \draw[ink, ->, >=stealth] (0,0) -- (-100:\D) node[pos=0.7, anchor=west, inner sep=1pt, pl/lbl, xshift=1pt] {$D$};
  \node[s700, pl/lbl] (psil) at ($(pp.center)+(-1.5,0.55)$) {$\psi$};
  \draw[s700, thin] (psil) -- (pp.center);
  \node[accent, pl/lbl] (phil) at ($(pp.center)!1.35cm!-90:(pp.east)+(0.25,0.2)$) {$\phi$};
  \draw[accent, thin] (phil) -- (phi);
  \node[s700, inner sep=1pt, anchor=west] at (2.7,2.3) {$\mathcal{S}^\lambda$};
  \node[accent, pl/lbl, anchor=north] (sn) at (0.45,-1.3) {$\mathcal{S}_n$};
  \draw[accent, thin] (sn.north) -- (x1.center);
  \draw[accent, thin] (sn.north) -- (x2.center);
  \node[ink, pl/lbl, anchor=west] (k2) at (0.9,-1.85) {$2e^{-u_2^2}$};
  \draw[ink, thin] (k2.north) -- (1.224,-0.255);
  \path \SA node[pos=0.695, sloped, minimum width=2mm, inner sep=0pt] (kk) {};
  \node[ink, pl/lbl, anchor=south] (k1) at ($(kk.center)!1.9cm!90:(kk.east)$) {$2e^{-u_1^2}$};
  \draw[ink, thin] (k1.south) -- ($(kk.center)!0.36cm!90:(kk.east)$);
  \node[ink, pl/lbl] at (-0.7,2.3) {$\mathcal{A}_n^c$};
  \node[anchor=north] (cap) at (0,-\D-0.45) {(a) tube shells around $\mathcal{S}^\lambda$};
\end{tikzpicture}\hfill
\begin{tikzpicture}[font=\normalsize, baseline=(cap.base)]
  \begin{axis}[
      name=ax, width=6.4cm, height=6.6cm,
      xmode=log, ymode=log, log basis x=2, log basis y=2,
      xmin=0.125, xmax=8, ymin=0.02, ymax=200,
      xlabel={distance $t$ to $\mathcal{S}^\lambda$},
      xtick={1,2,4}, xticklabels={$\rho$,$2\rho$,$\rho_{\max}$}, ytick=\empty,
      axis lines=left, axis line style={ink}, tick style={ink},
      y axis line style={shorten >=-0.3cm},
      tick label style={font=\normalsize, text=ink}, label style={font=\normalsize, text=ink},
      clip=false, axis on top,
    ]
    \fill[s400!75] (axis cs:0.125,0.02) rectangle (axis cs:1,200);
    \fill[s250!60] (axis cs:1,0.02) rectangle (axis cs:2,200);
    \fill[s100] (axis cs:2,0.02) rectangle (axis cs:4,200);
    \node[ink, font=\scriptsize, anchor=south] at (axis cs:1.414,200) {$k{=}1$};
    \node[ink, font=\scriptsize, anchor=south] at (axis cs:2.828,200) {$k{=}2$};
    \node[ink, anchor=south] at (axis cs:5.657,200) {$\mathcal{A}_n^c$};
    \addplot[s700, thick, domain=0.125:8, samples=40] {2*x^2};
    \addplot[accent, thick, domain=0.125:8, samples=2] {x/2};
    \draw[ink, densely dotted] (axis cs:0.25,0.02) -- (axis cs:0.25,0.125);
    \node[ink, anchor=north, inner sep=1pt] at (axis cs:0.25,0.02) {$\asymp\!\sqrt{E/n}$};
    \addplot[s700, semithick, dash pattern=on 3pt off 2pt, jump mark left] coordinates {(1,2) (2,8) (4,8)};
    \addplot[accent, semithick, dash pattern=on 3pt off 2pt, dash phase=3pt, jump mark right] coordinates {(1,1) (2,1) (4,2)};
    \draw[ink, <->, >=stealth] (axis cs:1.094,1) -- (axis cs:1.094,2);
    \node[ink, font=\footnotesize, inner sep=0pt, anchor=mid] at (axis cs:1.513,1.414) {${\propto}\,u_1$};
    \draw[ink, <->, >=stealth] (axis cs:2.188,2) -- (axis cs:2.188,8);
    \node[ink, font=\footnotesize, inner sep=0pt, anchor=mid] at (axis cs:3.026,4) {${\propto}\,u_2$};
    \node[s700, anchor=west, align=left] at (axis cs:8,128) {growth $\tfrac\tau2\,t^2$};
    \node[accent, anchor=west, align=left] at (axis cs:8,4) {$\Delta_n \propto t\sqrt{E/n}$};
  \end{axis}
  \node[anchor=north] (cap) at ($(ax.south)+(0,-1.25)$) {(b) growth vs $\Delta_n$};
\end{tikzpicture}
    \caption{\Cref{thm:peeling_general} in $\real^2$.
    (a)~The truncated tube $T(\rho_{\max};D)$ (blue), inside $\ball{0}{D}$ (black dashed), is peeled into the $\rho$-tube around $\mathcal{S}^\lambda$ (dark blue) and the dyadic shells $\{2^{k-1}\rho<\dist{\cdot}{\mathcal{S}^\lambda}\leq2^k\rho\}$, $k=1,2$ (lighter blues).
    Points of $\mathcal{S}_n$ ($\times$) outside the tube occur only on $\mathcal{A}_n^c$, of probability at most $\eta_n$, and shell $k$ contains one on $\mathcal{A}_n$ with probability at most $2e^{-u_k^2}$.
    A point $\phi$ of the second shell is compared with a nearest point $\psi\in\mathcal{S}^\lambda$.
    (b)~On each shell (logarithmic axes), the quadratic growth at the inner radius is compared with the increments of $\Delta_n$ at the outer radius (dashed staircases). The growth dominates beyond the order $\sqrt{E/n}$.
    }\label{fig:peeling}
\end{figure}
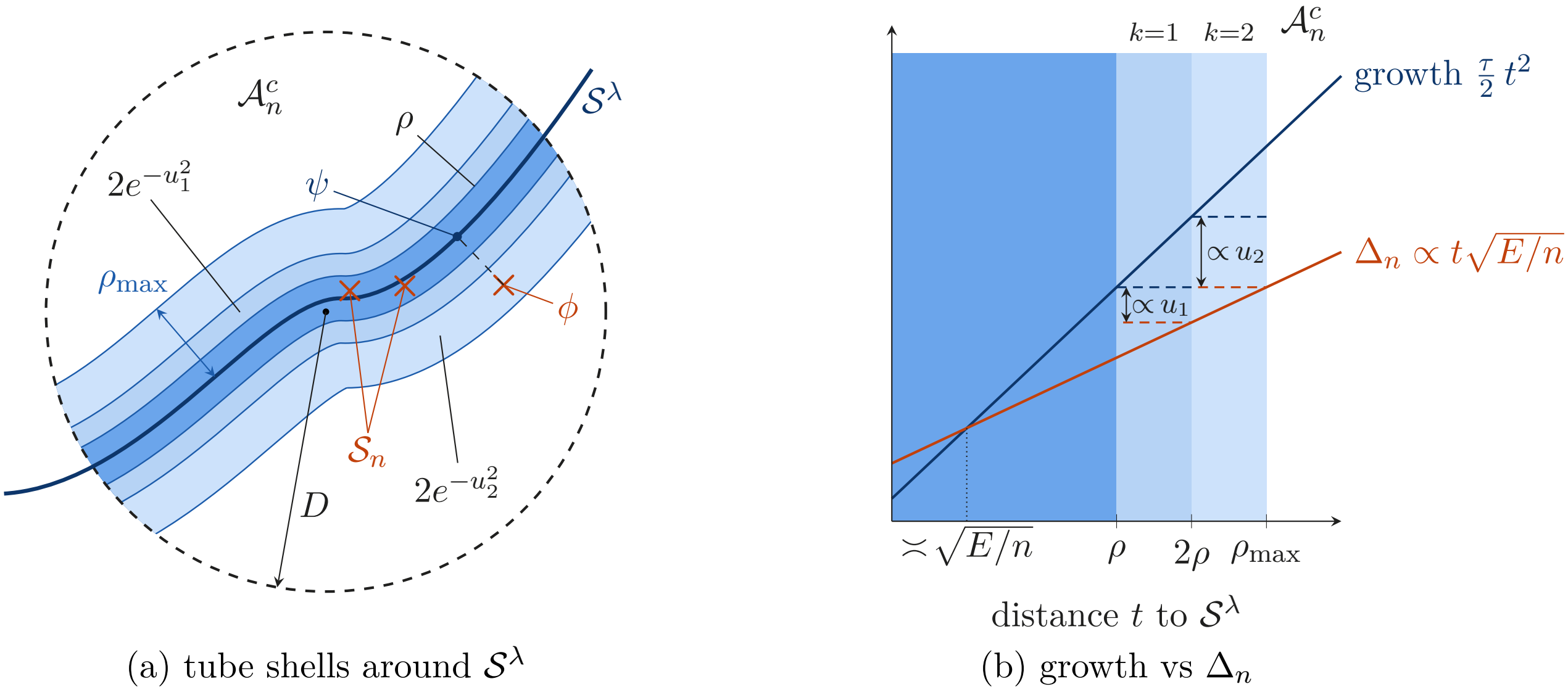

\Cref{thm:peeling_general} combines two classical ideas. The first is peeling over dyadic shells (see~\cite[Thm.~5.52]{vandervaart1998asymptotic}, \cite[Chap.~14]{wainwright2019high}, \cite{vandegeer2000applications,bartlett2005local,schotz2019convergence}). The second, when the minimizers are not unique, is to compare each point with a nearby minimizer rather than with the whole solution set (see, e.g.,~\cite{koltchinskii2006local,shapiro2009lectures}).
Here, both ideas are combined in parameter space, so that the rate depends on $\mathcal{S}^\lambda$ only through its local covering numbers, and the estimator is not specified but only satisfies~\ref{hyp:peel:conf}--\ref{hyp:peel:bias}.
This allows us to use this theorem for exact minimizers, vanishing regularization and approximate minimizers (with $\beta_n'=\varepsilon_n$ for $\varepsilon_n$-minimizers, an extension we do not detail).

Replacing a uniform control of the process on the whole localizing set, as in~\cite{nguyen2026saa} for instance, by dyadic peeling is what improves the rates. To do so, we rely on a chaining inequality localized on tubes (\cref{lem:oscillation}). It replaces the chaining over the whole truncated set $\mathcal{M}\cap\ball{0}{D}$ used in \cref{lemma:basin_convergence,thm:confinement_half}. It also replaces the pointwise Hoeffding bound on a single net of \cref{lemma:basin_convergence_net}.

The localized distance bound also sharpens the excess-risk bound.
In \cref{thm:set_convergence}, the distance is deduced from the excess risk through quadratic growth, so that both the excess risk and the squared distance are of order $n^{-1/2}$.
Here, the order is reversed. Once $\mathcal{S}_n$ is within $\rho$ of $\mathcal{S}^\lambda$, the increments of $\Delta_n$ between a point of $\mathcal{S}_n$ and a nearest point in $\mathcal{S}^\lambda$ are controlled by $\Omega_n(2\rho;D)$, which is of order $\rho^2$ by the entropy constraint in~\eqref{eq:peel_range}.
Near-optimality then bounds the excess risk by a multiple of $\rho^2$, so that it inherits the fast rate of the squared distance.

In the terminology of fast-rate theory, \cref{hyp:lipschitz,hyp:hessian} yield a local Bernstein-type condition relative to the nearest minimizer. Such conditions are the classical source of fast rates for the excess risk, which peeling or local complexities exploit~\cite{bartlett2005local,koltchinskii2006local}. Since this condition is only local, confinement and entry have to be established first.

\begin{proof}
    The argument is illustrated in \cref{fig:peeling}. Write $\mathsf{d}_\lambda(\phi)\coloneqq\dist{\phi}{\mathcal{S}^\lambda}$ and
    \begin{equation*}
        \mathsf{d}_n\coloneqq\dist{\mathcal{S}_n}{\mathcal{S}^\lambda}
        =\sup_{\phi\in\mathcal{S}_n}\mathsf{d}_\lambda(\phi).
    \end{equation*}

    Let $\mathcal{A}_n$ be an event of probability at least $1-\eta_n$ on which~\ref{hyp:peel:conf}--\ref{hyp:peel:bias} hold. We work on $\mathcal{A}_n$ and add the probability of its complement at the end.

    \noindent\underline{Step 1: base inequality.} Let $\phi\in\mathcal{S}_n$ with $\mathsf{d}_\lambda(\phi)>\rho$, and choose a nearest point $\psi\in\mathcal{S}^\lambda$ as in~\ref{hyp:peel:bias}. By~\ref{hyp:peel:conf}, $\phi\in T(\mathsf{d}_\lambda(\phi);D)$ and $\mathsf{d}_\lambda(\phi)\leq\rho_{\max}\leq r$, while $\psi\in\mathcal{M}$ and $\|\phi-\psi\|=\mathsf{d}_\lambda(\phi)$. Quadratic growth and near-optimality give
    \begin{equation*}
        \frac{\tau}{2}\mathsf{d}_\lambda(\phi)^2
        \leq\mathcal{J}^\lambda(\phi)-\mathcal{J}^\lambda(\psi)
        \leq\Omega_n(\mathsf{d}_\lambda(\phi);D)+\beta_n\mathsf{d}_\lambda(\phi)+\beta_n'.
    \end{equation*}
    The first two lower bounds on $\rho$ in~\eqref{eq:peel_range} together with $\mathsf{d}_\lambda(\phi)>\rho$ give
    \begin{equation*}
        \beta_n\mathsf{d}_\lambda(\phi)+\beta_n'
        \leq\frac{\tau}{16}\rho\mathsf{d}_\lambda(\phi)+\frac{\tau}{8}\rho^2
        \leq\frac{3\tau}{16}\mathsf{d}_\lambda(\phi)^2
        \leq\frac{\tau}{4}\mathsf{d}_\lambda(\phi)^2.
    \end{equation*}
    Subtracting this bound from the preceding inequality yields
    \begin{equation*}
        \Omega_n(\mathsf{d}_\lambda(\phi);D)
        \geq\frac{\tau}{2}\mathsf{d}_\lambda(\phi)^2-(\beta_n\mathsf{d}_\lambda(\phi)+\beta_n')
        \geq\frac{\tau}{4}\mathsf{d}_\lambda(\phi)^2.
    \end{equation*}

    \noindent\underline{Step 2: exclude each shell.} Set $K\coloneqq\lceil\log_2(\rho_{\max}/\rho)\rceil$ and consider the shells $\mathsf{d}_\lambda(\phi)\in(2^{k-1}\rho,2^k\rho]$, $k=1,\ldots,K$. Define their truncated outer radii by
    \begin{equation}\label{eq:peel_shell_radius}
        \rho_k\coloneqq\min\{2^k\rho,\rho_{\max}\}\leq\rho_\star.
    \end{equation}
    If a point belongs to shell $k$, monotonicity of $\Omega_n(\cdot;D)$ and Step~1 imply
    \begin{equation*}
        \Omega_n(\rho_k;D)>\frac{\tau}{4}(2^{k-1}\rho)^2.
    \end{equation*}
    Set $u_k\coloneqq\sqrt{c_{\mathrm{P}}n}\,2^{k-1}\rho$. Since $\rho_k\geq2\rho$, the entropy constraint in~\eqref{eq:peel_range} gives
    \begin{equation*}
        E(\rho_k;D)\leq E(2\rho;D)
        \leq c_{\mathrm{P}}n\rho^2\leq u_k^2.
    \end{equation*}
    Applying \cref{lem:oscillation} at radius $\rho_k$ and deviation level $u_k$, outside an event of probability at most $2e^{-u_k^2}$,
    \begin{equation*}
        \Omega_n(\rho_k;D)
        \leq\frac{C_TL\rho_k}{\sqrt n}\left(\sqrt{E(\rho_k;D)}+u_k\right)
        \leq\frac{2C_TL\rho_k u_k}{\sqrt n}
        \leq\frac{\tau}{4}(2^{k-1}\rho)^2.
    \end{equation*}
    The last inequality uses $\rho_k\leq2^k\rho$ and $\sqrt{c_{\mathrm{P}}}\leq\tau/(16C_TL)$. Thus, the event that shell $k$ contains a point of $\mathcal{S}_n$ and $\mathcal{A}_n$ holds has probability at most $2e^{-u_k^2}$.

    \noindent\underline{Step 3: union bound.} Define the event
    \begin{equation*}
        \mathcal{G}\coloneqq\mathcal{A}_n\cap\bigcap_{k=1}^K\left\{\Omega_n(\rho_k;D)\leq\frac{\tau}{4}(2^{k-1}\rho)^2\right\}.
    \end{equation*}
    On $\mathcal{G}$, if $\mathsf{d}_n>\rho$, some $\phi\in\mathcal{S}_n$ has distance in $(\rho,\rho_{\max}]$, hence belongs to one of the $K$ shells. By Step~2, the oscillation must then exceed the corresponding threshold, which contradicts the definition of $\mathcal{G}$. Thus $\mathsf{d}_n\leq\rho$ on $\mathcal{G}$. Each of the $K$ events in the definition of $\mathcal{G}$ fails with probability at most $2e^{-u_k^2}$ by Step~2. Therefore
    \begin{align*}
        \mathbb{P}\left[\mathcal{G}^c\right]
        \leq\mathbb{P}\left[\mathcal{A}_n^c\right]+2\sum_{k=1}^K e^{-u_k^2}
        \leq\eta_n+2\sum_{k=1}^K e^{-u_k^2}.
    \end{align*}
    To bound the sum, note that $u_k^2=4^{k-1}c_{\mathrm{P}}n\rho^2$ and that $c_{\mathrm{P}}n\rho^2\geq2E(2\rho;D)\geq2$ by~\eqref{eq:peel_range}. Since $4^{k-1}\geq k$,
    \begin{equation*}
        2\sum_{k=1}^K e^{-u_k^2}
        \leq2\sum_{k\geq1}e^{-4^{k-1}c_{\mathrm{P}}n\rho^2}
        \leq2\sum_{k\geq1}e^{-kc_{\mathrm{P}}n\rho^2}
        =\frac{2e^{-c_{\mathrm{P}}n\rho^2}}{1-e^{-c_{\mathrm{P}}n\rho^2}}
        \leq4e^{-c_{\mathrm{P}}n\rho^2},
    \end{equation*}
    where the last inequality uses $e^{-c_{\mathrm{P}}n\rho^2}\leq e^{-2}<\frac12$. Hence $\mathbb{P}[\mathcal{G}]\geq1-\eta_n-4e^{-c_{\mathrm{P}}n\rho^2}$, and $\mathsf{d}_n\leq\rho$ on $\mathcal{G}$, which is the first part of~\eqref{eq:peel_tail}.

    \noindent\underline{Step 4: excess risk.} Work on $\mathcal{G}$, let $\phi\in\mathcal{S}_n$, and choose a nearest point $\psi\in\mathcal{S}^\lambda$ as in~\ref{hyp:peel:bias}. By Step~3, $\|\phi-\psi\|=\mathsf{d}_\lambda(\phi)\leq\rho$. Moreover $\phi\in T(2\rho;D)$ by~\ref{hyp:peel:conf} and Step~3, and $\|\phi-\psi\|\leq2\rho$. Since $\rho\leq\rho_{\max}/2$, we have $K\geq1$ and $\rho_1=2\rho$ in~\eqref{eq:peel_shell_radius}, so that the definition of $\mathcal{G}$ gives
    \begin{equation*}
        \left|\Delta_n(\phi)-\Delta_n(\psi)\right|\leq\Omega_n(2\rho;D)\leq\frac{\tau}{4}\rho^2 .
    \end{equation*}
    Writing $\mathcal{J}^\lambda=\mathcal{J}_n^\lambda-\Delta_n$ at both points, with $\mathcal{J}^\lambda(\psi)=\mathcal{J}^{\lambda,\star}$, near-optimality~\eqref{eq:peel_bias} and the first two lower bounds on $\rho$ in~\eqref{eq:peel_range} give
    \begin{equation*}
        \mathcal{E}^\lambda(\phi)
        =\mathcal{J}_n^\lambda(\phi)-\mathcal{J}_n^\lambda(\psi)-\left(\Delta_n(\phi)-\Delta_n(\psi)\right)
        \leq\beta_n\rho+\beta_n'+\frac{\tau}{4}\rho^2
        \leq\left(\frac{1}{16}+\frac{1}{8}+\frac{1}{4}\right)\tau\rho^2
        \leq\frac{\tau}{2}\rho^2 .
    \end{equation*}
    Taking the supremum over $\phi\in\mathcal{S}_n$ gives the second part of~\eqref{eq:peel_tail}, on the same event $\mathcal{G}$.
\end{proof}

\subsection{Sharper rates}\label{ssec:confinement_to_peeling}

We combine the confinement results of \cref{lemma:basin_convergence} (fixed regularization) and \cref{prop:confinement_half} (vanishing regularization) with the peeling result of \cref{thm:peeling_general}. The compact-set gap (see \eqref{eq:gap}) first places the empirical minimizers in the tube where quadratic growth holds. Peeling then separates the regularization bias from the statistical error.

We consider two separate regimes for the regularization:
\begin{center}
    \renewcommand{\arraystretch}{1.4}
    \begin{tabular}{lccc}
        \toprule
        Regime & \shortstack{Confinement failure\\$\pi_n$} & \shortstack{Excess-risk bound\\$\bar b_n(D,t)$} & \shortstack{Near-optimality coefficient\\$\beta_n$} \\
        \midrule
        Fixed: $\lambda_n=\lambda>0$ & $2e^{-2n}$ & $b_n(D,t)$ & $0$ \\
        Vanishing: $\lambda=0<\lambda_n$ & $3\delta$ & $\lambda_nR^\star+b_n(D,t)$ & $\lambda_nL_R(D+\rho_{\max})$ \\
        \bottomrule
    \end{tabular}
\end{center}
where $b_n$ is the chaining bound~\eqref{eq:def_bn}, $L_R$ is defined in \cref{thm:sharp_rates} below, and the confinement and excess-risk bounds follow from \cref{lemma:basin_convergence,thm:confinement_half}. The excess-risk bound guarantees entry into the tube, $\mathcal{S}_n^{\lambda_n}\subseteq T(\rho_{\max};D)$, whenever $\bar b_n(D,t)<g_D^\lambda(\rho_{\max})$. Since $\bar b_n(D,t)=\bar b_n(D,0)+C_0LD\sqrt{t/n}$, define the corresponding entry exponent by
\begin{equation}\label{eq:entry_exponent_half}
    t_n(D)\coloneqq\left(\frac{\sqrt n\left(g_D^\lambda(\rho_{\max})-\bar b_n(D,0)\right)}{C_0LD}\right)_+^2,
\end{equation}
with $t_n(D)=+\infty$ when $g_D^\lambda(\rho_{\max})=+\infty$ and $e^{-\infty}=0$.

\begin{theorem}[Fast rates via confinement and peeling]\label{thm:sharp_rates}
    Let \cref{hyp:fun,hyp:lipschitz,hyp:hessian,hyp:tube_entropy} hold at the target $\lambda$, let $\delta\in(0,1)$, and consider either
    \begin{itemize}
        \item fixed regularization: $\lambda_n=\lambda>0$ and $D\geq\max\{1,D_\lambda\}$,
        \item vanishing regularization: $\lambda=0$, \cref{hyp:poly_reg}, $\lambda_n$ satisfying~\eqref{eq:def_lambdan} and $D\geq\bar D(a,\delta)$ of~\eqref{eq:Dbar}. Moreover, $R$ is locally Lipschitz, that is, for every $A\geq1$, there exists a finite deterministic constant $L_R(A)\geq0$ such that
    \begin{equation}\label{eq:regularizer_lipschitz}
        |R(\phi)-R(\psi)|\leq L_R(A)\|\phi-\psi\|
        \qquad\text{for all }\phi,\psi\in\mathcal{M}\cap\ball{0}{A}.
    \end{equation}
    \end{itemize}
    Use $\pi_n$ and $\beta_n$ from the table above and $t_n(D)$ from~\eqref{eq:entry_exponent_half}, let $\rho_{\max}$ and $c_{\mathrm{P}}$ be as in \cref{thm:peeling_general}, and set $s_n\coloneqq\min\{L/(\tau\sqrt n),\rho_{\max}\}$.
    \begin{enumerate}[(i)]
        \item\label{it:sharp-entry} For every $n\geq1$, with probability at least $1-\pi_n-2e^{-t_n(D)}$, $\mathcal{S}_n^{\lambda_n}\subseteq T(\rho_{\max};D)$.
        \item\label{it:sharp-bound} For every $n\geq1$, with probability at least $1-\pi_n-\delta-2e^{-t_n(D)}$, simultaneously
        \begin{equation}\label{eq:cp_half_bound}
            \dist{\mathcal{S}_n^{\lambda_n}}{\mathcal{S}^\lambda}^2
            \leq
            u_n(\delta),
            \qquad
            u_n(\delta)\coloneqq
                \frac{256\beta_n^2}{\tau^2}
                +\frac{2E(s_n;D)+\log(4/\delta)}{c_{\mathrm{P}}n},
        \end{equation}
        and
        \begin{equation}\label{eq:cp_excess}
            \sup_{\phi\in\mathcal{S}_n^{\lambda_n}}\mathcal{E}^\lambda(\phi)\leq\frac{\tau}{2}\,u_n(\delta).
        \end{equation}
        \item\label{it:sharp-rates} Consequently, choose $D$ independently of $n$. For fixed regularization, take $D=\max\{1,D_\lambda\}$. For vanishing regularization, take $\lambda_n=a\sqrt{p/n}$ and, for each $\delta\in(0,1)$, $D=\bar D(a,\delta)$. Then, in both regimes,
        \begin{equation}\label{eq:cp_rates}
            \dist{\mathcal{S}_n^{\lambda_n}}{\mathcal{S}^\lambda}^2=\mathcal{O}_{\mathbb{P}}\left(\frac{p+d\log n}{n}\right)
            \qquad\text{and}\qquad
            \sup_{\phi\in\mathcal{S}_n^{\lambda_n}}\mathcal{E}^\lambda(\phi)=\mathcal{O}_{\mathbb{P}}\left(\frac{p+d\log n}{n}\right).
        \end{equation}
    \end{enumerate}
\end{theorem}

\begin{proof}
    Define the confinement and entry events $\mathcal{C}_n\coloneqq\{\mathcal{S}_n^{\lambda_n}\subseteq\ball{0}{D}\}$ and $\mathcal{T}_n\coloneqq\{\dist{\mathcal{S}_n^{\lambda_n}}{\mathcal{S}^\lambda}\leq\rho_{\max}\}$, so that $\mathcal{C}_n\cap\mathcal{T}_n=\{\mathcal{S}_n^{\lambda_n}\subseteq T(\rho_{\max};D)\}$.

    \noindent\underline{Item~\ref{it:sharp-entry}: confinement and entry.} If $t_n(D)=0$, the bound is trivial. Otherwise, fix $0\leq t<t_n(D)$, so that $\bar b_n(D,t)<g_D^\lambda(\rho_{\max})$ by~\eqref{eq:entry_exponent_half}. By \cref{lemma:basin_convergence}\ref{it:basin-conf}--\ref{it:basin-excess} for fixed regularization, respectively \cref{thm:confinement_half}\ref{it:half-excess} for vanishing regularization, outside an event of probability at most $\pi_n+2e^{-t}$, every $\phi\in\mathcal{S}_n^{\lambda_n}$ belongs to $\mathcal{M}\cap\ball{0}{D}$ and satisfies $\mathcal{J}^\lambda(\phi)-\mathcal{J}^{\lambda,\star}\leq\bar b_n(D,t)<g_D^\lambda(\rho_{\max})$. By the definition~\eqref{eq:gap} of the gap, $\dist{\phi}{\mathcal{S}^\lambda}<\rho_{\max}$ for each such $\phi$, so that $\mathcal{C}_n\cap\mathcal{T}_n$ holds. Thus $\mathbb{P}[(\mathcal{C}_n\cap\mathcal{T}_n)^c]\leq\pi_n+2e^{-t}$, and letting $t \to t_n(D)$, including $t\to\infty$ when $t_n(D)=+\infty$, gives
    \begin{equation*}
        \mathbb{P}\left[(\mathcal{C}_n\cap\mathcal{T}_n)^c\right]\leq\pi_n+2e^{-t_n(D)}.
    \end{equation*}
    Since $\mathcal{C}_n\cap\mathcal{T}_n=\{\mathcal{S}_n^{\lambda_n}\subseteq T(\rho_{\max};D)\}$, this is item~\ref{it:sharp-entry}.

    \noindent\underline{Item~\ref{it:sharp-bound}: distance and excess risk bounds.} Write $u\coloneqq u_n(\delta)$ of~\eqref{eq:cp_half_bound}. Since $s_n\leq\rho_{\max}$, the definition~\eqref{eq:oscillation} and the monotonicity of $E(\cdot;D)$ give $E(s_n;D)\geq E(\rho_{\max};D)\geq p$. In particular $u>0$, and
    \begin{equation}\label{eq:cp_u_lower}
        u\geq\frac{256\beta_n^2}{\tau^2},
        \qquad
        c_{\mathrm{P}}nu\geq2E(s_n;D)+\log(4/\delta)\geq2E(\rho_{\max};D)+\log(4/\delta).
    \end{equation}
    The second inequality implies $4e^{-c_{\mathrm{P}}nu}\leq\delta$.

    We first check near-optimality on $\mathcal{C}_n\cap\mathcal{T}_n$. Let $\phi\in\mathcal{S}_n^{\lambda_n}$ and choose a nearest point $\psi\in\mathcal{S}^\lambda$, which exists since $\mathcal{S}^\lambda$ is nonempty and closed. Entry gives $\|\phi-\psi\|\leq\rho_{\max}$ and
    \begin{equation*}
        \|\psi\|\leq\|\phi\|+\|\phi-\psi\|\leq D+\rho_{\max},
    \end{equation*}
    so that $\phi,\psi\in\ball{0}{D+\rho_{\max}}$. For fixed regularization, empirical optimality gives $\mathcal{J}_n^\lambda(\phi)-\mathcal{J}_n^\lambda(\psi)\leq0$. For vanishing regularization, empirical optimality together with~\eqref{eq:regularizer_lipschitz} gives
    \begin{equation*}
        \mathcal{J}_n^0(\phi)-\mathcal{J}_n^0(\psi)
        \leq\lambda_n\left(R(\psi)-R(\phi)\right)
        \leq\lambda_nL_R(D+\rho_{\max})\|\phi-\psi\|
        =\beta_n\|\phi-\psi\|.
    \end{equation*}
    In both regimes,
    \begin{equation}\label{eq:cp_near_opt}
        \mathcal{J}_n^\lambda(\phi)-\mathcal{J}_n^\lambda(\psi)\leq\beta_n\|\phi-\psi\|.
    \end{equation}

    \Cref{thm:peeling_general} requires $\sqrt u\leq\rho_{\max}/2$ in~\eqref{eq:peel_range}, so we distinguish two cases.

    \noindent\textit{Case 1: $u>\rho_{\max}^2/4$.} Apply \cref{lem:oscillation} at radius $\rho_{\max}\leq\rho_\star$, on the ball of radius $D$, at deviation level $\sqrt{c_{\mathrm{P}}nu}$. Outside an event of probability at most $2e^{-c_{\mathrm{P}}nu}\leq\delta/2$, the bound $E(\rho_{\max};D)\leq c_{\mathrm{P}}nu$ of~\eqref{eq:cp_u_lower}, together with $\rho_{\max}<2\sqrt u$ and $\sqrt{c_{\mathrm{P}}}\leq\tau/(16C_TL)$, gives
    \begin{equation*}
        \Omega_n(\rho_{\max};D)
        \leq\frac{C_TL\rho_{\max}}{\sqrt n}\left(\sqrt{E(\rho_{\max};D)}+\sqrt{c_{\mathrm{P}}nu}\right)
        \leq2C_TL\rho_{\max}\sqrt{c_{\mathrm{P}}u}
        \leq4C_TL\sqrt{c_{\mathrm{P}}}\,u
        \leq\frac{\tau}{4}u.
    \end{equation*}
    Since $\psi\in\mathcal{S}^\lambda$, we have $\mathcal{E}^\lambda(\phi)=\mathcal{J}^\lambda(\phi)-\mathcal{J}^\lambda(\psi)$. Write $\mathcal{J}^\lambda=\mathcal{J}_n^\lambda-\Delta_n$ at both points. The first difference is bounded by~\eqref{eq:cp_near_opt}. The second is bounded by the definition~\eqref{eq:osc_def} of $\Omega_n$, since $\phi\in T(\rho_{\max};D)$ and $\|\phi-\psi\|\leq\rho_{\max}$. With $\beta_n\leq\tau\sqrt u/16$ from~\eqref{eq:cp_u_lower} and $\rho_{\max}<2\sqrt u$, this gives
    \begin{equation*}
        \mathcal{E}^\lambda(\phi)
        =\mathcal{J}_n^\lambda(\phi)-\mathcal{J}_n^\lambda(\psi)-\left(\Delta_n(\phi)-\Delta_n(\psi)\right)
        \leq\beta_n\rho_{\max}+\Omega_n(\rho_{\max};D)
        \leq\frac{\tau}{8}u+\frac{\tau}{4}u
        \leq\frac{\tau}{2}u.
    \end{equation*}
    Taking the supremum over $\phi\in\mathcal{S}_n^{\lambda_n}$ and using item~\ref{it:sharp-entry}, \eqref{eq:cp_excess} holds on an event contained in $\mathcal{C}_n\cap\mathcal{T}_n$ with probability at least $1-\pi_n-2e^{-t_n(D)}-\delta/2$.
    On the same event, entry and $\rho_{\max}\leq r$ allow us to apply \cref{hyp:hessian}:
    \begin{equation*}
        \dist{\mathcal{S}_n^{\lambda_n}}{\mathcal{S}^\lambda}^2
        \leq\frac{2}{\tau}\sup_{\phi\in\mathcal{S}_n^{\lambda_n}}\mathcal{E}^\lambda(\phi)
        \leq u.
    \end{equation*}
    This proves~\eqref{eq:cp_half_bound} and~\eqref{eq:cp_excess} simultaneously in Case~1.

    \noindent\textit{Case 2: $u\leq\rho_{\max}^2/4$.} We apply \cref{thm:peeling_general} to $\mathcal{S}_n=\mathcal{S}_n^{\lambda_n}$, with radius $D$, localization event $\mathcal{A}_n=\mathcal{C}_n\cap\mathcal{T}_n$, failure bound $\eta_n=\min\{1,\pi_n+2e^{-t_n(D)}\}$, and bias constants $\beta_n$ and $\beta_n'=0$. Localization holds because $\mathcal{S}_n^{\lambda_n}\subseteq T(\rho_{\max};D)$ on this event, near-optimality is~\eqref{eq:cp_near_opt}, and item~\ref{it:sharp-entry} gives $\mathbb{P}[\mathcal{A}_n^c] \leq \eta_n$.

    Set $\rho=\sqrt u\leq\rho_{\max}/2$. Since $\log(4/\delta)>1$ and $1/c_{\mathrm{P}}\geq L^2/\tau^2$ by the definition of $c_{\mathrm{P}}$, \eqref{eq:cp_u_lower} gives
    \begin{equation*}
        u\geq\frac{1}{c_{\mathrm{P}}n}\geq\frac{L^2}{\tau^2n},
    \end{equation*}
    so that $2\rho\geq L/(\tau\sqrt n)\geq s_n$. By~\eqref{eq:cp_u_lower} and the monotonicity of $E(\cdot;D)$,
    \begin{equation*}
        u\geq\frac{256\beta_n^2}{\tau^2},
        \qquad
        c_{\mathrm{P}}nu\geq2E(s_n;D)+\log(4/\delta)
        \geq2E(2\rho;D)+\log(4/\delta).
    \end{equation*}
    These inequalities verify~\eqref{eq:peel_range}. Since $4e^{-c_{\mathrm{P}}nu}\leq\delta$ and $\rho^2=u$, \eqref{eq:peel_tail} gives~\eqref{eq:cp_half_bound} and~\eqref{eq:cp_excess} simultaneously, with probability at least $1-\eta_n-\delta\geq1-\pi_n-2e^{-t_n(D)}-\delta$.

    Both cases together prove item~\ref{it:sharp-bound}.

    \noindent\underline{Item~\ref{it:sharp-rates}: rates.} Fix $\delta\in(0,1)$ and take $D$ and $\lambda_n$ as in item~\ref{it:sharp-rates}. Then $D$ and all geometry and regularizer constants evaluated at this radius are independent of $n$. Moreover, $g_D^\lambda(\rho_{\max})>0$ and $\bar b_n(D,0)=\mathcal{O}(n^{-1/2})$, so~\eqref{eq:entry_exponent_half} gives $t_n(D)\to\infty$. Thus $2e^{-t_n(D)}\leq\delta$ and $\pi_n\leq3\delta$ for all sufficiently large $n$, and the bound in item~\ref{it:sharp-bound} holds with probability at least $1-5\delta$. Its regularization contribution is zero for fixed regularization and $\mathcal{O}(p/n)$ for vanishing regularization. For $n\geq L^2/(\tau^2\rho_{\max}^2)$, we have $s_n=L/(\tau\sqrt n)$ and, by~\eqref{eq:oscillation},
    \begin{equation*}
        2E(s_n;D)
        =2p+2d\log\left(1+\frac{\tau(D+\rho_\star)\sqrt n}{L}\right)+2\log C_\Sigma(D+\rho_\star),
    \end{equation*}
    so the statistical contribution is $\mathcal{O}((p+d\log n)/n)$. Thus $u_n(\delta)=\mathcal{O}((p+d\log n)/n)$, and~\eqref{eq:cp_half_bound} and~\eqref{eq:cp_excess} bound both quantities by this order. Since $\delta$ is arbitrary, this proves~\eqref{eq:cp_rates}.
\end{proof}

\begin{remark}[Sample size for entry]\label{rem:entry_sample_size}
    For vanishing regularization with $\lambda_n=a\sqrt{p/n}$, the definition~\eqref{eq:entry_exponent_half} shows that $2e^{-t_n(D)}\leq\delta$ as soon as
    \begin{equation}\label{eq:entry_sample_size}
        n\geq n(\delta)\coloneqq\left\lceil
        p\left(\frac{C_0LD}{g_D^\lambda(\rho_{\max})}\right)^2
        \left(1+\frac{aR^\star}{C_0LD}+\sqrt{\frac{\log(2/\delta)}{p}}\right)^2
        \right\rceil.
    \end{equation}
    For fixed regularization, the same bound holds with the term $aR^\star/(C_0LD)$ omitted. If $g_D^\lambda(\rho_{\max})=+\infty$, entry is automatic on the confinement event and one can take $n(\delta)=1$. The radius $D$, and hence the quantities in~\eqref{eq:entry_sample_size}, may themselves depend on $\delta$.

    A spurious local minimum in $\ball{0}{D}$, outside the tube, with risk close to $\mathcal{J}^{\lambda,\star}$, makes the gap $g_D^\lambda(\rho_{\max})$ small, reducing $t_n(D)$ and increasing $n(\delta)$.
    The local quadratic growth and minimizer-set entropy determine the fast rate, while the slow rate $n^{-1/2}$ of the preliminary excess risk bound determines how many samples this argument needs to reach that regime.
\end{remark}

The quantity $u_n(\delta)$ in~\eqref{eq:cp_half_bound}, which bounds the squared distance and, up to the factor $\tau/2$ in~\eqref{eq:cp_excess}, the excess risk, is the sum of two terms.
The first one is the regularization bias, which vanishes for fixed regularization. It is of order $\lambda_n^2$ for vanishing regularization.
The second one is the statistical error. It involves the entropy term $E$ of~\eqref{eq:oscillation} at the scale $s_n$, which equals $L/(\tau\sqrt n)$ for $n\geq L^2/(\tau^2\rho_{\max}^2)$. The statistical error is of order $(p+d\log n)/n$.
With $\lambda_n=a\sqrt{p/n}$, the bias is of order $p/n$, which does not exceed the order of the statistical error, and this gives~\eqref{eq:cp_rates}.
In the vanishing case, the excess risk in~\eqref{eq:cp_excess} is that of the unregularized target, $\mathcal{E}=\mathcal{J}^0-\mathcal{J}^{0,\star}$. \Cref{thm:confinement_half} bounds it by $\lambda_nR^\star+b_n(D,t)$, which is of order $\sqrt{p/n}$. Here, each empirical minimizer is compared with its nearest point of $\mathcal{S}^0$ rather than with $\phi_R$, so that the regularization only enters through $\beta_n=\lambda_nL_R(D+\rho_{\max})$ and the term $\lambda_nR^\star$ does not appear.

Since the empirical minimizers do not depend on $D$, the radius is only a device of the analysis. It allows us to handle an unbounded $\mathcal{S}^0$ in the vanishing case, since only the gap on the fixed ball $\ball{0}{D}$ is used.
For a fixed $\delta$, a radius larger than the one required does not improve the confinement, since $\pi_n$ does not depend on $D$, but it may increase the other terms of \cref{thm:sharp_rates}\ref{it:sharp-bound}. Moreover, the gap $g_D^\lambda(\rho_{\max})$ is nonincreasing in $D$ so that a larger $D$ might increase the sample size for entry \eqref{eq:entry_sample_size}.
The bias $\beta_n=\lambda_nL_R(D+\rho_{\max})$ is nondecreasing in $D$ when $L_R$ is taken as the smallest constant in~\eqref{eq:regularizer_lipschitz}. The statistical term involves $d\log(1+\tau(D+\rho_\star)\sqrt n/L)$ and $C_\Sigma(D+\rho_\star)$. If the latter is bounded by a nondecreasing function on the relevant radii, the smallest radius allowed gives the smallest resulting bound, which is why \cref{thm:sharp_rates}\ref{it:sharp-rates} takes $D=\max\{1,D_\lambda\}$ and $D=\bar D(a,\delta)$.

For a fixed regularization, the only assumption on $R$ is that of \cref{hyp:fun}. For vanishing regularization, $R$ must also grow polynomially (\cref{hyp:poly_reg}) and be locally Lipschitz~\eqref{eq:regularizer_lipschitz}. Both hold for $R(\phi)=(1+\|\phi\|^2)^{q/2}$ with $q>\frac12$ and $R(\phi)=\|\phi\|^q$ with $q\geq1$. For $\frac12<q<1$, however, $\|\phi\|^q$ satisfies \cref{hyp:poly_reg}\ref{hyp:poly_reg:growth} but is not Lipschitz at the origin.

For fixed regularization, $R\equiv0$ is even allowed when $\mathcal{M}$ is bounded. This covers localized empirical risk minimization, where the empirical minimizers are sought in a given bounded closed region $\mathcal{M}$, without regularization. Confinement then holds by construction for $D\geq\sup_{\phi\in\mathcal{M}}\|\phi\|$, and \cref{thm:sharp_rates} applies directly, in its fixed-regularization form, to the minimizers of $\mathcal{J}^0$ over $\mathcal{M}$.

\cref{thm:sharp_rates} also covers unregularized empirical risk minimization for uniformly coercive losses, i.e.\ when $\ell(x,\phi)\geq R_0(\phi)$ for all $x\in\mathbb{X}$ and $\phi\in\mathcal{M}$, with $R_0\geq0$ continuous and level-bounded. Writing $\ell=(\ell-R_0)+R_0$, the unregularized risks are the regularized risks with $\lambda=1$, loss $\ell-R_0\geq0$ and regularizer $R=R_0$, and \cref{hyp:lipschitz} is unchanged since it only involves centered quantities, in which the deterministic term $R_0$ cancels. \Cref{thm:sharp_rates} then applies directly to the minimizers of $\mathcal{J}^0$.

\section{Applications}\label{sec:applications}

By \cref{thm:sharp_rates}\ref{it:sharp-rates}, the rate depends on the geometry of the minimizer set $\mathcal{S}^\lambda$ only through the local entropy parameters $(d,C_\Sigma(\cdot),\rho_\star)$ of \cref{hyp:tube_entropy}, besides the growth constants $r$ and $\tau$ of \cref{hyp:hessian}. We compute these parameters for general, finite and Morse--Bott minimizer sets in \cref{ssec:applications_geometries}, and gather the resulting rates, for fixed and vanishing regularization, in \cref{ssec:applications_rates}.

\subsection{Three minimizer geometries}\label{ssec:applications_geometries}

General and finite minimizer sets require no assumption beyond those of \cref{thm:sharp_rates}. We also consider Morse--Bott functions, that is, functions with a nondegenerate Hessian in the directions \emph{normal} to the minimizer set (see~\cite{banyaga2004lectures} for a general reference and~\cite{rebjock2025fast} in optimization). This supplies both quadratic growth and entropy bounds.

\begin{assumption}[Morse--Bott nondegeneracy of the minimizer set]\label{hyp:morse_bott}
    $\mathcal{S}^\lambda = \bigcup_{i=1}^m \mathcal{M}_i$ is a finite union of disjoint nonempty connected $\mathcal{C}^1$ submanifolds of $\real^p$ without boundary, each a closed subset of $\real^p$ (possibly unbounded), of respective dimensions $d_i\in\{0,1,\ldots,p-1\}$. For $\phi\in\mathcal{M}_i$, we write $T_\phi\mathcal{M}_i$ for the tangent space of $\mathcal{M}_i$ at $\phi$ and $T_\phi^\perp\mathcal{M}_i\coloneqq(T_\phi\mathcal{M}_i)^\perp$ for its normal space. We assume that:
    \begin{enumerate}
        \item\label{hyp:mb:interior} \emph{(uniform interiority)} $\eta_{\partial}\coloneqq\inf_{\phi\in\mathcal{S}^\lambda}\dist{\phi}{\real^p\setminus\interior\mathcal{M}}>0$, so that every $\phi\in\mathcal{S}^\lambda$ is an \emph{unconstrained} minimizer and $\nabla\mathcal{J}^\lambda(\phi)=0$;
        \item\label{hyp:mb:hess} \emph{(Lipschitz Hessian)} there are $\eta_H>0$ and $G\geq0$ such that $\hessian{\mathcal{J}^\lambda}$ exists on the tube $\{\psi\in\interior\mathcal{M}:\dist{\psi}{\mathcal{S}^\lambda}<\eta_H\}$ and is $G$-Lipschitz continuous on it for the operator norm;
        \item\label{hyp:mb:growth} \emph{(normal growth)} there exists $\tau > 0$ such that, for every $i \in \{1,\ldots,m\}$ and every $\phi \in \mathcal{M}_i$,
    \begin{align}\label{eq:morse_bott}
        \forall v\in T_\phi^\perp\mathcal{M}_i, \qquad v^\top \hessian{\mathcal{J}^\lambda}(\phi)\, v \geq 2 \tau \|v\|^2 \,.
    \end{align}
    \end{enumerate}
\end{assumption}
Closedness ensures the existence of a nearest minimizer.
Since the components are $\mathcal{C}^1$ manifolds without boundary, the displacement from any nearest minimizer is normal to its component.
Second-order regularity is required of $\mathcal{J}^\lambda$ through \cref{hyp:morse_bott}\ref{hyp:mb:hess} and the local quadratic growth is a consequence of  \cref{hyp:morse_bott}\ref{hyp:mb:growth}. The assumption is illustrated in \cref{fig:morse_bott}.

\begin{figure}[htbp]
    \centering
    \definecolor{s100}{HTML}{CDE2FB}
\definecolor{s250}{HTML}{86B6EF}
\definecolor{s400}{HTML}{3987E5}
\definecolor{s550}{HTML}{1C5CAB}
\definecolor{s700}{HTML}{0D366B}
\definecolor{ink}{HTML}{1F1F1E}
\definecolor{inkmuted}{HTML}{6B6A66}
\definecolor{accent}{HTML}{C2410C}
\pgfplotsset{
  colormap={mbblue}{color(0)=(s100) color(1)=(s250) color(2)=(s400) color(3)=(s550)},
}
\tikzset{mb/lbl/.style={fill=white, fill opacity=0.85, text opacity=1, inner sep=1pt, rounded corners=1pt}}
\begin{tikzpicture}[font=\normalsize, baseline=(cap.base),
  declare function={ mbf(\r) = (\r*\r-1)^2/4; mbg(\r) = mbf(\r)/(1+mbf(\r)); }]
  \begin{axis}[
      name=surf, hide axis, view={0}{48},
      width=7.2cm, height=6.4cm,
      colormap name=mbblue,
      zmin=0, zmax=0.7, clip=false,
    ]
    \addplot3[surf, z buffer=sort, shader=interp, opacity=0.95, domain=0:2, y domain=-45:225, samples=26, samples y=60]
      ({x*cos(y)}, {x*sin(y)}, {mbg(x)});
    \addplot3[s700, very thick, domain=-45:225, samples=80, samples y=1] ({cos(x)}, {sin(x)}, 0);
    \addplot3[accent, very thick, domain=0:2, samples=40, samples y=1] ({x*cos(225)}, {x*sin(225)}, {mbg(x)});
    \addplot3[ink, semithick, dashed, domain=-0.8:0.8, samples=2, samples y=1] ({cos(225)-x*sin(225)}, {sin(225)+x*cos(225)}, 0);
    \addplot3[only marks, mark=*, mark size=1.5pt, accent] coordinates {({cos(225)},{sin(225)},0)};
    \node[accent, anchor=north, inner sep=2pt] at (axis cs:{cos(225)},{sin(225)},0) {$\phi$};
    \node[s700, mb/lbl] at (axis cs:0.95,0.95,0.03) {$\mathcal{M}_1$};
    \node[accent, anchor=west, font=\normalsize, mb/lbl, xshift=2pt] at (axis cs:{1.88*cos(225)},{1.88*sin(225)},{mbg(1.88)}) {$T^\perp_\phi\mathcal{M}_1$};
    \node[ink, anchor=west, font=\normalsize] at (axis cs:{cos(225)+0.8*0.7071},{sin(225)-0.8*0.7071},0) {$T_\phi\mathcal{M}_1$};
  \end{axis}
  \node[anchor=north] (cap) at ($(surf.south)+(0,-0.05)$) {(a) the risk $\mathcal{J}^\lambda$ near $\mathcal{M}_1$};
\end{tikzpicture}\hfill
\begin{tikzpicture}[font=\normalsize, line join=round, baseline=(cap.base), scale=0.9]
  \def\rad{0.55}
  \coordinate (m2) at (2.685,0);
  \path[fill=inkmuted!6, draw=inkmuted, thick]
    plot[smooth cycle, tension=0.8] coordinates
      {(-2.0,0.1) (-1.5,1.75) (0.3,2.05) (1.8,1.35) (3.35,0.75) (3.5,-0.8) (1.95,-1.7) (0.2,-2.4) (-1.6,-1.9)};
  \node[text=inkmuted] at (-1.55,-1.15) {$\mathcal{M}$};
  \fill[s100, even odd rule] (0,0) circle (1+\rad) (0,0) circle (1-\rad);
  \fill[s100] (m2) circle (\rad);
  \draw[s400, dashed] (0,0) circle (1+\rad) (0,0) circle (1-\rad) (m2) circle (\rad);
  \draw[s700, very thick] (0,0) circle (1);
  \fill[s700] (m2) circle (1.8pt);
  \node[s700, mb/lbl] at ($(135:1)+(0,0.25)$) {$\mathcal{M}_1$};
  \node[s700, anchor=north, mb/lbl, inner sep=0.6pt] at ($(m2)+(0,-0.075)$) {$\mathcal{M}_2$};
  \draw[ink, semithick, dashed] (-0.85,-1) -- (0.85,-1) node[right, font=\normalsize, mb/lbl] {$T_\phi\mathcal{M}_1$};
  \draw[accent, thick, ->, >=stealth] (0,-1) -- (0,-1.5) node[below, font=\normalsize] {$v\in T^\perp_\phi\mathcal{M}_1$};
  \fill[accent] (0,-1) circle (1.6pt);
  \node[accent, anchor=south] at (0,-1.03) {$\phi$};
  \fill[ink] (0,-1.35) circle (1.3pt) node[left=1pt] {$\psi$};
  \draw[s550, <->, >=stealth] (m2) -- ++(110:\rad) node[pos=0.5, anchor=20, inner sep=1.5pt, font=\normalsize] {$r$};
  \draw[ink, <->, >=stealth] (m2) -- (3.5586,0.4212) node[pos=0.6, above left=-1pt, font=\normalsize, mb/lbl] {$\eta_\partial$};
  \node[anchor=north] (cap) at (0.7,-2.5) {(b) nearest points and interiority};
\end{tikzpicture}
    \caption{\cref{hyp:morse_bott} in $\real^2$, for $\mathcal{S}^\lambda=\mathcal{M}_1\cup\mathcal{M}_2$ with $\mathcal{M}_1$ a circle ($d_1=1$) and $\mathcal{M}_2$ a point ($d_2=0$). (a)~Cutaway view of $\mathcal{J}^\lambda$ near $\mathcal{M}_1$: the risk is flat along the tangent space $T_\phi\mathcal{M}_1$ and grows quadratically along the normal space $T^\perp_\phi\mathcal{M}_1$ (in orange), as required by~\eqref{eq:morse_bott}. (b)~The dashed boundaries delimit a tube of radius $r$ on which quadratic growth holds (\cref{lem:morse_bott_growth}). The point $\psi$ has nearest minimizer $\phi$, and $\psi-\phi\in T^\perp_\phi\mathcal{M}_1$. The set $\mathcal{S}^\lambda$ stays at distance at least $\eta_\partial$ from the boundary of $\mathcal{M}$.}\label{fig:morse_bott}
\end{figure}

For every $A>0$, each component admits a finite constant $K_i(A)\geq1$ such that
\begin{equation}\label{eq:applications_mb_local_cover}
    N(\mathcal{M}_i\cap\ball{0}{A},\gamma)
    \leq K_i(A)\left(1+\frac{A}{\gamma}\right)^{d_i},\qquad \gamma>0,
\end{equation}
as proven in \cref{lem:mb_entropy}. Taking $d_i=0$ for every $i$ recovers a finite $\mathcal{S}^\lambda$.

Minimizer sets that are positive-dimensional manifolds are frequent in overparametrized models, as in the second-order analyses of Achour et al.~\cite{achour2024loss} for deep linear networks and the identifiability analysis of Bona-Pellissier et al.~\cite{bona2022local} for {ReLU} networks.

\begin{remark}[Optional uniform covering condition]\label{rem:mb_cover}
    For explicit control as the localization radius grows, one may additionally require a constant $C_{\mathrm{cov}}\geq1$ such that
    \begin{equation}\label{eq:applications_mb_cover}
        N(\mathcal{M}_i\cap\ball{0}{A},\gamma)
        \leq C_{\mathrm{cov}}(1+A/\gamma)^{d_i},
        \qquad A>0,\quad \gamma>0,\quad 1\leq i\leq m,
    \end{equation}
    that is,~\eqref{eq:applications_mb_local_cover} with $K_i\equiv C_{\mathrm{cov}}$. This stronger condition yields $C_\Sigma(D)=mC_{\mathrm{cov}}$ independently of $D$ (\cref{lem:mb_entropy}). In contrast,~\eqref{eq:applications_mb_local_cover} places no restriction on the growth of $K_i(A)$ with $A$. An unbounded smooth spiral curve, closed as a subset of $\real^p$, can have a length inside $\ball{0}{A}$ growing quadratically with $A$, so that a uniform linear growth bound fails, while its covering exponent on every fixed ball remains one. Such growth affects the local constants and the finite-sample bounds, but not the rate $(p+d_{\max}\log n)/n$, in which $D$ is fixed.
\end{remark}

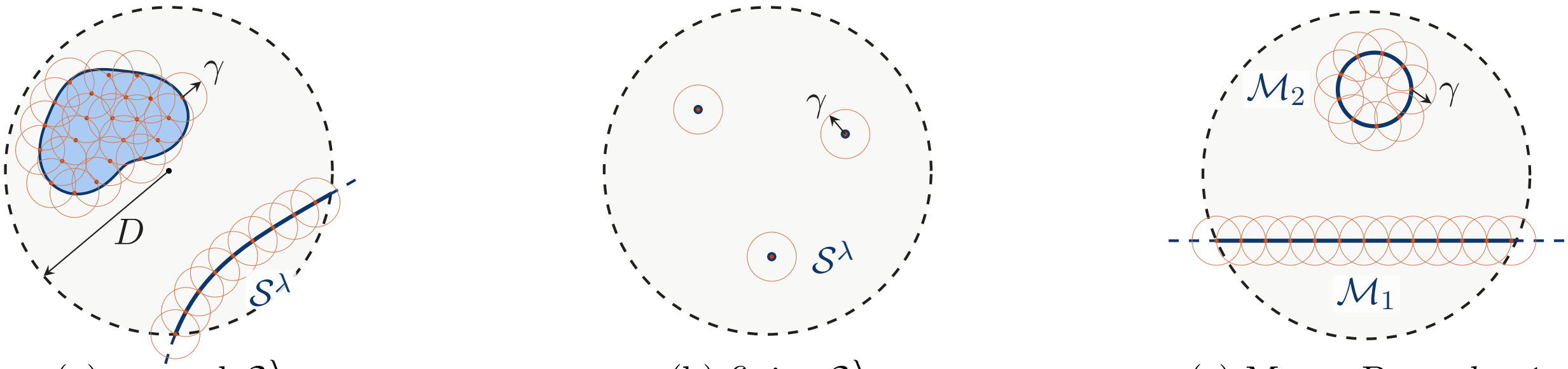
\begin{figure}[htbp]
    \centering
    \definecolor{s100}{HTML}{CDE2FB}
\definecolor{s250}{HTML}{86B6EF}
\definecolor{s400}{HTML}{3987E5}
\definecolor{s550}{HTML}{1C5CAB}
\definecolor{s700}{HTML}{0D366B}
\definecolor{ink}{HTML}{1F1F1E}
\definecolor{inkmuted}{HTML}{6B6A66}
\definecolor{accent}{HTML}{C2410C}
\tikzset{
  tc/ball/.style={draw=ink, thick, dashed, fill=inkmuted!5},
  tc/set/.style={draw=s700, very thick},
  tc/eps/.style={draw=accent!70, very thin},
  tc/ctr/.style={fill=accent},
  tc/lbl/.style={fill=white, fill opacity=0.85, text opacity=1, inner sep=1pt, rounded corners=1pt},
}
\def\R{2}\def\ep{0.3}\def\sc{0.85}%
\def\tcnet#1{\foreach \x/\y in {#1} {\draw[tc/eps] (\x,\y) circle (\ep); \fill[tc/ctr] (\x,\y) circle (0.65pt/\sc);}}%
\begin{tikzpicture}[scale=\sc, font=\normalsize, line join=round, baseline=(cap.base)]
  \path[tc/ball] (0,0) circle (\R);
  \def\curve{(-0.1,-2.6) .. controls (0.2,-1.2) and (0.9,-0.9) .. (2.3,-0.1)}
  \filldraw[fill=s250!70, draw=s700, thick] plot[smooth cycle] coordinates {(0.220,0.550) (0.235,0.636) (0.232,0.723) (0.211,0.808) (0.175,0.887) (0.125,0.958) (0.064,1.020) (-0.005,1.071) (-0.079,1.113) (-0.155,1.145) (-0.231,1.169) (-0.305,1.186) (-0.375,1.199) (-0.443,1.208) (-0.507,1.216) (-0.570,1.223) (-0.630,1.230) (-0.690,1.235) (-0.750,1.240) (-0.810,1.241) (-0.872,1.239) (-0.933,1.232) (-0.994,1.220) (-1.053,1.200) (-1.110,1.174) (-1.164,1.141) (-1.213,1.102) (-1.258,1.058) (-1.298,1.010) (-1.334,0.959) (-1.366,0.905) (-1.394,0.850) (-1.421,0.794) (-1.447,0.737) (-1.472,0.677) (-1.497,0.615) (-1.520,0.550) (-1.542,0.481) (-1.561,0.407) (-1.574,0.329) (-1.581,0.248) (-1.578,0.164) (-1.564,0.080) (-1.537,-0.001) (-1.497,-0.077) (-1.445,-0.145) (-1.381,-0.201) (-1.306,-0.244) (-1.225,-0.272) (-1.139,-0.284) (-1.052,-0.279) (-0.967,-0.260) (-0.887,-0.228) (-0.814,-0.187) (-0.750,-0.140) (-0.694,-0.090) (-0.646,-0.041) (-0.604,0.004) (-0.566,0.043) (-0.528,0.075) (-0.490,0.099) (-0.447,0.117) (-0.398,0.130) (-0.342,0.142) (-0.278,0.154) (-0.209,0.171) (-0.134,0.195) (-0.059,0.228) (0.015,0.271) (0.084,0.327) (0.143,0.393) (0.189,0.468)};
  \begin{scope}
    \clip (0,0) circle (\R);
    \draw[tc/set] \curve;
  \end{scope}
  \begin{scope}[even odd rule]
    \clip (-2.6,-2.7) rectangle (2.6,2.4) (0,0) circle (\R);
    \draw[s700, thick, dashed] \curve;
  \end{scope}
  \tcnet{0.079/-1.998, 0.207/-1.726, 0.369/-1.473, 0.564/-1.244, 0.785/-1.041, 1.025/-0.859, 1.275/-0.694, 1.532/-0.538, 1.793/-0.388, -1.440/-0.150, -1.155/-0.270, -0.885/-0.135, -1.305/0.120, -0.720/0.120, -1.575/0.255, -1.140/0.375, -0.555/0.375, -0.345/0.150, -0.135/0.375, -1.515/0.555, -1.005/0.645, -0.690/0.645, -0.390/0.630, 0.000/0.645, -1.395/0.840, -0.525/0.900, -0.225/0.885, 0.165/0.900, -1.215/1.080, -0.945/0.945, -0.735/1.170, -0.390/1.170}
  \draw[ink, ->, >=stealth] (0.165,0.900) -- ++(40:\ep) node[pos=1, above right=-2pt, inner sep=1pt, xshift=1.5pt] {$\gamma$};
  \fill (0,0) circle (1pt);
  \draw[ink, ->, >=stealth] (0,0) -- (-140:\R) node[pos=0.45, below right=-1pt, inner sep=1pt] {$D$};
  \node[text=s700, tc/lbl] at (1.25,-1.45) {$\mathcal{S}^\lambda$};
  \node[align=center, anchor=north] (cap) at (0,-\R-0.15) {(a) general $\mathcal{S}^\lambda$\\[1pt] $N \leq (1+2D/\gamma)^{p}$};
\end{tikzpicture}\hfill
\begin{tikzpicture}[scale=\sc, font=\normalsize, line join=round, baseline=(cap.base)]
  \path[tc/ball] (0,0) circle (\R);
  \foreach \cx/\cy in {-0.85/0.75, 0.95/0.45, 0.05/-1.05} {\fill[s700] (\cx,\cy) circle (1.6pt);}
  \tcnet{-0.85/0.75, 0.95/0.45, 0.05/-1.05}%
  \draw[ink, ->, >=stealth] (0.95,0.45) -- ++(130:\ep) node[pos=1, above left=-2pt, inner sep=1pt, xshift=-1.5pt] {$\gamma$};
  \node[text=s700, anchor=west] at (0.38,-1.05) {$\mathcal{S}^\lambda$};
  \node[align=center, anchor=north] (cap) at (0,-\R-0.15) {(b) finite $\mathcal{S}^\lambda$\\[1pt] $N \leq |\mathcal{S}^\lambda|$};
\end{tikzpicture}\hfill
\begin{tikzpicture}[scale=\sc, font=\normalsize, line join=round, baseline=(cap.base)]
  \path[tc/ball] (0,0) circle (\R);
  \begin{scope}
    \clip (0,0) circle (\R);
    \draw[tc/set] (-2.4189,-0.8) -- (2.4189,-0.8);
  \end{scope}
  \draw[tc/set] (0.1,1.05) circle (0.45);
  \begin{scope}[even odd rule]
    \clip (-2.6,-2.1) rectangle (2.6,2.4) (0,0) circle (\R);
    \draw[s700, thick, dashed] (-2.4189,-0.8) -- (2.4189,-0.8);
  \end{scope}
  \tcnet{-1.833/-0.800, -1.533/-0.800, -1.232/-0.800, -0.931/-0.800, -0.631/-0.800, -0.330/-0.800, -0.030/-0.800, 0.270/-0.800, 0.571/-0.800, 0.871/-0.800, 1.171/-0.800, 1.471/-0.800, 1.772/-0.800, 0.550/1.050, 0.450/1.333, 0.194/1.490, -0.104/1.451, -0.311/1.233, -0.335/0.934, -0.165/0.686, 0.124/0.601, 0.401/0.716}
  \draw[ink, ->, >=stealth] (0.550,1.050) -- ++(-35:\ep) node[pos=1, above right=-2pt, inner sep=1pt, xshift=3pt] {$\gamma$};
  \node[text=s700, tc/lbl] at (0,-1.45) {$\mathcal{M}_1$};
  \node[text=s700, tc/lbl] at (-1.1,1.05) {$\mathcal{M}_2$};
  \node[align=center, anchor=north] (cap) at (0,-\R-0.15) {(c) Morse--Bott, $d=1$\\[1pt] $N \leq C_\Sigma(D)\,(1+D/\gamma)^{d}$};
\end{tikzpicture}
    \caption{Coverings of the truncated minimizer set $\mathcal{S}^\lambda\cap\ball{0}{D}$ by $\gamma$-balls (in orange) with centers in this set, as in \cref{hyp:tube_entropy}, in $\real^2$. (a)~For a general $\mathcal{S}^\lambda$, which may have full-dimensional parts, the volumetric bound~\eqref{eq:applications_ball_covering} gives $d=p$. (b)~For a finite $\mathcal{S}^\lambda$, one ball per minimizer suffices at every scale, so that $d=0$. (c)~For a Morse--Bott minimizer set, here a line $\mathcal{M}_1$ and a circle $\mathcal{M}_2$, the number of balls along each component grows like $D/\gamma$, so that $d=d_{\max}=1$ (\cref{lem:mb_entropy}).}
    \label{fig:tube_covering}
\end{figure}

We now provide the coverings of \cref{hyp:tube_entropy} for our three situations of interest in the following lemma (see \cref{fig:tube_covering} for an illustration).

\begin{lemma}[Local entropy of three geometries]\label{lem:applications_entropy}
    Let \cref{hyp:fun,hyp:lipschitz} hold at $\lambda\geq0$ with $\mathcal{S}^\lambda\neq\emptyset$.
    \begin{enumerate}[(i)]
        \item\label{it:geom-general} \emph{(general set)} \Cref{hyp:tube_entropy} holds with $d=p$, $C_\Sigma(D)=2^p$ and any $\rho_\star>0$.
        \item\label{it:geom-finite} \emph{(finite set)} If $m\coloneqq|\mathcal{S}^\lambda|<\infty$, \cref{hyp:tube_entropy} holds with $d=0$, $C_\Sigma(D)=m$ and any $\rho_\star>0$.
        \item\label{it:geom-mb} \emph{(Morse--Bott set)} Under \cref{hyp:morse_bott}, \cref{hyp:hessian} holds with $r=\min\{3\tau/G,\eta_\partial/2,\eta_H/2\}$, where $3\tau/G=+\infty$ if $G=0$, and \cref{hyp:tube_entropy} holds with $d=d_{\max}\coloneqq\max_id_i$, $\rho_\star=r$ and $C_\Sigma(D)$ given by~\eqref{eq:mb_local_entropy_constant}.
    \end{enumerate}
\end{lemma}

\begin{proof}
    Let $D>0$ and $0<\gamma\leq\rho_\star$.
    \ref{it:geom-general} A maximal $\gamma$-separated subset of $\mathcal{S}^\lambda\cap\ball{0}{D}$ is a $\gamma$-net with centers in that set. A volumetric bound (see~\cite[Prop.~4.2.10]{Vershynin2026}) gives
    \begin{equation}\label{eq:applications_ball_covering}
        N(\mathcal{S}^\lambda\cap\ball{0}{D},\gamma)
        \leq\left(1+\frac{2D}{\gamma}\right)^p
        \leq2^p\left(1+\frac{D}{\gamma}\right)^p.
    \end{equation}
    \ref{it:geom-finite} The points of the truncated minimizer set form a net at every scale, so $ N(\mathcal{S}^\lambda\cap\ball{0}{D},\gamma)\leq m$.
    \ref{it:geom-mb} The quadratic growth follows from \cref{lem:morse_bott_growth}, and the entropy bound from \cref{lem:mb_entropy}.
\end{proof}

\subsection{Rates}\label{ssec:applications_rates}

\Cref{lem:applications_entropy} and \cref{thm:sharp_rates}\ref{it:sharp-rates} give the rates of \cref{tab:applications_rates}, with $\rho_\star=r$ in all three cases, so that $\rho_{\max}=r$. The rates are for a fixed problem. Their implicit constants may depend on the local geometry and the confidence level.

\begin{table}[htbp]
    \centering
    \caption{Minimizer-set entropy (\cref{lem:applications_entropy}) and rate of $\dist{\mathcal{S}_n^{\lambda_n}}{\mathcal{S}^\lambda}^2$ and of $\sup_{\phi\in\mathcal{S}_n^{\lambda_n}}\mathcal{E}^\lambda(\phi)$ (\cref{cor:applications_rates}), for fixed regularization $\lambda_n=\lambda>0$ and for vanishing regularization $\lambda_n=a\sqrt{p/n}$ alike. The $n$-independent entropy constant $\log C_\Sigma$ is displayed in the finite case only.}\label{tab:applications_rates}
\begin{tabularx}{\textwidth}{>{\hsize=1.1\hsize}X >{\hsize=0.9\hsize\centering\arraybackslash}X c c c}
    \toprule
    minimizer set $\mathcal{S}^\lambda$ & rate & $d$ & $C_\Sigma(D)$ & $\rho_\star$ \\
    \midrule
    general & $\displaystyle\frac{p\log(n)}{n}$ & $p$ & $2^p$ & $r$ \\
    \addlinespace
    finite, $m$ points & $\displaystyle\frac{p+\log m}{n}$ & $0$ & $m$ & $r$ \\
    \addlinespace
    Morse--Bott, $m$ components & $\displaystyle\frac{p+d_{\max}\log n}{n}$ & $d_{\max}$ & \eqref{eq:mb_local_entropy_constant} & $r$ \\
    \bottomrule
\end{tabularx}
\end{table}

\begin{corollary}[Rates for three geometries]\label{cor:applications_rates}
    Let \cref{hyp:fun,hyp:lipschitz} hold, and consider either fixed regularization $\lambda_n=\lambda>0$, or vanishing regularization $\lambda=0$, $\lambda_n=a\sqrt{p/n}$ with $a>0$, under \cref{hyp:poly_reg} and the Lipschitz condition~\eqref{eq:regularizer_lipschitz}. Suppose that, at the target $\lambda$, either \cref{hyp:hessian} holds (general set), or \cref{hyp:hessian} holds and $m=|\mathcal{S}^\lambda|<\infty$ (finite set), or \cref{hyp:morse_bott} holds (Morse--Bott set). Then $\dist{\mathcal{S}_n^{\lambda_n}}{\mathcal{S}^\lambda}^2$ and $\sup_{\phi\in\mathcal{S}_n^{\lambda_n}}\mathcal{E}^\lambda(\phi)$ are of the order given in \cref{tab:applications_rates} (in $\mathcal{O}_\mathbb{P}$). Moreover, for every $n\geq1$, $\delta\in(0,1)$ and every radius $D$ allowed in \cref{thm:sharp_rates}, the bounds~\eqref{eq:cp_half_bound} and~\eqref{eq:cp_excess} hold simultaneously with the constants of \cref{tab:applications_rates}, evaluating $C_\Sigma$ at $D+\rho_\star$, with probability at least $1-\pi_n-\delta-2e^{-t_n(D)}$.
\end{corollary}

\begin{proof}
    By \cref{lem:applications_entropy}, the assumptions of \cref{thm:sharp_rates} hold with the parameters of \cref{tab:applications_rates}, giving~\eqref{eq:cp_half_bound} and~\eqref{eq:cp_excess}. For each fixed confidence level, $D$ and $C_\Sigma(D+\rho_\star)$ are independent of $n$, so \cref{thm:sharp_rates}\ref{it:sharp-rates} gives the rate $(p+d\log n)/n$. In the finite case, the entropy contribution is $\log m$. In the Morse--Bott case, $\log C_\Sigma(D+\rho_\star)$ depends on the local constants $K_i$ of~\eqref{eq:applications_mb_local_cover}, which do not depend on $n$ and are absorbed in the $\mathcal{O}_{\mathbb{P}}$ notation. Under the optional condition~\eqref{eq:applications_mb_cover}, $\log C_\Sigma(D+\rho_\star)=\log m+\log C_{\mathrm{cov}}$ in~\eqref{eq:cp_half_bound}.
\end{proof}

For a finite minimizer set, \cref{cor:applications_rates} is a counterpart, for the distance between minimizer sets, of the classical $\sqrt n$-consistency of $M$-estimators under a nondegenerate Hessian~\cite[Chap.~5]{vandervaart1998asymptotic}.
For convex problems, the general-set rate $p\log(n)/n$ matches the sample-size estimate of~\cite[Cor.~5.20]{shapiro2009lectures} under quadratic growth on a sublevel set. There, convexity is needed to confine the empirical minimizers to a bounded sublevel set of the true risk.
Mei et al.~\cite[Thm.~2(b)]{Mei2018ERMNonconvex} prove a $p\log(n)/n$ rate for the squared distance between corresponding critical points of the empirical and true risks, when the latter has nondegenerate critical points on a bounded ball. They derive the uniform convergence of gradients and Hessians~\cite[Thm.~1]{Mei2018ERMNonconvex} from conditions on the distribution of the gradient and Hessian of the loss (subgaussian gradients, subexponential and Lipschitz Hessians). We need neither differentiability nor a bounded parameter set, and have no $\log n$ factor for finite minimizer sets, while~\cite{Mei2018ERMNonconvex} also matches local minima and saddle points. The term $p/n$ cannot be improved in general, as the following remark shows.

\begin{remark}[Attainment of the order $p/n$]\label{rem:rate_attained}
    Let $\lambda\geq0$, fix $p\geq1$, and set
\begin{align}\label{eq:lb_instance}
    \mathcal{M} \coloneqq \left\{\phi\in\real^p : \|\phi\|\leq\Theta\right\} \text{ with } \Theta \coloneqq 2\sqrt p, \qquad
    \ell(x,\phi) \coloneqq \tfrac12\|x-\phi\|^2, \qquad R \equiv 0 \,,
\end{align}
and let the data be $X_j = \vartheta + \xi_j$, where $\vartheta\in\real^p$ is a fixed vector with $\|\vartheta\|\leq\sqrt p/2$ and $\xi_1,\xi_2,\ldots$ are i.i.d.\ uniform on the discrete cube $\{-1,+1\}^p$.

Then, \cref{hyp:lipschitz,hyp:fun} are satisfied, $\mathcal{S}^\lambda=\{\vartheta\}$ is a singleton, hence finite, and \cref{hyp:hessian} holds with $\tau=1$ and every $r>0$. We take $r=\sqrt p/4$. The set $\mathcal{M}$ is bounded and $\mathcal{S}_n^\lambda = \{\bar X_n\}$ with $\bar X_n \coloneqq \frac1n\sum_{j=1}^n X_j$ and
    \begin{align}\label{eq:lb_exact}
        \mathbb{E}\left[ \dist{\mathcal{S}_n^{\lambda}}{\mathcal{S}^{\lambda}}^2 \right] = \frac{p}{n}
        \qquad\text{and}\qquad
        \mathbb{E}\left[ \mathcal{E}^\lambda(\bar X_n) \right] = \frac{p}{2n} ,
    \end{align}
    since $\mathcal{E}^\lambda(\phi)=\frac12\|\phi-\vartheta\|^2$ for $\phi\in\mathcal{M}$. Both match the claimed rate, and the Paley--Zygmund inequality shows that $\dist{\mathcal{S}_n^{\lambda}}{\mathcal{S}^{\lambda}}^2\geq\frac{p}{2n}$ with probability at least $\frac1{12}$, for all $n,p\geq1$.
\end{remark}

\appendix
\setcounter{figure}{0}
\counterwithin{equation}{section}
\renewcommand{\thefigure}{\Alph{section}.\arabic{figure}}
\renewcommand{\thetable}{\Alph{section}.\arabic{table}}
\renewcommand{\theHfigure}{app.\thefigure}
\renewcommand{\theHtable}{app.\thetable}

\counterwithin{lemma}{section}
\counterwithin{theorem}{section}
\counterwithin{corollary}{section}
\counterwithin{remark}{section}
\counterwithin{example}{section}
\counterwithin{definition}{section}

\renewcommand{\theHlemma}{app.\thesection.\arabic{lemma}}
\renewcommand{\theHtheorem}{app.\thesection.\arabic{theorem}}
\renewcommand{\theHcorollary}{app.\thesection.\arabic{corollary}}
\renewcommand{\theHremark}{app.\thesection.\arabic{remark}}
\renewcommand{\theHexample}{app.\thesection.\arabic{example}}
\renewcommand{\theHdefinition}{app.\thesection.\arabic{definition}}
\renewcommand{\theHsection}{app.\thesection}
\renewcommand{\theHsubsection}{app.\thesubsection}
\renewcommand{\theHequation}{app.\theequation}

\clearpage

\section{Probabilistic tools}\label{app:tech_lemmas}

This appendix gathers the concentration and chaining inequalities used throughout the paper.

\subsection{Subgaussian Hoeffding inequality}

The following lemma states the subgaussian Hoeffding inequality as used in the present work with empirical averages. In particular, the second part is useful for i.i.d.\ random variables.

\begin{lemma}[Subgaussian Hoeffding inequality, adapted from {\cite[Thm.~2.7.3]{Vershynin2026}}]\label{lem:hoeffding}
    Let $\sequence{X_j}{j=1}{n}$ be independent subgaussian random variables. Then, for every $t\geq 0$, we have
    \begin{align}
        \mathbb{P}\left[  \left| \frac{1}{n} \sum_{j=1}^n \left( X_j - \mathbb{E} X_j  \right)   \right| \geq t \right] \leq 2 \exp\left(- \frac{c n^2 t^2 }{\sum_{j=1}^n \| X_j - \mathbb{E} X_j\|^2_{\Psi_2}} \right)
    \end{align}
    where $c>0$ is an absolute constant. When the denominator vanishes, that is, when all the $X_j$ are almost surely constant, the right-hand side is read as $0$ for $t>0$ and as $2$ for $t=0$.

    Moreover, if the $\sequence{X_j}{j=1}{n}$ are $\sigma$-subgaussian and have the same mean, then
    \begin{align}
        \mathbb{P}\left[  \left| \frac{1}{n} \sum_{j=1}^n X_j - \mathbb{E}X_1  \right| \geq t \right] \leq 2 \exp\left(- \frac{c n t^2 }{\sigma^2} \right) \, .
    \end{align}
\end{lemma}

\subsection{Dudley's inequality for processes with continuous paths}

Dudley's inequality~\cite[Rem.~8.1.6]{Vershynin2026} is stated for a finite index set. The index sets of this paper are subsets of $\real^p$, in general infinite, over which the processes have continuous paths. The following lemma records once the standard approximation argument that covers this case. For a metric $d$ on $T$, $N_d(T,\gamma)$ denotes the smallest cardinality of a $\gamma$-net of $T$ with points in $T$, and $\mathrm{diam}_d(T)$ the $d$-diameter of $T$. For the Euclidean metric, we drop the subscript $d$.

\begin{lemma}[Dudley's inequality on a subset of $\real^p$]\label{lem:dudley}
    There is an absolute constant $C_D>0$ such that the following holds. Let $T\subseteq\real^p$ be nonempty, $d$ a metric on $T$, $K\geq0$, and $(Z_\phi)_{\phi\in T}$ a random process such that
    \begin{enumerate}[(i)]
        \item every realization of $\phi\mapsto Z_\phi$ is continuous on $T$ for the Euclidean topology;
        \item $\|Z_\phi-Z_\psi\|_{\Psi_2}\leq K\,d(\phi,\psi)$ for all $\phi,\psi\in T$.
    \end{enumerate}
    Then $\sup_{\phi,\psi\in T}|Z_\phi-Z_\psi|$ is a random variable and, for every $u\geq0$, with probability at least $1-2e^{-u^2}$,
    \begin{align}\label{eq:dudley_lemma}
        \sup_{\phi,\psi\in T}|Z_\phi-Z_\psi| \leq C_D K\left[\int_0^\infty\sqrt{\log N_d(T,\gamma)}\,\mathrm{d}\gamma+u\,\mathrm{diam}_d(T)\right] .
    \end{align}
\end{lemma}

\begin{proof}
    We may assume the right-hand side of~\eqref{eq:dudley_lemma} finite. Let $F\subseteq T$ be finite. If $\{t_i\}$ is a $\gamma/2$-net of $T$, picking one point of $F$ in each nonempty $\{\phi\in F: d(\phi,t_i)\leq\gamma/2\}$ gives a $\gamma$-net of $F$ with points in $F$, so $N_d(F,\gamma)\leq N_d(T,\gamma/2)$. Moreover, $\mathrm{diam}_d(F)\leq\mathrm{diam}_d(T)$. Dudley's inequality~\cite[Rem.~8.1.6]{Vershynin2026} on $F$, with absolute constant $C'$, and the change of variables $\gamma\mapsto2\gamma$ thus give, with probability at least $1-2e^{-u^2}$,
    \begin{align}
        \sup_{\phi,\psi\in F}|Z_\phi-Z_\psi| \leq C'K\left[2\int_0^\infty\sqrt{\log N_d(T,\gamma)}\,\mathrm{d}\gamma+u\,\mathrm{diam}_d(T)\right] \eqqcolon \bar r ,
    \end{align}
    with $\bar r$ independent of $F$. Now $T$, as a subset of $\real^p$, has a countable dense subset $\{t_1,t_2,\dots\}$. Set $F_k\coloneqq\{t_1,\dots,t_k\}$. By (i), every realization satisfies $\sup_{T}|Z_\phi-Z_\psi|=\sup_{k}\sup_{F_k}|Z_\phi-Z_\psi|$, a nondecreasing limit of random variables, hence a random variable. The events $\{\sup_{F_k}|Z_\phi-Z_\psi|>\bar r\}$ increase to $\{\sup_T|Z_\phi-Z_\psi|>\bar r\}$, so continuity of $\mathbb{P}$ from below gives $\mathbb{P}[\sup_T|Z_\phi-Z_\psi|>\bar r]\leq2e^{-u^2}$, which is~\eqref{eq:dudley_lemma} with $C_D\coloneqq2C'$.
\end{proof}

In our applications, $Z_\phi=\sqrt n\,(\mathcal{J}_n^\lambda-\mathcal{J}^\lambda)(\phi)=\sqrt n\,(\mathcal{J}_n^0-\mathcal{J}^0)(\phi)$, whose realizations are continuous on $\mathcal{M}$ under \cref{hyp:fun,hyp:lipschitz}. Indeed, $\mathcal{J}_n^0$ is continuous since $\ell(x,\cdot)$ is, and so is $\mathcal{J}^0$: if $\phi_k\to\phi$, then $U_k\coloneqq\ell(X_1,\phi_k)-\ell(X_1,\phi)\to0$ almost surely by \cref{hyp:fun}, whereas~\eqref{eq:def_L} gives $U_k-\mathbb{E}U_k\to0$ in probability, so that the deterministic sequence $\mathbb{E}U_k=\mathcal{J}^0(\phi_k)-\mathcal{J}^0(\phi)$ tends to zero. Thus (i) holds without a pathwise Lipschitz bound. When $T\subseteq\ball{t_0}{\varrho}$ for some $t_0\in\real^p$ and $\varrho\geq0$, a maximal $\gamma$-separated subset of $T$ is a $\gamma$-net of $T$ with points in $T$, and the balls of radius $\gamma/2$ centered at its points are disjoint and contained in $\ball{t_0}{\varrho+\gamma/2}$. Comparing volumes shows that every $\gamma$-separated subset of $T$ (in particular every maximal one) has at most $(1+2\varrho/\gamma)^p$ points, which gives the first bound below. If $T$ is bounded with Euclidean diameter at most $D'$, then $T\subseteq\ball{t}{D'}$ for every $t\in T$, which gives the second one:
\begin{align}\label{eq:volumetric}
    N(T,\gamma)\leq\left(1+\frac{2\varrho}{\gamma}\right)^p , \qquad N(T,\gamma)\leq\left(1+\frac{2D'}{\gamma}\right)^p \quad\text{for }\gamma>0, \qquad N(T,\gamma)=1\quad\text{for }\gamma\geq D' .
\end{align}

The chaining bound below only involves the diameter of the index set. We state it for an arbitrary deterministic set, since it is applied to the localizing balls of \cref{lemma:basin_convergence,thm:confinement_half}, to the small cells of the proofs of \cref{prop:confinement_half,lem:oscillation}, and in \cref{rem:confinement_sharp}.

\begin{lemma}[Chaining on a set of given diameter]\label{lem:chaining_diameter}
    Let \cref{hyp:fun,hyp:lipschitz} hold and let $\Delta_n\coloneqq\mathcal{J}_n^0-\mathcal{J}^0$. Let $T\subseteq\mathcal{M}$ be deterministic and nonempty, with $\diam{T}\leq D'<\infty$. Then $\sup_{\phi,\psi\in T}|\Delta_n(\phi)-\Delta_n(\psi)|$ is a random variable and, for every $u\geq0$,
    \begin{equation}\label{eq:chaining_diameter}
        \mathbb{P}\left[\sup_{\phi,\psi\in T}|\Delta_n(\phi)-\Delta_n(\psi)|>\frac{C_ZLD'}{\sqrt n}\left(\sqrt p+\sqrt u\right)\right]\leq2e^{-u},
    \end{equation}
    where $C_Z\coloneqq2C_DC_H$, with $C_D$ the absolute constant of \cref{lem:dudley} and $C_H$ that of the subgaussian norm of a sum~\cite[Prop.~2.7.1]{Vershynin2026}, see~\eqref{eq:Z_increments}.
\end{lemma}

\begin{proof}
    If $D'=0$, then $T$ is a single point and the supremum vanishes. Let $D'>0$ and $Z_\phi\coloneqq\sqrt n\,\Delta_n(\phi)$ for $\phi\in\mathcal{M}$. By~\cite[Prop.~2.7.1]{Vershynin2026} (subgaussian norm of a sum), there is an absolute constant $C_H>0$ such that $\|n^{-1/2}\sum_{j=1}^nW_j\|_{\Psi_2}\leq C_H\|W_1\|_{\Psi_2}$ for i.i.d.\ centered subgaussian $W_1,\dots,W_n$. With~\eqref{eq:def_L}, this gives
    \begin{align}\label{eq:Z_increments}
        \|Z_\phi-Z_\psi\|_{\Psi_2} \leq C_H L\|\phi-\psi\| \qquad \text{for all } \phi,\psi\in\mathcal{M} ,
    \end{align}
    that is, $Z$ has subgaussian increments in the sense of~\cite[Def.~8.1.1]{Vershynin2026}, and its realizations are continuous on $\mathcal{M}$, as shown after \cref{lem:dudley}. Since $T\subseteq\ball{t}{D'}$ for every $t\in T$,~\eqref{eq:volumetric} gives $N(T,\gamma)\leq(1+2D'/\gamma)^p$ for $\gamma>0$ and $N(T,\gamma)=1$ for $\gamma\geq D'$. By the change of variables $\gamma=D'y$, $1+2/y\leq3/y$ for $y\in(0,1]$, $\sqrt{a+b}\leq\sqrt a+\sqrt b$ and $\int_0^1\sqrt{\log(1/y)}\,\mathrm{d}y=\sqrt\pi/2$,
    \begin{equation*}
        \int_0^\infty\sqrt{\log N(T,\gamma)}\,\mathrm{d}\gamma\leq D'\sqrt p\int_0^1\sqrt{\log\left(1+\frac2y\right)}\,\mathrm{d}y\leq D'\sqrt p\left(\sqrt{\log 3}+\frac{\sqrt\pi}{2}\right)\leq2D'\sqrt p .
    \end{equation*}
    \Cref{lem:dudley} with the Euclidean metric, $K=C_HL$ and $\sqrt u$ in place of $u$ then shows that the supremum is a random variable and that, with probability at least $1-2e^{-u}$, $\sup_{\phi,\psi\in T}|Z_\phi-Z_\psi|\leq C_DC_HL(2D'\sqrt p+\sqrt u\,D')\leq C_ZLD'(\sqrt p+\sqrt u)$. Dividing by $\sqrt n$ gives~\eqref{eq:chaining_diameter}.
\end{proof}

\subsection{Local uniformity of the loss norms}

The increment condition transfers the reference-point integrability to every deterministic point used in the concentration arguments.

\begin{lemma}[Local uniformity of the loss norms]\label{lem:uniform_subgaussian}
    Let \cref{hyp:lipschitz} hold, and let $c_{\Psi}$ be the absolute constant of the embedding $\|X\|_{\Psi_1}\leq c_\Psi\|X\|_{\Psi_2}$ (\cref{sec:loss_risk}). Then, for every $\phi,\psi\in\mathcal{M}$,
    \begin{align}\label{eq:uniform_subgaussian}
        \nu_\phi\leq\nu_\psi+c_{\Psi}L\|\phi-\psi\| .
    \end{align}
    Thus $\nu_\phi$ is finite everywhere and bounded on bounded sets. If additionally $\sigma_{\phi}<\infty$ at some point $\phi\in\mathcal{M}$, then every $\sigma_\phi$ is finite and
    \begin{align}
        |\sigma_\phi-\sigma_\psi|\leq L\|\phi-\psi\|,
    \end{align}
    so that $\phi\mapsto\sigma_\phi$ is bounded on bounded subsets of $\mathcal{M}$.
\end{lemma}

\begin{proof}
    Write $Y_\phi=\ell(X_1,\phi)-\mathbb{E}[\ell(X_1,\phi)]$. The triangle inequality, the embedding $\|W\|_{\Psi_1}\leq c_{\Psi}\|W\|_{\Psi_2}$ of \cref{sec:loss_risk} and~\eqref{eq:def_L} give
    \begin{align*}
        \nu_\phi\leq\nu_\psi+\|Y_\phi-Y_\psi\|_{\Psi_1}
        \leq\nu_\psi+c_{\Psi}L\|\phi-\psi\|.
    \end{align*}
    Applying the triangle inequality directly in $\Psi_2$ gives $\sigma_\phi\leq\sigma_\psi+L\|\phi-\psi\|$ whenever $\sigma_\psi<\infty$. Use the reference point first, then interchange $\phi$ and $\psi$.
\end{proof}

\begin{lemma}[Concentration of a loss value]\label{lem:bernstein_loss}
    Under \cref{hyp:lipschitz}, there is an absolute constant $B>0$ such that, for every deterministic $\phi\in\mathcal{M}$, $u\geq0$ and $n\geq1$,
    \begin{align}\label{eq:bernstein_loss}
        \mathbb{P}\left[\left|\mathcal{J}_n^0(\phi)-\mathcal{J}^0(\phi)\right|>
        B\nu_\phi\left(\sqrt{\frac un}+\frac un\right)\right]\leq2e^{-u}.
    \end{align}
\end{lemma}

\begin{proof}
    Apply Bernstein's inequality for sums of independent centered subexponential variables~\cite[Sec.~2.9]{Vershynin2026} to $\ell(X_j,\phi)-\mathbb{E}[\ell(X_1,\phi)]$, whose $\Psi_1$-norm is $\nu_\phi<\infty$ by \cref{lem:uniform_subgaussian}. If $\nu_\phi=0$, the empirical average is deterministic and the claim is immediate.
\end{proof}

\section{Localization for fixed regularization}\label{app:proofs_regularized}

This appendix contains the localization results for $\lambda>0$ used in \cref{sec:regularized}: the proof of \cref{prop:determinist_ERM_geometry}, and the single-net alternative to \cref{lemma:basin_convergence} mentioned in \cref{rem:basin_chaining}.

\subsection{Concentration and localization for \texorpdfstring{$\lambda>0$}{lambda>0}}

\begin{lemma}[Bounded level sets]\label{lem:levelset_bound}
    Let \cref{hyp:fun} hold and let $\lambda>0$ and $\alpha\in\real$. Then the deterministic set $\mathcal{K}_{\alpha,\lambda}\coloneqq\lev{\leq\alpha}(C+\lambda R)$ is compact and contains both $\lev{\leq \alpha} \mathcal{J}_{n}^{\lambda}$ and $\lev{\leq \alpha} \mathcal{J}^{\lambda}$.
\end{lemma}

\begin{proof}
    Since $\ell\geq C$, both $\mathcal{J}_n^\lambda$ and $\mathcal{J}^\lambda$ are bounded below by $C+\lambda R$, so that their sublevel sets at level $\alpha$ are contained in $\mathcal{K}_{\alpha,\lambda}=\lev{\leq(\alpha-C)/\lambda}R$. This set is bounded by \cref{hyp:fun}, and closed since $R$ is lower semicontinuous and $\mathcal{M}$ is closed.
\end{proof}

Since $\mathcal{K}_{\alpha,\lambda}$ depends neither on the sample nor on $n$, neither do the compact set $\mathcal{K}$ of \cref{prop:determinist_ERM_geometry}, the radius $D_\lambda$ of~\eqref{eq:fixed_radius} and the constants of \cref{thm:set_convergence}.

\begin{lemma}[Concentration of the empirical Lipschitz constant]\label{lem:lipschitz_bound}
    Assume the Lipschitz condition of \cref{rem:increment_examples} and use the notation~\eqref{eq:lipschitz_notation}. Then, for $\delta\in(0,1)$, with probability at least $1-\delta$:
    \begin{align}\label{eq:lipschitz_bound_Mn}
        M_n &\leq M + C_1\sqrt{\frac{\log(2/\delta)}{n}} \\
    \intertext{and, as a consequence,}
        \lvert \mathcal{J}_{n}^{0}(\phi) - \mathcal{J}_{n}^{0}(\psi) \rvert &\leq \left( M + C_{1} \sqrt{\frac{\log(2 / \delta)}{n}} \right) \| \phi - \psi \| \qquad \text{ for any $\phi, \psi \in \mathcal{M}$}
    \end{align}
    where $C_1\coloneqq\sigma/\sqrt c\geq0$ and $c$ is the constant of \cref{lem:hoeffding}.
\end{lemma}

\begin{proof}
    Let $\phi, \psi \in \mathcal{M}$. By the Lipschitz condition of \cref{rem:increment_examples}:
    \begin{align}
        \lvert \mathcal{J}_n^{0}(\phi) - \mathcal{J}_n^{0}(\psi) \rvert
        &= \left\lvert \frac{1}{n} \sum_{j=1}^n \left( \ell(X_j,\phi) - \ell(X_j,\psi) \right) \right\rvert \\
        &\leq \frac{1}{n} \sum_{j=1}^{n} M_{X_j} \| \phi - \psi \| .\label{eq:liptosubG_fun}
    \end{align}

    Then, using~\eqref{eq:lipschitz_notation} and Hoeffding's inequality (\cref{lem:hoeffding}), we have that for any $t\geq 0$
    \begin{align}
         \mathbb{P}\left[  \left| \frac{1}{n} \sum_{j=1}^n M_{X_j} - M  \right| \geq t \right] \leq 2 \exp\left(- \frac{c n t^2 }{\sigma^2} \right)
    \end{align}
    with $c>0$ an absolute constant.
    Thus, for any $\delta\in(0,1)$
    \begin{align}
        \delta = 2 \exp\left(- \frac{c n t^2 }{\sigma^2} \right) \iff  \frac{c n t^2 }{\sigma^2} = \log(2/\delta)  \iff t = \sigma \sqrt{\frac{\log(2/\delta)}{c n}}.
    \end{align}

    If $\sigma=0$, then $M_n=M$ almost surely and the claim holds with $C_1=0$. Otherwise, setting $C_1 = \frac{\sigma}{\sqrt{c}}$, we have with probability at least $1 - \delta$ that
    \begin{align}
        \frac{1}{n} \sum_{j=1}^n M_{X_j} \leq M + C_1 \sqrt{\frac{\log(2/\delta)}{n}}
    \end{align}
    which, combined with~\eqref{eq:liptosubG_fun}, concludes the proof.
\end{proof}

\begin{lemma}[Upper bound on the empirical infimum]\label{lem:inf_bound}
    Let \cref{hyp:fun,hyp:lipschitz} hold and $\lambda>0$. Fix $\phi^{\lambda,\star}\in\mathcal{S}^\lambda$ and set $C_{\mathcal{J}}\coloneqq4B\nu_{\phi^{\lambda,\star}}$, with $B$ as in \cref{lem:bernstein_loss}. For $\delta\in(e^{-4n},1)$, with probability at least $1-\delta$,
    \begin{align}\label{eq:inf_bound}
        \mathcal{J}_n^{\lambda,\star}\leq\mathcal{J}^{\lambda,\star}+C_{\mathcal{J}}\sqrt{\frac{\log(2/\delta)}n} .
    \end{align}
\end{lemma}

\begin{proof}
    The set $\mathcal{S}^\lambda$ is nonempty by \cref{rem:lsc}. Apply \cref{lem:bernstein_loss} at $\phi^{\lambda,\star}$ with $u=\log(2/\delta)$. Since $u/n<4+\log2<9$, we have $\sqrt{u/n}+u/n\leq4\sqrt{u/n}$. The regularization is deterministic, so the same bound applies to $\mathcal{J}_n^\lambda(\phi^{\lambda,\star})-\mathcal{J}^\lambda(\phi^{\lambda,\star})$. Finally, $\mathcal{J}_n^{\lambda,\star}\leq\mathcal{J}_n^\lambda(\phi^{\lambda,\star})$.
\end{proof}

\subsection{\texorpdfstring{Proof of \cref{prop:determinist_ERM_geometry}}{Proof of Proposition 1}}

The following proposition summarizes the results of \cref{lem:inf_bound,lem:levelset_bound,lem:lipschitz_bound}.

\ermgeo*

\begin{proof}
    Apply \cref{lem:inf_bound} at level $\delta/2$ (which exceeds $e^{-4n}$). If the additional Lipschitz condition holds, also apply \cref{lem:lipschitz_bound} at level $\delta/2$ and intersect the events. In either case the resulting event $\mathcal{C}(\delta)$ has probability at least $1-\delta$. On this event,
    \begin{itemize}
        \item under the additional Lipschitz condition, $M_n \leq M + C_{1} \sqrt{\log(4/\delta) / n}$;
        \item $  \mathcal{J}_{n}^{\lambda,\star} \leq \mathcal{J}^{\lambda, \star} + C_{\mathcal{J}} \sqrt{\frac{\log(4/\delta)}{n}}$.
    \end{itemize}

    Since $\delta > e^{-2n}$ and $n\geq1$:
    \begin{align}
        \sqrt{\log(4/\delta)/n} \leq \sqrt{\log(4)/n + 2} \leq \sqrt{\log(4)+2} \leq \sqrt{4} = 2 \,,
    \end{align}
    which bounds the displayed deviations by twice their respective constants.

    Finally, set the \emph{deterministic} level $\alpha \coloneqq \mathcal{J}^{\lambda, \star} + 2C_{\mathcal{J}}$, so that $\alpha \geq \mathcal{J}_{n}^{\lambda,\star}$ on the above event. \cref{lem:levelset_bound} then gives $\lev{\leq \alpha} \mathcal{J}_{n}^{\lambda} \subset \mathcal{K}_{\alpha, \lambda}$ and $\lev{\leq \alpha} \mathcal{J}^{\lambda} \subset \mathcal{K}_{\alpha, \lambda}$ for the same deterministic compact set $\mathcal{K} \coloneqq \mathcal{K}_{\alpha,\lambda}$, which is nonempty because $\emptyset\neq\mathcal{S}^\lambda\subseteq\lev{\leq\alpha}\mathcal{J}^\lambda$ by \cref{rem:lsc} and $\alpha\geq\mathcal{J}^{\lambda,\star}$ (as $C_{\mathcal{J}}\geq0$). This proves the sublevel-set inclusions.

    The statement for approximate minimizers holds similarly with $\alpha_\varepsilon = \mathcal{J}^{\lambda, \star} + 2C_{\mathcal{J}} + \varepsilon \geq  \mathcal{J}_{n}^{\lambda,\star} + \varepsilon$, and $\mathcal{K}^{(\varepsilon)}$ may be taken nondecreasing in $\varepsilon$ since $\alpha_\varepsilon$ is.
\end{proof}

\subsection{\texorpdfstring{A more direct alternative to \cref{lemma:basin_convergence} without chaining}{A more direct alternative to Lemma 1 without chaining}}
\label{apx:no_chaining}

Throughout this subsection, we additionally assume the Lipschitz condition of \cref{rem:increment_examples} and $\sigma_{\phi}<\infty$ at some point $\phi\in\mathcal{M}$. The Lipschitz condition is specific to the single-net argument. The subgaussian loss values only simplify it (Bernstein's inequality, \cref{lem:bernstein_loss}, would give a bound of the same form for $t\leq\sup_{\phi\in\mathcal{K}}\nu_\phi$). Here $\mathcal{K}$ is the compact set of \cref{prop:determinist_ERM_geometry} and we assume, without loss of generality, that
\begin{align}\label{eq:nondegenerate_K}
    \diam{\mathcal{K}}>0 \qquad\text{and}\qquad \sigma_{\mathcal{K}} \coloneqq \sup_{\phi\in\mathcal{K}}\sigma_\phi>0 \,.
\end{align}
Indeed, if $\mathcal{K}$ were a single point, then $\mathcal{S}_n^\lambda=\mathcal{S}^\lambda$, and if $\sigma_{\mathcal{K}}=0$, then $\ell(X_1,\phi)=\mathbb{E}[\ell(X_1,\phi)]$ almost surely at each $\phi\in\mathcal{K}$ leading again to $\mathcal{S}_n^\lambda=\mathcal{S}^\lambda$ (by taking a dense subset and using continuity). In either case, $\mathcal{S}_n^\lambda=\mathcal{S}^\lambda$ almost surely on the event $\mathcal{C}(\delta/2)$ of \cref{prop:determinist_ERM_geometry}, so that the probability in~\eqref{eq:basin_convergence_net} is at most $\delta/2$, which gives the claimed results.

\begin{lemma}[Convergence to basin with a single net]\label{lemma:basin_convergence_net}
    Suppose \cref{hyp:lipschitz,hyp:fun} and the additional hypotheses of this subsection hold, let $\lambda>0$ and let $n\geq1$. For any $t\geq 0$, $\gamma \in (0,\gamma_{\max}]$ and $\delta \in \left(e^{-n}, 1\right)$
    \begin{align}\label{eq:basin_convergence_net}
        \mathbb{P} \left[ \sup_{\phi_{n}^{\lambda, \star} \in \mathcal{S}^{\lambda}_{n}} \mathcal{J}^{\lambda}(\phi_{n}^{\lambda, \star}) > \mathcal{J}^{\lambda, \star} + 2 \gamma \left( 2M + C_{1} \sqrt{\frac{\log(8/\delta)}{n}} \right) + 2t \right] \leq \frac{\delta}{2} + 2 {\left( \frac{C_{2}\sqrt{p}}{\gamma} \right)}^{p} e^{-C_{3}nt^2}
    \end{align}
    where $C_{1}\geq0$ and $C_{2}, C_{3} > 0$ are constants depending only on the problem data, and $\gamma_{\max} \coloneqq \diam{\mathcal{K}}\sqrt{p}$. Namely, $C_1 = \sigma/\sqrt c$, $C_2 = 2\diam{\mathcal{K}}$ and $C_3 = c/\sigma_{\mathcal{K}}^2$, with $c$ the absolute constant of \cref{lem:hoeffding} and $\mathcal{K}$, $\sigma_{\mathcal{K}}$ as in \cref{prop:determinist_ERM_geometry} and~\eqref{eq:nondegenerate_K}.
\end{lemma}

Note that the supremum appearing on the left-hand side of~\eqref{eq:basin_convergence_net} is a random variable, by the argument after \cref{lemma:basin_convergence}.

\begin{proof}
    Let $\delta \in \left( e^{-n}, 1 \right)$. The first step of the proof is to show that the minimizers of both $\mathcal{J}^\lambda$ and $\mathcal{J}_n^\lambda$ belong to a deterministic compact set with high probability and that their Lipschitz constants are close enough. This part of the proof is mainly based on classical subgaussian concentration. Then, using a covering of the above-mentioned compact set and once again subgaussian concentration, we can obtain concentration over the points of the covering. Finally, relying on geometric properties, we obtain the result.

    \noindent\underline{Step 1:}
    Let us denote the event on which \cref{prop:determinist_ERM_geometry} holds with probability $1 - \delta/2$ by $\mathcal{B}_0$ (applying it at level $\delta/2$ is possible since $\delta/2>e^{-2n}$ whenever $\delta>e^{-n}$ and $n\geq1$). On this event, \cref{prop:determinist_ERM_geometry} gives us that there are constants $C_1 \geq 0$ and $\alpha\in\real$ and a deterministic compact nonempty set $\mathcal{K}$ such that
\begin{align}
    & M_n \leq M + C_{1} \sqrt{\log(8/\delta) / n} \leq M + 2C_{1},\label{eq:concentreM}\\
    & \mathcal{S}_{n}^{\lambda} \subset \lev{\leq \alpha} \mathcal{J}_{n}^{\lambda} \subset \mathcal{K} \text{ and } \mathcal{S}^{\lambda} \subset \lev{\leq \alpha} \mathcal{J}^{\lambda} \subset \mathcal{K}
\end{align}
where $\mathcal{S}^\lambda$ is nonempty (see \cref{rem:lsc}). The set $\mathcal{S}_n^\lambda$ is also nonempty, since $\mathcal{J}_n^\lambda$ is lower semicontinuous with bounded sublevel sets (see \cref{lem:levelset_bound}).

    \noindent\underline{Step 2:}
     Let us denote by $N \left( \mathcal{K}, \gamma \right)$ the covering number at scale $\gamma$ of the deterministic compact nonempty set $\mathcal{K}$ from Step~1. This means that there exists $\sequence{\psi_k}{k=1}{N \left( \mathcal{K}, \gamma \right)}$ in $\mathcal{K}$ such that
\begin{align}
\bigcup_{k = 1}^{N \left( \mathcal{K}, \gamma \right)} \ball{\psi_k}{\gamma} \supset \mathcal{K} \qquad \text{ with } \qquad N \left( \mathcal{K}, \gamma \right) \leq {\left(1+\frac{\diam{\mathcal{K}} \sqrt{p}}{\gamma} \right)}^p \leq {\left(\frac{C_2 \sqrt{p}}{\gamma} \right)}^p \,,
\end{align}
where $C_2 \coloneqq 2\diam{\mathcal{K}}$. The first inequality follows by cutting a cube of side $\diam{\mathcal{K}}$ containing $\mathcal{K}$ into cubes of side $\gamma/\sqrt p$, and picking one point of $\mathcal{K}$ in each cube that meets $\mathcal{K}$. The last inequality uses $\gamma \leq \gamma_{\max} \coloneqq \diam{\mathcal{K}}\sqrt{p}$.

Since $\mathcal{K}$ is deterministic, the net may be chosen deterministically. The points $\psi_1,\ldots,\psi_{N(\mathcal{K},\gamma)}$ are then \emph{deterministic}, and a pointwise concentration inequality may be applied at each of them.

    Since the regularization term cancels in the difference,
    \begin{equation*}
        \mathcal{J}^{\lambda}_{n}(\psi_k) - \mathcal{J}^{\lambda}(\psi_k) = \frac1n\sum_{j=1}^n\left(\ell(X_j,\psi_k)-\mathbb{E}[\ell(X_1,\psi_k)]\right),
    \end{equation*}
    and $\sigma_{\psi_k}<+\infty$ by \cref{lem:uniform_subgaussian}, Hoeffding's inequality (\cref{lem:hoeffding}) gives us that
        \begin{align}
        \forall k \in \left\{1, \dots, N \left( \mathcal{K}, \gamma \right)\right\}, \ \forall t \geq 0 : \quad \mathbb{P} \left[ \lvert \mathcal{J}^{\lambda}(\psi_k) - \mathcal{J}^{\lambda}_{n}(\psi_k) \rvert < t \right] \geq 1 - 2e^{- a_{k} n t^2}
    \end{align}
    where $a_{k} \coloneqq c/\sigma^2_{\psi_{k}} \in(0, +\infty]$, with $c$ the absolute constant of \cref{lem:hoeffding}.

    Hence, by a union bound over the $N(\mathcal{K},\gamma)$ net points, we have that for all $t\geq0$,
       \begin{align}
       \mathbb{P} \left[ \max_{k} \lvert \mathcal{J}^{\lambda}(\psi_k) - \mathcal{J}^{\lambda}_{n}(\psi_k) \rvert < t \right] \geq 1 - 2 {\left(\frac{C_{2} \sqrt{p}}{\gamma} \right)}^p e^{- C_{3} n t^2},
    \end{align}
    with $C_{2} = 2\diam{\mathcal{K}}$ and $C_{3} \coloneqq c/\sigma_{\mathcal{K}}^2 \in (0,+\infty)$, where $\sigma_{\mathcal{K}} = \sup_{\phi\in\mathcal{K}}\sigma_\phi$ is finite by \cref{lem:uniform_subgaussian} and positive by~\eqref{eq:nondegenerate_K}. All the net points belong to $\mathcal{K}$, so $\min_k a_k = c/\max_k\sigma^2_{\psi_k} \geq C_3>0$.

    \noindent\underline{Conclusion:}
    Fix $t\geq 0$.
    Let us define the event $\mathcal{B}_1\subseteq\mathcal{B}_0$ on which, in addition to \cref{prop:determinist_ERM_geometry} holding with probability $1-\delta/2$, we have $\max_{k} \lvert \mathcal{J}^{\lambda}(\psi_k) - \mathcal{J}^{\lambda}_{n}(\psi_k) \rvert < t $ and work on it for the rest of the proof. The probability of this event is at least $1-\delta/2- 2 {\left(\frac{C_{2} \sqrt{p}}{\gamma} \right)}^p e^{- C_{3} n t^2}$.

    Fix any $\phi^{\lambda,\star} \in \mathcal{S}^{\lambda}$. Since $\mathcal{S}^{\lambda} \subset \mathcal{K} \subset \bigcup_k \ball{\psi_k}{\gamma}$ by \cref{prop:determinist_ERM_geometry}\ref{prop:determinist_ERM_geometry:min}, there is an index $l$ with $\| \psi_l - \phi^{\lambda,\star} \| \leq \gamma$. Similarly, given $\phi_{n}^{\lambda,\star} \in \mathcal{S}^{\lambda}_{n} \subset \mathcal{K}$, there is $k_{n} \in \left\{1, \dots, N \left( \mathcal{K}, \gamma \right) \right\}$ with $\phi_{n}^{\lambda,\star} \in \ball{\psi_{k_{n}}}{\gamma}$. Writing $\Delta_n\coloneqq\mathcal{J}_n^\lambda-\mathcal{J}^\lambda=\mathcal{J}_n^0-\mathcal{J}^0$, which is $(M+M_n)$-Lipschitz since the regularization cancels, and using the optimality of $\phi_{n}^{\lambda,\star}$ for $\mathcal{J}_{n}^{\lambda}$, we have
    \begin{alignat*}{3}
        &&\quad \mathcal{J}^{\lambda}(\phi_{n}^{\lambda,\star}) - \mathcal{J}^{\lambda,\star} &= \mathcal{J}_{n}^{\lambda}(\phi_{n}^{\lambda,\star}) - \mathcal{J}_{n}^{\lambda}(\phi^{\lambda,\star}) + \Delta_n(\phi^{\lambda,\star}) - \Delta_n(\phi_{n}^{\lambda,\star}) \\
        &\text{(Optimality of $\phi_{n}^{\lambda,\star}$ for $\mathcal{J}_{n}^{\lambda}$) } && \leq \Delta_n(\phi^{\lambda,\star}) - \Delta_n(\phi_{n}^{\lambda,\star}) \\
        &\text{(Lipschitz continuity of $\Delta_n$) } && \leq \Delta_n(\psi_l) - \Delta_n(\psi_{k_n}) + 2\gamma(M+M_n) \\
        &\text{(Concentration at $\psi_l$ and $\psi_{k_n}$) } && \leq 2\gamma(M+M_n) + 2t \,.
    \end{alignat*}

    Finally, using~\eqref{eq:concentreM}, we obtain that
    \begin{align}
        \mathcal{J}^{\lambda}(\phi_{n}^{\lambda,\star}) \leq \mathcal{J}^{\lambda, \star} + 2 \gamma \left( 2M + C_{1} \sqrt{\frac{\log(8/\delta)}{n}} \right) + 2t
    \end{align}
    for every $\phi_{n}^{\lambda,\star} \in \mathcal{S}_n^\lambda$, which directly leads to the claimed result.
\end{proof}

\section{Confinement and peeling}\label{app:proofs_peeling}

This appendix contains the admissible radius of \cref{lem:Dbar} and the one-sided deviation inequalities, both used in the proof of \cref{prop:confinement_half}, the proof of the oscillation bound of \cref{lem:oscillation}, a counterexample to confinement at $q=\frac12$, and the proof of \cref{thm:confinement_half}.

\subsection{An admissible radius}

\begin{lemma}[An admissible radius]\label{lem:Dbar}
    Let \cref{hyp:fun,hyp:lipschitz} and \cref{hyp:poly_reg} hold and fix $a>0$. There is a constant $C_a\geq D_0$, depending only on $a$ and the problem constants, and neither on $n$ nor on $\delta$, such that, for every $\delta\in(0,1)$, every $D\geq\bar D(a,\delta)$ as in~\eqref{eq:Dbar} is admissible in the sense of~\eqref{eq:admissible_radius}.
\end{lemma}
\begin{proof}
     We must find $C_a$, depending only on $a$ and the fixed problem parameters, such that every $D\geq\bar D(a,\delta)$ satisfies
    \begin{enumerate}[(iii)]
        \item\label{it:Dbar-base} $D\geq D_0$,
    \end{enumerate}
    and, when $m_\star>0$, the two conditions of~\eqref{eq:admissible_radius}
    \begin{enumerate}[(iii)]
        \setcounter{enumi}{1}
        \item\label{it:Dbar-ref} $\zeta_0(D)\geq\log\frac2\delta$,
        \item\label{it:Dbar-shells} $\min\left\{\zeta_1(s_k),\zeta_2(s_k)\right\}\geq\log(1+4s_k)+\frac1p\left(\log\frac2\delta+(k+1)\log2\right)$ for every $k\geq0$, with $s_k=2^kD$.
    \end{enumerate}

    \noindent\underline{Definition of $C_a$.} If $m_\star=0$, set $C_a\coloneqq D_0$. If $m_\star>0$, set
    \begin{equation*}
        A\coloneqq\nu_{\phi_R}+3c_\Psi L,\qquad
        \Gamma\coloneqq e+\frac{A}{m_\star},\qquad
        V\coloneqq\frac{32}{a^2c_R^2}\left(m_\star(6m_\star+10A)+8C_0^2L^2\right),
    \end{equation*}
    and define
    \begin{equation}\label{eq:Dbar_Ca}
        C_a\coloneqq\max\left\{D_0,\ \Gamma,\ e^{2/\alpha_q},\ \left(\frac{16B\nu_{\phi_R}}{ac_R}\right)^{1/q},\ \left(\frac{8V(\alpha_q+8)}{\alpha_q^2}\right)^{2/\alpha_q}\right\}.
    \end{equation}
    Write $\Lambda_a\coloneqq\log C_a+\frac{2}{\alpha_q}$. The elementary inequality $x+2\leq4e^{x/4}$ for $x\geq0$, applied with $x=\alpha_q\log C_a$, gives $\Lambda_a\leq\frac{4}{\alpha_q}\,C_a^{\alpha_q/4}$. Since $C_a\geq\Gamma\geq e$, we have $1\leq C_a^{\alpha_q/4}$, so that $1+2\Lambda_a\leq\frac{\alpha_q+8}{\alpha_q}C_a^{\alpha_q/4}$. This gives the first inequality below, and the last term in the maximum~\eqref{eq:Dbar_Ca} gives the second.
    \begin{equation}\label{eq:Dbar_Lambda}
        2V\Lambda_a(1+2\Lambda_a)
        \leq\frac{8V(\alpha_q+8)}{\alpha_q^2}\,C_a^{\alpha_q/2}
        \leq C_a^{\alpha_q}.
    \end{equation}
    Each term of~\eqref{eq:Dbar_Ca} depends only on $a$ and the fixed problem parameters, and not on $n$, $\delta$, or $p$ explicitly. It remains to check \ref{it:Dbar-base}--\ref{it:Dbar-shells}.

    \noindent\underline{Condition~\ref{it:Dbar-base}.} Set $u\coloneqq t_\delta\log t_\delta$ and let $D\geq\bar D(a,\delta)=C_au^{1/\alpha_q}$. Since $t_\delta>e$, we have $u\geq t_\delta\geq1$, hence $D\geq C_a\geq D_0$. This settles the case $m_\star=0$, and we assume $m_\star>0$ from now on.

    \noindent\underline{Condition~\ref{it:Dbar-ref}.} If $\nu_{\phi_R}=0$, then $\zeta_0=+\infty$. Otherwise, since $\alpha_q\leq q$, $D^q\geq C_a^qu^{q/\alpha_q}\geq C_a^qu\geq C_a^qt_\delta$, and $C_a^q\geq16B\nu_{\phi_R}/(ac_R)$ by~\eqref{eq:Dbar_Ca}. Hence $x\coloneqq h(D)/(8B\nu_{\phi_R})=ac_RD^q/(16B\nu_{\phi_R})\geq t_\delta\geq1$, so that $\zeta_0(D)=\min\{x^2,x\}=x\geq t_\delta\geq\log(2/\delta)$.

    \noindent\underline{Condition~\ref{it:Dbar-shells}.} Let $k\geq0$ and $s\coloneqq s_k=2^kD\geq D\geq C_a\geq\Gamma\geq e$, so that $1\leq\log(\Gamma s)\leq2\log s$.
    \begin{itemize}
        \item \emph{Right-hand side.} Since $1+4s\leq5s$, $(k+1)\log2=\log(2s/D)\leq\log(2s)$ and $p\geq1$, the right-hand side of~\ref{it:Dbar-shells} is at most
        \begin{equation*}
            \log(5s)+\log\frac2\delta+\log(2s)=t_\delta+2\log s.
        \end{equation*}
        \item \emph{Left-hand side.} Since $s\geq1$, $\bar\nu(s)\leq As$ and $\log(e+As/m_\star)\leq\log(\Gamma s)$, so that $\Upsilon(m_\star,\bar\nu(s))\leq(6m_\star^2+10m_\star A)s\log(\Gamma s)$. As $s\log(\Gamma s)\geq1$, $s\geq1$ and $\alpha_q\leq2q-1$,~\eqref{eq:one_sided_exponents} gives
        \begin{equation*}
            \min\{\zeta_1(s),\zeta_2(s)\}
            =\frac{h(s)^2}{8\max\{8C_0^2L^2,\Upsilon(m_\star,\bar\nu(s))\}}
            \geq\frac{s^{2q-1}}{V\log(\Gamma s)}
            \geq\frac{s^{\alpha_q}}{2V\log s}.
        \end{equation*}
    \end{itemize}
    It therefore suffices to check $g(s)\geq2V$, where
    \begin{equation*}
        g(y)\coloneqq\frac{y^{\alpha_q}}{\log y\,(t_\delta+2\log y)}.
    \end{equation*}
    For $y>1$, we have $\log g(y)=\alpha_q\log y-\log\log y-\log(t_\delta+2\log y)$, so that
    \begin{equation*}
        \frac{yg'(y)}{g(y)}=\alpha_q-\frac{1}{\log y}-\frac{2}{t_\delta+2\log y}\geq\alpha_q-\frac{2}{\log y},
    \end{equation*}
    which is nonnegative for $y\geq e^{2/\alpha_q}$. Hence $g$ is nondecreasing on $[e^{2/\alpha_q},\infty)$. Thus it is enough to check the bound at $s_\star\coloneqq\bar D(a,\delta)=C_au^{1/\alpha_q}\geq e^{2/\alpha_q}$. Since $1\leq\log t_\delta\leq t_\delta$ and $\log\log t_\delta\leq\log t_\delta$,
    \begin{equation*}
        \log s_\star\leq\Lambda_a\log t_\delta,
        \qquad
        t_\delta+2\log s_\star\leq(1+2\Lambda_a)t_\delta.
    \end{equation*}
    Together with $s_\star^{\alpha_q}=C_a^{\alpha_q}t_\delta\log t_\delta$ and~\eqref{eq:Dbar_Lambda}, this gives
    \begin{equation*}
        g(s)\geq g(s_\star)\geq\frac{C_a^{\alpha_q}}{\Lambda_a(1+2\Lambda_a)}\geq2V.
    \end{equation*}
    This proves~\ref{it:Dbar-shells}.
\end{proof}

\subsection{One-sided deviations}\label{ssec:lower_tail}

For $m>0$ and $K\geq0$ set
\begin{equation}\label{eq:vproxy}
    \Upsilon(m,K)\coloneqq6m^2+10\,m\,K\log\left(e+\frac Km\right),
\end{equation}
and $\Upsilon(0,K)\coloneqq0$.
The second-moment proxy $\Upsilon$ is nondecreasing in $K$. Moreover, $\Upsilon(m,K)/m^2=6+10(K/m)\log(e+K/m)$ is nonincreasing in $m>0$, since $z\mapsto z\log(e+z)$ is nondecreasing on $[0,\infty)$.

The next result bounds the lower tail of averages of nonnegative variables, using Maurer's inequality~\cite[Thm.~2.1]{maurer2003bound}.
\begin{lemma}[Lower tail of a nonnegative variable]\label{lem:lower_tail}
    Let $Z\geq0$ be integrable with $m\coloneqq\mathbb{E}Z$, and assume that $\|Z-m\|_{\Psi_1}\leq K$. Then the following hold.
    \begin{enumerate}[(i)]
        \item\label{it:second_moment} If $m>0$, then $\mathbb{E}Z^2 \leq \Upsilon(m,K)$.
        \item\label{it:maurer} If $Z_1,\dots,Z_n$ are independent copies of $Z$ and $\bar Z_n\coloneqq\frac1n\sum_{j=1}^nZ_j$, then for every $t\geq0$,
        \begin{equation}\label{eq:lower_tail}
            \mathbb{P}\left[m-\bar Z_n\geq t\right]\leq\exp\left(-\frac{n\,t^2}{2\,\mathbb{E}Z^2}\right)\leq\exp\left(-\frac{n\,t^2}{2\,\Upsilon(m,K)}\right),
        \end{equation}
        with the convention that, when the denominator vanishes, the right-hand sides are read as $0$ for $t>0$ and as $1$ for $t=0$.
    \end{enumerate}
\end{lemma}

\begin{proof}
    If $m=0$, then $Z=0$ almost surely and both claims are trivial. If $K=0$, then $Z=m$ almost surely, so $\mathbb{E}Z^2=m^2\leq \Upsilon(m,0)$ and~\ref{it:maurer} follows as below. Assume $m>0$ and $K>0$. Markov's inequality applied to $\exp(|Z-m|/K)$ gives $\mathbb{P}[Z-m\geq s]\leq2e^{-s/K}$ for $s\geq0$.

    \ref{it:second_moment} Set $T\coloneqq K\log(e+K/m)$, so that $\Upsilon(m,K)=6m^2+10mT$. Write $\mathbb{E}Z^2=\int_0^\infty2y\,\mathbb{P}[Z>y]\,\mathrm dy$ and split at $y^\ast\coloneqq m+T$. On $[0,y^\ast]$, since $Z\geq0$, Markov's inequality gives $\mathbb{P}[Z>y]\leq m/y$, so that
    \begin{equation*}
        \int_0^{y^\ast}2y\,\mathbb{P}[Z>y]\,\mathrm dy\leq2my^\ast=2m(m+T).
    \end{equation*}
    On $[y^\ast,\infty)$, substitute $y=m+T+w$ and use the upper tail:
    \begin{equation*}
        \int_{y^\ast}^\infty2y\,\mathbb{P}[Z>y]\,\mathrm dy
        \leq4e^{-T/K}\int_0^\infty(m+T+w)\,e^{-w/K}\,\mathrm dw
        =4K\,e^{-T/K}\,(m+T+K).
    \end{equation*}
    By the choice of $T$, $e^{-T/K}=(e+K/m)^{-1}\leq m/K$, so this term is at most $4m(m+T+K)$. Adding the two pieces gives $\mathbb{E}Z^2\leq6m^2+6mT+4mK$, and $K\leq T$ (as $\log(e+\cdot)\geq1$) gives the bound $\Upsilon(m,K)$.

    \ref{it:maurer} Maurer's inequality~\cite[Thm.~2.1]{maurer2003bound} states that, for independent $W_1,\dots,W_n\geq0$ with $\mathbb{E}W_j^2<\infty$ and $S\coloneqq\sum_{j=1}^nW_j$, we have $\mathbb{P}[\mathbb{E}S-S\geq u]\leq\exp\left(-u^2/\left(2\sum_{j=1}^n\mathbb{E}W_j^2\right)\right)$ for every $u>0$. Applied to $W_j=Z_j$ with $u=nt$, it gives the first bound for $t>0$. The case $t=0$ is trivial. The second bound follows from~\ref{it:second_moment}.
\end{proof}

We now bound the lower tail of $\Delta_n = \mathcal{J}^0_n - \mathcal{J}^0$. The bound is uniform in the mean: it only involves the optimal value, so that it applies to points with arbitrarily large population risk.

\begin{lemma}[Downward deviation below the optimal value]\label{lem:downward_relative}
    Let \cref{hyp:fun,hyp:lipschitz} hold and assume $m_\star\coloneqq\mathcal{J}^{0,\star}-C>0$. Recall that $\mathcal{E}=\mathcal{J}^0-\mathcal{J}^{0,\star}$ is the excess risk. For every deterministic $\psi\in\mathcal{M}$, $K\geq\nu_\psi$ and $h>0$,
    \begin{equation}\label{eq:downward_relative}
        \mathbb{P}\left[-\Delta_n(\psi)\geq \mathcal{E}(\psi)+\frac h2\right]\leq\exp\left(-\frac{n\,h^2}{8\,\Upsilon(m_\star,K)}\right),
    \end{equation}
    and the left-hand side vanishes if $h>2m_\star$.
\end{lemma}

\begin{proof}
    Since $-\Delta_n(\psi)-\mathcal{E}(\psi)=\mathcal{J}^{0,\star}-\mathcal{J}_n^0(\psi)$, the event in~\eqref{eq:downward_relative} is $\{\mathcal{J}_n^0(\psi)-C\leq m_\star-h/2\}$. If $h>2m_\star$, it is empty since $\mathcal{J}_n^0\geq C$. Let $0<h\leq2m_\star$ and $m_\psi\coloneqq\mathcal{J}^0(\psi)-C=m_\star+\mathcal{E}(\psi)\geq m_\star$. The event is $\{-\Delta_n(\psi)\geq t\}$ with $t\coloneqq \mathcal{E}(\psi)+h/2=m_\psi-m_\star+h/2$. Moreover $t-hm_\psi/(2m_\star)=(m_\psi-m_\star)(1-h/(2m_\star))\geq0$. Apply \cref{lem:lower_tail} to $Z=\ell(X_1,\psi)-C\geq0$, for which $\mathbb{E}Z=m_\psi$, $m_\psi-\bar Z_n=-\Delta_n(\psi)$ and $\|Z-m_\psi\|_{\Psi_1}=\nu_\psi<\infty$ by \cref{lem:uniform_subgaussian}. It bounds the probability by $\exp(-nt^2/(2\Upsilon(m_\psi,\nu_\psi)))$. The monotonicity of $\Upsilon$ in $K$ and that of $\Upsilon(m,K)/m^2$ in $m$ then give
    \begin{equation*}
        \frac{n\,t^2}{2\,\Upsilon(m_\psi,\nu_\psi)}
        \geq\frac{n\,h^2m_\psi^2}{8\,m_\star^2\,\Upsilon(m_\psi,K)}
        \geq\frac{n\,h^2}{8\,\Upsilon(m_\star,K)} .
    \end{equation*}
\end{proof}

\subsection{\texorpdfstring{Proof of \cref{lem:oscillation}}{Proof of Lemma 3}}

\tubeosc*

\begin{proof}
    Recall that $\Delta_n=\mathcal{J}_n^0-\mathcal{J}^0$, so \cref{lem:chaining_diameter} applies. Since $\Delta_n$ has continuous paths (see the discussion after \cref{lem:dudley}) and the pairs $(\phi,\psi)$ in~\eqref{eq:osc_def} form a subset of $\real^{2p}$, $\Omega_n(\rho;D)$ is the supremum over a countable dense set of pairs, hence a random variable. If $T(\rho;D)$ is empty, the claim is trivial. Otherwise, set $A=\mathcal{S}^\lambda\cap\ball{0}{D+\rho_\star}$ and let $\{a_1,\ldots,a_N\}\subseteq A$ be a deterministic $\rho$-net of $A$ of minimal size $N=N(A,\rho)$. By \cref{hyp:tube_entropy}, applied with radius $D+\rho_\star$ and scale $\rho\leq\rho_\star$,
    \begin{equation*}
        N\leq C_\Sigma(D+\rho_\star)\left(1+\frac{D+\rho_\star}{\rho}\right)^d.
    \end{equation*}
    Every $\phi\in T(\rho;D)$ has a nearest minimizer $\bar\phi\in\mathcal{S}^\lambda$, since this set is closed. Moreover, $\|\bar\phi\|\leq D+\rho\leq D+\rho_\star$, so $\bar\phi\in A$ and $\|\phi-a_j\|\leq2\rho$ for some $j$. If also $\psi\in\mathcal{M}$ and $\|\phi-\psi\|\leq\rho$, then both points belong to $T_j\coloneqq\mathcal{M}\cap\ball{a_j}{3\rho}$. Thus
    \begin{equation*}
        \Omega_n(\rho;D)\leq\max_{1\leq j\leq N}
        \sup_{\phi,\psi\in T_j}|\Delta_n(\phi)-\Delta_n(\psi)|.
    \end{equation*}
    Each cell contains its center $a_j$ and has diameter at most $6\rho$. Applying \cref{lem:chaining_diameter} to each of them with deviation parameter $v=u^2+\log N$ and taking a union bound gives, with probability at least $1-2e^{-u^2}$,
    \begin{equation*}
        \Omega_n(\rho;D)\leq\frac{6C_ZL\rho}{\sqrt n}
        \left(\sqrt p+\sqrt{u^2+\log N}\right).
    \end{equation*}
    Since $E(\rho;D)\geq p$ and $\log N\leq E(\rho;D)$, the right-hand side is at most
    \begin{equation*}
        \frac{6C_ZL\rho}{\sqrt n}\left(2\sqrt{E(\rho;D)}+u\right)
        \leq\frac{12C_ZL\rho}{\sqrt n}\left(\sqrt{E(\rho;D)}+u\right).
    \end{equation*}
    This proves the claim with $C_T\coloneqq12C_Z$.
\end{proof}

\subsection{Failure of confinement at \texorpdfstring{$q=1/2$}{q=1/2}}
\label{rem:confinement_sharp}

    For $q\leq\frac12$, the penalty can only dominate the fluctuations as in the proof of \cref{prop:confinement_half} if the regularization parameter is of a larger order than in~\eqref{eq:def_lambdan}. We expect, without proof, that an order $n^{-q}$, multiplied by a factor growing logarithmically in $n$, still confines the empirical minimizers in a ball of radius independent of $n$. The price is a regularization bias of order $n^{-2q}$, up to $\log$ factors, in \cref{thm:sharp_rates}. When $q<\frac12$, this bias would dominate the statistical error. We do not pursue this case.

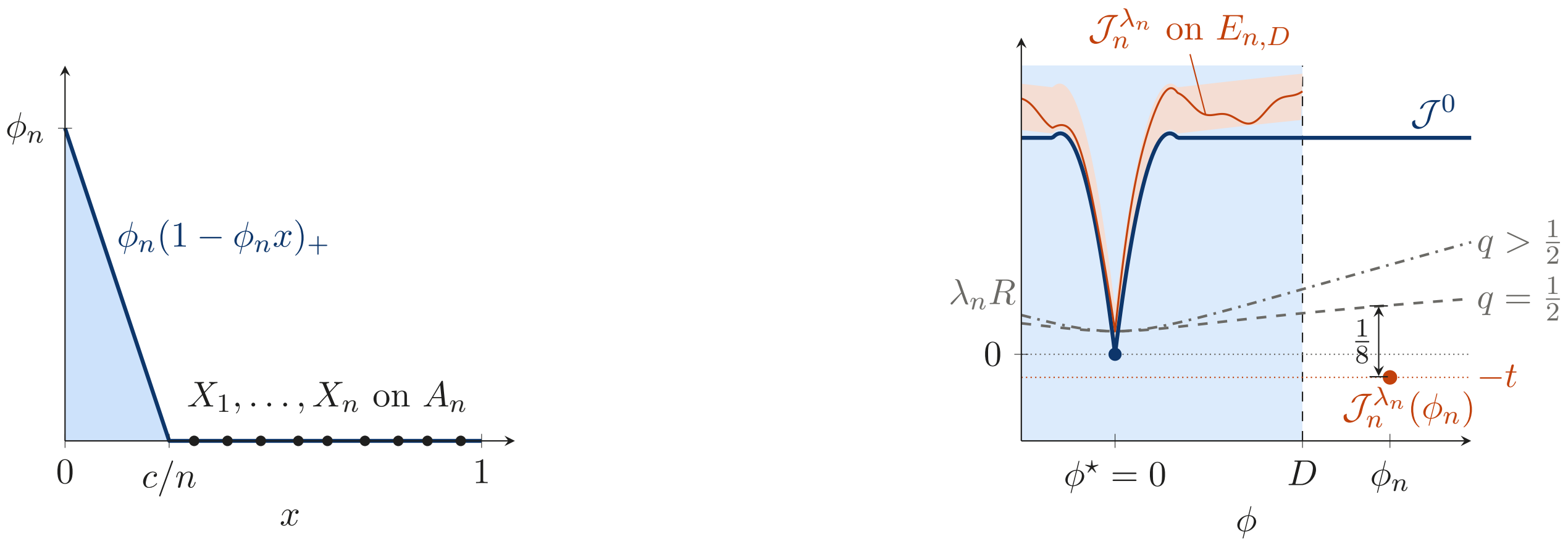
\begin{figure}[htbp]
        \centering
        \definecolor{s100}{HTML}{CDE2FB}
\definecolor{s250}{HTML}{86B6EF}
\definecolor{s400}{HTML}{3987E5}
\definecolor{s550}{HTML}{1C5CAB}
\definecolor{s700}{HTML}{0D366B}
\definecolor{ink}{HTML}{1F1F1E}
\definecolor{inkmuted}{HTML}{6B6A66}
\definecolor{accent}{HTML}{C2410C}
\tikzset{ct/lbl/.style={fill=white, fill opacity=0.85, text opacity=1, inner sep=1pt, rounded corners=1pt}}
\begin{tikzpicture}[font=\normalsize, line join=round, baseline=(cap.base)]
  \def\pn{4}
  \begin{axis}[
      name=ax, width=6.4cm, height=5.6cm,
      xmin=0, xmax=1.08, ymin=0, ymax=4.8,
      xtick={0,0.25,1}, xticklabels={$0$,$c/n$,$1$},
      ytick={4}, yticklabels={$\phi_n$},
      xlabel={$x$},
      axis lines=left, axis line style={ink}, tick style={ink},
      tick label style={font=\normalsize, text=ink}, label style={font=\normalsize, text=ink},
      xlabel style={yshift=0.12cm},
      clip=false, axis on top,
    ]
    \fill[s100] (axis cs:0,0) -- (axis cs:0,\pn) -- (axis cs:1/\pn,0) -- cycle;
    \draw[s700, very thick] (axis cs:0,\pn) -- (axis cs:1/\pn,0) -- (axis cs:1,0);
    \node[s700, ct/lbl, anchor=west] at (axis cs:0.115,2.6) {$\phi_n(1-\phi_nx)_+$};
    \pgfplotsinvokeforeach{0.31,0.39,0.47,0.56,0.63,0.72,0.8,0.87,0.95}{
      \fill[ink] (axis cs:#1,0) circle (1.6pt);}
    \node[ink, ct/lbl, anchor=south] at (axis cs:0.63,0.3) {$X_1,\dots,X_n$ on $A_n$};
  \end{axis}
  \node[anchor=north] (cap) at ($(ax.south)+(0,-1.1)$) {(a) the sample misses the hinge};
\end{tikzpicture}\hfill
\begin{tikzpicture}[font=\normalsize, line join=round, baseline=(cap.base),
  declare function={
    ctJ(\x)  = (abs(\x)<1) ? 0.875*abs(\x) - 0.5*\x*\x : 0.375;
    ctP(\x)  = 0.04*(1+\x*\x)^0.25;
    ctQ(\x)  = 0.04*(1+\x*\x)^0.45;
    ctW(\x)  = 0.03*sin(deg(2.3*\x)) + 0.008*sin(deg(7.9*\x));
    ctF(\x)  = ctJ(\x) + ctP(\x);
    ctBx(\t) = (\t<=1) ? -1.5+4.5*\t : 3-4.5*(\t-1);
    ctBy(\t) = (\t<=1) ? ctF(ctBx(\t))+0.04 : ctF(ctBx(\t))-0.04;
  }]
  \def\D{3}
  \def\pn{4.4}
  \begin{axis}[
      name=ax, width=6.4cm, height=5.6cm,
      xmin=-1.5, xmax=5.7, ymin=-0.15, ymax=0.5,
      xtick={0,\D,\pn}, xticklabels={$\phi^\star=0$,$D$,$\phi_n$},
      ytick={0}, yticklabels={$0$},
      xlabel={$\phi$},
      axis lines=left, axis line style={ink}, tick style={ink},
      y axis line style={shorten >=-0.3cm},
      tick label style={font=\normalsize, text=ink}, label style={font=\normalsize, text=ink},
      xlabel style={yshift=0.12cm},
      clip=false, axis on top,
    ]
    \fill[s100!70] (axis cs:-1.5,-0.15) rectangle (axis cs:\D,0.5);
    \draw[ink, dashed] (axis cs:\D,-0.15) -- (axis cs:\D,0.5);
    \addplot[draw=none, fill=accent!18, domain=0:2, samples=401, variable=\t] ({ctBx(\t)},{ctBy(\t)}) -- cycle;
    \draw[inkmuted, densely dotted] (axis cs:-1.5,0) -- (axis cs:5.7,0);
    \addplot[inkmuted, thick, dashed, domain=-1.5:5.7, samples=80] {ctP(x)};
    \addplot[inkmuted, thick, dash dot, domain=-1.5:5.7, samples=80] {ctQ(x)};
    \node[inkmuted, anchor=south east, inner sep=1.5pt] at (axis cs:-1.5,{ctQ(-1.5)}) {$\lambda_nR$};
    \node[inkmuted, anchor=west, inner sep=1.5pt] at (axis cs:5.7,{ctP(5.7)}) {$q=\tfrac12$};
    \node[inkmuted, anchor=west, inner sep=1.5pt] at (axis cs:5.7,{ctQ(5.7)}) {$q>\tfrac12$};
    \addplot[s700, very thick, domain=-1.5:5.7, samples=241] {ctJ(x)};
    \fill[s700] (axis cs:0,0) circle (2pt);
    \node[s700, ct/lbl, anchor=south] at (axis cs:5.1,0.385) {$\mathcal{J}^0$};
    \draw[accent, densely dotted] (axis cs:-1.5,-0.04) -- (axis cs:5.7,-0.04)
      node[pos=1, anchor=west, inner sep=1.5pt] {$-t$};
    \addplot[accent, semithick, domain=-1.5:\D, samples=301] {ctF(x) + ctW(x)};
    \node[accent, ct/lbl, anchor=south] (jn) at (axis cs:1.2,0.52) {$\mathcal{J}_n^{\lambda_n}$ on $E_{n,D}$};
    \draw[accent, thin] (jn.south) -- (axis cs:1.45,{ctF(1.45)+ctW(1.45)});
    \fill[accent] (axis cs:\pn,{-0.125+ctP(\pn)}) circle (2.2pt);
    \node[accent, inner sep=1pt, anchor=north] at (axis cs:\pn+0.3,-0.05) {$\mathcal{J}_n^{\lambda_n}(\phi_n)$};
    \draw[ink, thin, |<->|, >=stealth] (axis cs:\pn-0.18,{-0.125+ctP(\pn)}) -- (axis cs:\pn-0.18,{ctP(\pn)})
      node[midway, left, inner sep=1.5pt] {$\tfrac18$};
  \end{axis}
  \node[anchor=north] (cap) at ($(ax.south)+(0,-1.1)$) {(b) a distant competitor};
\end{tikzpicture}
        \caption{An illustration of the example in \cref{rem:confinement_sharp}.
        (a)~At $\phi_n=n/c$, the term $\phi_n(1-\phi_nx)_+$ is supported on $[0,c/n]$. On $A_n$, no $X_j$ falls in this interval, so that its empirical average vanishes.
        (b)~On $E_{n,D}$, the penalized empirical risk $\mathcal{J}_n^{\lambda_n}$ (orange, $q=1/2$) deviates by at most $t$ from $\mathcal{J}^0+\lambda_nR>0$ on $[-D,D]$ (shaded band), so that it stays above $-t$. On $A_n$, $\mathcal{J}_n^{\lambda_n}(\phi_n)$ is $\frac18$ below the penalty $\lambda_nR$ (gray). For $q=1/2$ (dashed), it is therefore at most $-t$, whereas for $q>1/2$ (dash-dotted) the penalty grows without bound. The horizontal positions are schematic, since $\phi_n=n/c$ grows linearly with $n$.}
        \label{fig:confinement_threshold}
    \end{figure}

        We construct a counterexample to confinement at $q=\frac{1}{2}$ and $\lambda_n=a n^{-\frac{1}{2}}$, illustrated in \cref{fig:confinement_threshold}. Let $\mathbb{X}=[0,1]$, $\mathcal{M}=\real$, and let $\{ X_j \}_{j=1}^n$ be independent and uniformly distributed on $\mathbb{X}$.
        The loss $\ell$ is designed so that $\mathcal{J}^0$ has its unique minimum at $0$. Yet, given $D>0$, a distant point $\phi_n$ has a smaller value of $\mathcal{J}_n^{\lambda_n}$ than every point of $[-D,D]$. This happens on an event of nonvanishing probability. Set
        \begin{equation*}
            \ell(x,\phi)=|\phi|(1 - |\phi|x)_+-\frac18\min\{|\phi|,1\},\qquad
            R(\phi)=(1+\phi^2)^{q/2},\quad q\in\left[\tfrac12,1\right],
        \end{equation*}
        where $y_+=\max\{y,0\}$. Direct integration gives
        \begin{equation*}
            \mathcal{J}^0(\phi)=
            \begin{cases}
                \frac78|\phi| - \frac12\phi^2, & |\phi|\leq1,\\[2pt]
                \frac38, & |\phi|\geq1,
            \end{cases}
            \qquad
            \mathcal{S}^0=\{0\},\qquad \mathcal{J}^{0,\star}=0.
        \end{equation*}
        The loss is bounded below, vanishes at $\phi=0$ and is $9/8$-Lipschitz in $\phi$, and $\mathcal{J}^0(\phi)\geq3\phi^2/8$ on $[-1,1]$. Hence \cref{hyp:fun,hyp:lipschitz} hold. \cref{hyp:hessian} holds with $r=1$ and $\tau=3/4$. And \cref{hyp:poly_reg} holds for $q>\frac{1}{2}$. Due to continuity and coercivity, $\mathcal{J}^{\lambda_n}_n$ admits at least one minimizer.

        Fix $a>0$ and choose $c>128a^2$. For $n>c$, let $\phi_n=nc^{-1}$ and $A_n=\{ X_j> c n^{-1}, \, \forall 1 \leq j \leq n\}$, so that $\mathbb{P}[A_n]=\left(1-cn^{-1}\right)^n$.
        On $A_n$, we have $|\phi_n|X_j=nX_j/c>1$ for all $1\leq j\leq n$. Hence the first term $|\phi_n|(1-|\phi_n|X_j)_+$ of the loss vanishes. Since $\phi_n>1$, the second term equals $-\frac18$, so that
        \begin{equation}\label{eq:critical_competitor}
            \mathcal{J}_n^{\lambda_n}(\phi_n)=-\frac18+\frac{a}{\sqrt{n}} \left(1+\frac{n^2}{c^2}\right)^{q/2}.
        \end{equation}

        \begin{itemize}
            \item For $q>\frac{1}{2}$, $\lambda_n R(\phi_n)$ grows like $ac^{-q}n^{q-\frac{1}{2}}\to\infty$, so that $\phi_n$ is eventually excluded, consistently with \cref{prop:confinement_half}.
            \item For $q=\frac{1}{2}$, since $n > c$, we have $\mathcal{J}_n^{\lambda_n}(\phi_n) < -t$ on $A_n$, with $t = \frac18-a\sqrt{2c^{-1}}$. Moreover $t > 0$ since $c > 128 a^2$.
            Consider the event
            \begin{equation*}
             E_{n,D}=\left\{\sup_{|\phi|\leq D} \left|\mathcal{J}_n^0(\phi)-\mathcal{J}^0(\phi)\right| \leq t \right\}.
            \end{equation*}
            Since $\mathcal{J}^0 \geq 0$, we have on $E_{n,D}$ that $\mathcal{J}_n^{\lambda_n}\geq -t$ on $[-D,D]$.
            Since $\ell(\cdot,0)=0$, we have $\mathcal{J}_n^0(0)=\mathcal{J}^0(0)=0$, so that
            \begin{equation*}
                \sup_{|\phi|\leq D}\left|\mathcal{J}_n^0(\phi)-\mathcal{J}^0(\phi)\right|\leq\sup_{|\phi|,|\psi|\leq D}\left|\Delta_n(\phi)-\Delta_n(\psi)\right|.
            \end{equation*}
            Hence, by \cref{lem:chaining_diameter} with $p=1$ and $D'=2D$, there exists $\kappa > 0$ such that for all sufficiently large $n$, $\mathbb{P}[E_{n,D}^c]\leq2e^{-\kappa n/D^2}$.
            Therefore, on $A_n \cap E_{n,D}$, we have $\mathcal{J}_n^{\lambda_n} \geq -t$ on $[-D, D]$ and $\mathcal{J}_n^{\lambda_n}(\phi_n) < -t$. Thus no minimizer exists in $[-D,D]$ on this event, and a union bound gives, for sufficiently large $n$,
            \begin{equation}\label{eq:critical_escape}
                \mathbb{P}\left[\mathcal{S}_n^{\lambda_n}\cap[-D,D]=\emptyset\right] \geq\left(1-cn^{-1}\right)^n-2e^{-\kappa n/D^2}.
            \end{equation}
            Hence, since the right-hand side tends to $e^{-c}$, for $3\delta<e^{-c}$, no radius $D$ satisfies~\eqref{eq:confinement_half} for all $n\geq1$.
        \end{itemize}

    The example suggests that confinement is governed by the growth of the regularizer compared with that of the centered increments of the loss.
    Assume that the right-hand side of~\eqref{eq:def_L} is replaced by the H\"older-type bound $L\min\left\{\|\phi-\psi\|,\|\phi-\psi\|^\eta\right\}$ for some $\eta\in[0,1]$, which is Lipschitz at small scales and $\eta$-H\"older at large scales.
    Then $\nu_\phi$ grows at most like $\|\phi\|^\eta$, by the argument of \cref{lem:uniform_subgaussian}. We expect the fluctuations of the one-sided term to grow like $\sqrt{s^\eta\log s}$. The proof of \cref{prop:confinement_half} should then carry over with $2q-1$ replaced by $2q-\eta$ in $\alpha_q$.
    The confinement, and hence the rates of \cref{thm:sharp_rates}, would then hold as soon as $q>\eta/2$ for $\lambda_n$ of order~\eqref{eq:def_lambdan}.
    In particular, for $\eta=0$, the centered increments of the loss are uniformly subgaussian, and any $q>0$ would be admissible. This would cover the bounded redescending losses of robust statistics~\cite{hampel1986robust,maronna2019robust}, such as Tukey's biweight~\cite{beaton1974fitting} and Welsch's loss~\cite{dennis1978techniques}. We do not pursue this here.

    \subsection{\texorpdfstring{Illustration and proof of \cref{thm:confinement_half}}{Illustration and proof of Theorem 2}}
    \label{apx:proofconfinment_half}

        \begin{figure}[htbp]
        \centering
        \definecolor{s100}{HTML}{CDE2FB}
\definecolor{s250}{HTML}{86B6EF}
\definecolor{s400}{HTML}{3987E5}
\definecolor{s550}{HTML}{1C5CAB}
\definecolor{s700}{HTML}{0D366B}
\definecolor{ink}{HTML}{1F1F1E}
\definecolor{inkmuted}{HTML}{6B6A66}
\definecolor{accent}{HTML}{C2410C}
\tikzset{empmin/.style={cross out, draw=accent, line width=0.8pt, line cap=round, inner sep=0pt, minimum size=1.7mm}}
\tikzset{cd/lbl/.style={fill=white, fill opacity=0.85, text opacity=1, inner sep=1pt, rounded corners=1pt}}
\begin{tikzpicture}[font=\normalsize, line join=round]
  \def\Dz{0.85}
  \def\D{2.6}
  \def\SzeroA{(-3.3,-2.05) .. controls (-2.3,-1.75) and (-0.95,0.25) .. (0.25,0.2)}
  \def\SzeroB{(0.25,0.2) .. controls (1.45,0.15) and (2.3,1.55) .. (3.3,2.05)}
  \begin{scope}
    \clip (0,0) circle (\D);
    \draw[s100, line width=1.36cm] \SzeroA \SzeroB;
    \draw[s250!70, line width=0.54cm] \SzeroA \SzeroB;
  \end{scope}
  \draw[ink, thick, dashed] (0,0) circle (\D);
  \draw[ink] (0,0) circle (\Dz);
  \draw[s700, very thick] \SzeroA \SzeroB;
  \path \SzeroA node[pos=0.72, empmin, yshift=0.13cm] (x1) {}
                node[pos=0.55, sloped, minimum width=2mm, inner sep=0pt] (rr) {};
  \path \SzeroB node[pos=0.2, empmin, yshift=-0.14cm] (x2) {}
                node[pos=0.36, empmin, xshift=0.06cm, yshift=-0.1cm] (x3) {}
                node[pos=0.52, sloped, minimum width=2mm, inner sep=0pt] (bb) {};
  \fill[s700] (0.25,0.2) circle (1.6pt);
  \fill (0,0) circle (1pt);
  \draw[ink, ->, >=stealth] (0,0) -- (130:\Dz) node[pos=1, anchor=south east, inner sep=1pt, yshift=2pt] {$D_0$};
  \draw[ink, ->, >=stealth] (0,0) -- (-105:\D) node[pos=1, anchor=north east, inner sep=1pt, cd/lbl] {$D$};
  \draw[s550, <->, >=stealth, thin] (rr.center) -- ($(rr.center)!0.68cm!-90:(rr.east)$) node[pos=0.5, anchor=40, inner sep=1pt] {$r$};
  \draw[s700, |-|, thin] (bb.center) -- ($(bb.center)!0.27cm!90:(bb.east)$);
  \coordinate (bmid) at ($(bb.center)!0.135cm!90:(bb.east)$);
  \node[s700, cd/lbl, anchor=south] (dl) at (0.55,2.75) {$\sqrt{2\left(\lambda_nR^\star+b_n(D,t)\right)/\tau}$};
  \draw[s700, thin] (dl.south -| bmid) -- (bmid);
  \node[s700, cd/lbl, anchor=north west] at (0.3,0.05) {$\phi_R$};
  \node[s700, cd/lbl] at (3.3,1.55) {$\mathcal{S}^0$};
  \node[ink] at (0.6,-1.85) {$\mathcal{E}\geq g_D(r)$};
  \node[accent, cd/lbl, anchor=north] (sn) at (1.35,-0.95) {$\mathcal{S}_n^{\lambda_n}$};
  \draw[accent, thin] (sn.north) -- (x2.center);
  \draw[accent, thin] (sn.north) -- (x3.center);
\end{tikzpicture}
        \caption{\Cref{thm:confinement_half} in $\real^2$, with an unbounded $\mathcal{S}^0$. Outside an event of probability at most $3\delta$ (\cref{prop:confinement_half}), the empirical minimizers ($\times$) belong to the admissible confinement ball $\ball{0}{D}$ (dashed), which contains the reference point $\phi_R$. On this ball, their excess risk $\mathcal{E}$ is at most $\lambda_nR^\star+b_n(D,t)$ outside an event of probability at most $2e^{-t}$, whereas the points at distance at least $r$ from $\mathcal{S}^0$ have excess risk at least $g_D(r)$. If $\lambda_nR^\star+b_n(D,t)<g_D(r)$, the empirical minimizers therefore belong to the $r$-tube around $\mathcal{S}^0$ (light blue), where the quadratic growth places them within the distance bound~\eqref{eq:half-distance} (darker blue).}
        \label{fig:confinement_distance}
    \end{figure}

    \begin{proof}[Proof of \cref{thm:confinement_half}]
        Write $\mathsf{d}_0(\phi)\coloneqq\dist{\phi}{\mathcal{S}^0}$ and
        \begin{equation*}
            \mathsf{d}_n\coloneqq\dist{\mathcal{S}_n^{\lambda_n}}{\mathcal{S}^0}
            =\sup_{\phi\in\mathcal{S}_n^{\lambda_n}}\mathsf{d}_0(\phi).
        \end{equation*}

        \noindent\underline{Step 1: confinement.}
        By \cref{prop:confinement_half}, the event $\mathcal{C}\coloneqq\{\mathcal{S}_n^{\lambda_n}\subseteq\ball{0}{D}\}$ satisfies $\mathbb{P}[\mathcal{C}^c]\leq3\delta$.

        \noindent\underline{Step 2: excess risk on the confinement ball.}
        The set $T_D\coloneqq\mathcal{M}\cap\ball{0}{D}$ is deterministic, contains $\phi_R$ since $\|\phi_R\|\leq D_0\leq D$, and has diameter at most $2D$. \Cref{lem:chaining_diameter} with $D'=2D$ and $2C_Z=C_0$ shows that the event
        \begin{equation*}
            \mathcal{W}\coloneqq\left\{\sup_{\phi,\psi\in T_D}|\Delta_n(\phi)-\Delta_n(\psi)|\leq b_n(D,t)\right\}
        \end{equation*}
        satisfies $\mathbb{P}[\mathcal{W}^c]\leq2e^{-t}$. On $\mathcal{C}\cap\mathcal{W}$, which has probability at least $1-3\delta-2e^{-t}$, let $\phi\in\mathcal{S}_n^{\lambda_n}$. Then $\phi,\phi_R\in T_D$, and~\eqref{eq:master-comparison} together with $R\geq0$ gives
        \begin{equation*}
            \mathcal{E}(\phi)\leq\Delta_n(\phi_R)-\Delta_n(\phi)+\lambda_n\left(R^\star-R(\phi)\right)
            \leq b_n(D,t)+\lambda_nR^\star .
        \end{equation*}
        Taking the supremum over $\mathcal{S}_n^{\lambda_n}$ proves~\ref{it:half-excess}.

        \noindent\underline{Step 3: value gap and distance.}
        The gap $g_D(r)$ is strictly positive, as noted after~\eqref{eq:gap}.
        On the event of~\ref{it:half-excess}, let $\phi\in\mathcal{S}_n^{\lambda_n}$, so that $\phi\in\mathcal{M}\cap\ball{0}{D}$ and $\mathcal{E}(\phi)\leq \lambda_nR^\star+b_n(D,t)$. If $\lambda_nR^\star+b_n(D,t)<g_D(r)$, then $\mathsf{d}_0(\phi)<r$ by definition~\eqref{eq:gap} of $g_D(r)$, and the quadratic growth gives
        \begin{equation*}
            \frac\tau2\mathsf{d}_0(\phi)^2\leq \mathcal{E}(\phi)\leq \lambda_nR^\star+b_n(D,t).
        \end{equation*}
        Otherwise $g_D(r)\leq \lambda_nR^\star+b_n(D,t)$, and, since $\phi_R\in\mathcal{S}^0$ and $\|\phi_R\|\leq D_0\leq D$,
        \begin{equation*}
            \mathsf{d}_0(\phi)^2\leq\|\phi-\phi_R\|^2\leq4D^2.
        \end{equation*}
        Taking the supremum over $\mathcal{S}_n^{\lambda_n}$ proves~\eqref{eq:half-distance}, hence~\ref{it:half-distance}.

        \noindent\underline{Step 4: rate.}
        Let $\lambda_n=a\sqrt{p/n}$ and $\varepsilon\in(0,1)$, and set $\delta\coloneqq\varepsilon/6$, $D\coloneqq\bar D(a,\delta)$ of~\eqref{eq:Dbar}, $r$ and $\tau$ given by \cref{hyp:hessian} with $\lambda=0$, and $t\coloneqq\log(4/\varepsilon)$. None of these depends on $n$, and
        \begin{equation*}
            \lambda_nR^\star+b_n(D,t)=\left(aR^\star+C_0LD\left(1+\sqrt{t/p}\right)\right)\sqrt{\frac pn}\eqqcolon\frac{\tau K_\varepsilon}{2}\sqrt{\frac pn}
        \end{equation*}
        tends to zero, so that it is smaller than $g_D(r)>0$ for all $n$ large enough. For those $n$, the first case of~\eqref{eq:half-distance} gives $\mathbb{P}\left[\mathsf{d}_n^2>K_\varepsilon\sqrt{p/n}\right]\leq3\delta+2e^{-t}=\varepsilon$. Hence $\limsup_{n\to\infty}\mathbb{P}\left[\mathsf{d}_n^2>K_\varepsilon\sqrt{p/n}\right]\leq\varepsilon$, which is $\mathsf{d}_n^2=\mathcal{O}_{\mathbb{P}}(\sqrt{p/n})$.
    \end{proof}

\section{Morse--Bott minimizer sets}
\label{app:morse_bott}

This appendix proves \cref{lem:applications_entropy}\ref{it:geom-mb}: Morse--Bott nondegeneracy implies the quadratic growth of \cref{hyp:hessian} and the local minimizer-set entropy of \cref{hyp:tube_entropy}.

\subsection{Quadratic growth}

\begin{lemma}[Morse--Bott nondegeneracy implies quadratic growth]\label{lem:morse_bott_growth}
    Let \cref{hyp:morse_bott} hold and set $r\coloneqq\min\{3\tau/G,\eta_\partial/2,\eta_H/2\}$, where $3\tau/G=+\infty$ if $G=0$. Then
    \begin{align}
        \mathcal{J}^\lambda(\psi) - \mathcal{J}^{\lambda,\star} \geq \frac{\tau}{2} \dist{\psi}{\mathcal{S}^\lambda}^2, \qquad \forall \psi \in \mathcal{S}^\lambda + r\mathbb{B} \,,
    \end{align}
    that is, \cref{hyp:hessian} holds.
\end{lemma}

\begin{proof}
    Let $\psi\in\mathcal{S}^\lambda+r\mathbb{B}$ with $t\coloneqq\dist{\psi}{\mathcal{S}^\lambda}>0$, the case $t=0$ being trivial. Choose a nearest point $\phi\in\mathcal{S}^\lambda$, which exists since $\mathcal{S}^\lambda$ is closed, and a component $\mathcal{M}_i$ containing it. Since $\phi$ minimizes $\|\psi-\cdot\|^2$ over $\mathcal{M}_i$, the vector $v\coloneqq(\psi-\phi)/t$ is a unit normal vector to $\mathcal{M}_i$ at $\phi$, so that $v^\top\hessian{\mathcal{J}^\lambda}(\phi)v\geq2\tau$ by~\eqref{eq:morse_bott}. The segment $[\phi,\psi]$ is at distance at most $t<\min\{\eta_\partial,\eta_H\}$ from $\phi$, hence contained in $\interior\mathcal{M}$ and in the tube where the Hessian is $G$-Lipschitz. Since $\nabla\mathcal{J}^\lambda(\phi)=0$ by \cref{hyp:morse_bott}\ref{hyp:mb:interior}, Taylor's formula with integral remainder, applied to $s\mapsto\mathcal{J}^\lambda(\phi+sv)$ on $[0,t]$, gives
    \begin{equation*}
        \mathcal{J}^\lambda(\psi)-\mathcal{J}^{\lambda,\star}
        =\int_0^t(t-s)\,v^\top\hessian{\mathcal{J}^\lambda}(\phi+sv)v\,\mathrm ds
        \geq\int_0^t(t-s)(2\tau-Gs)\,\mathrm ds
        = \tau t^2-\frac{G}{6}t^3
        \geq\frac{\tau}{2}t^2,
    \end{equation*}
    where the last inequality uses $Gt \leq Gr \leq 3\tau$.
\end{proof}

\subsection{Local entropy}

\begin{lemma}[Local entropy of manifold minimizers]\label{lem:mb_entropy}
    Let $\mathcal{S}^\lambda=\bigcup_{i=1}^m\mathcal{M}_i$ be a finite union of nonempty embedded $\mathcal{C}^1$ submanifolds of $\real^p$ without boundary, each a closed subset of $\real^p$, of dimensions $d_i$. Then~\eqref{eq:applications_mb_local_cover} holds with finite constants $K_i(A)\geq1$ for every $A>0$, and \cref{hyp:tube_entropy} holds for any $\rho_\star>0$, with $d=d_{\max}\coloneqq\max_i d_i$ and
    \begin{equation}\label{eq:mb_local_entropy_constant}
        C_\Sigma(D)\coloneqq\sum_{i=1}^mK_i(D),\qquad D>0.
    \end{equation}
    In particular, this applies under \cref{hyp:morse_bott}. Under the optional condition~\eqref{eq:applications_mb_cover}, $C_\Sigma(D)=mC_{\mathrm{cov}}$.
\end{lemma}

\begin{proof}
    Fix $i$, $A>0$ and $\gamma>0$. If $\mathcal{M}_i\cap\ball{0}{A}$ is empty, take $K_i(A)=1$. If $d_i=0$, this set is finite, since $\mathcal{M}_i$ is closed and discrete, and $K_i(A)$ can be taken as its cardinality. Assume that it is nonempty and that $d_i\geq1$. A maximal $\gamma$-separated subset of $\mathcal{M}_i\cap\ball{0}{A}$ is a $\gamma$-net with centers in this set. Since $\mathcal{M}_i$ is closed, $\mathcal{M}_i\cap\ball{0}{A}$ is compact. It is therefore covered by finitely many sets $\chi_k(\ball{c_k}{b_k})$, $k=1,\ldots,K$, where $\chi_k$ is a coordinate patch of $\mathcal{M}_i$~\cite[Chapter~5]{munkres1991analysis} and $\ball{c_k}{b_k}$ is a closed ball of $\real^{d_i}$ contained in its domain. Since $\chi_k$ is $\mathcal{C}^1$ on this compact convex set, it is $\Lambda_k$-Lipschitz on it for some $\Lambda_k>0$. Since $\chi_k$ is also injective, each point of $\chi_k(\ball{c_k}{b_k})$ has a unique preimage. Hence the preimages under $\chi_k$ of $\gamma$-separated points of $\chi_k(\ball{c_k}{b_k})$ are $(\gamma/\Lambda_k)$-separated in $\ball{c_k}{b_k}$. The volume comparison leading to~\eqref{eq:volumetric}, in $\real^{d_i}$, gives at most $(1+2b_k\Lambda_k/\gamma)^{d_i}$ of them. Summing over $k$,
    \begin{equation*}
        N(\mathcal{M}_i\cap\ball{0}{A},\gamma)
        \leq\sum_{k=1}^K\left(1+\frac{2b_k\Lambda_k}{\gamma}\right)^{d_i}
        \leq K_i(A)\left(1+\frac{A}{\gamma}\right)^{d_i},
        \qquad K_i(A)\coloneqq\sum_{k=1}^K\max\left\{1,\frac{2b_k\Lambda_k}{A}\right\}^{d_i},
    \end{equation*}
    since $1+cA/\gamma\leq\max\{1,c\}(1+A/\gamma)$ for $c\geq0$. This is~\eqref{eq:applications_mb_local_cover}.

    Fix $D>0$ and $\gamma>0$. The union of the nets of the sets $\mathcal{M}_i\cap\ball{0}{D}$ is a $\gamma$-net of $\mathcal{S}^\lambda\cap\ball{0}{D}$ so
    \begin{equation*}
        N(\mathcal{S}^\lambda\cap\ball{0}{D},\gamma)
        \leq\sum_{i=1}^mK_i(D)\left(1+\frac{D}{\gamma}\right)^{d_i}
        \leq C_\Sigma(D)\left(1+\frac{D}{\gamma}\right)^{d_{\max}}.
    \end{equation*}
    Under~\eqref{eq:applications_mb_cover}, one may take $K_i\equiv C_{\mathrm{cov}}$, which gives $C_\Sigma(D)=mC_{\mathrm{cov}}$.
\end{proof}

\section*{Acknowledgments}
The authors thank Jérôme Malick and Tung Quoc Le for helpful discussions during the preparation of this manuscript.
The authors acknowledge the use of Claude (Opus 5.5) for checking proofs, generating figures, and proofreading the manuscript. All outputs were reviewed by the authors, who take full responsibility for the final content.

\section*{Funding}
This work was supported by the Agence Nationale de la Recherche under grant ANR-24-CE23-1529 MAD and the France 2030 program's PEPR IA under grant ANR-25-PEIA-0002 MadLearning. FI acknowledges the support of the AI Cluster ANITI (ANR-23-IACL-0002).

\section*{Data availability}
No new data were generated or analyzed in support of this research.

\bibliographystyle{plain}
\bibliography{refs}

\end{document}